\documentclass[11pt,a4paper]{article}
\usepackage[T1]{fontenc}
\ifdefined\XeTeXversion\else\usepackage[utf8]{inputenc}\fi
\usepackage[left=29mm,right=29mm,top=29mm,bottom=30mm,
  headheight=15pt,headsep=16pt,footskip=26pt]{geometry}
\usepackage{amsmath,amssymb,amsthm}
\usepackage{mathptmx}
\usepackage{microtype}
\usepackage{fancyhdr}
\newcommand{\A}{\mathcal A}
\newcommand{\PP}{\mathcal P}
\newcommand{\K}{\mathcal K}
\newcommand{\M}{\mathcal M}
\newcommand{\E}{\mathcal E}
\newcommand{\Q}{\mathcal Q}
\newcommand{\dd}{\,d\sigma}
\usepackage{hyperref}
\hypersetup{hidelinks,bookmarksnumbered=true,bookmarksdepth=1,
  pdftitle={Sobolev inequalities and the von Neumann--Jordan constant},
  pdfauthor={Ying Xu, Wenwen Zhang, Pingru Duan, Ranran Wang and Qi Liu},
  pdfsubject={Sharp Sobolev inequalities for Banach-valued maps},
  pdfkeywords={Sobolev inequality, von Neumann--Jordan constant, stability,
    uniform convexity, Birkhoff--James orthogonality, critical elliptic systems}}
\newtheorem{theorem}{Theorem}[section]
\newtheorem{proposition}[theorem]{Proposition}
\newtheorem{lemma}[theorem]{Lemma}
\newcommand{\R}{\mathbb R}
\newcommand{\D}{\mathcal D}
\newcommand{\NJ}{C_{\mathrm{NJ}}}
\newcommand{\dNJ}{\delta_{\mathrm{NJ}}}
\newcommand{\norm}[1]{\lVert #1\rVert}
\newcommand{\abs}[1]{\lvert #1\rvert}
\newtheorem{corollary}[theorem]{Corollary}
\newcommand{\eps}{\varepsilon}
\DeclareMathOperator{\dist}{dist}
\numberwithin{equation}{section}
\allowdisplaybreaks[2]

\title{Sobolev inequalities and the von Neumann--Jordan constant}
\author{Ying Xu\textsuperscript{1},\enspace
  Wenwen Zhang\textsuperscript{1},\enspace
  Pingru Duan\textsuperscript{1},\enspace
  Ranran Wang\textsuperscript{2}\enspace and\enspace
  Qi Liu\textsuperscript{1,*}}
\date{}
\makeatletter
\renewcommand{\maketitle}{%
  \thispagestyle{empty}%
  \begingroup
  \setlength{\parindent}{0pt}\setlength{\parskip}{0pt}%
  \centering
  \hrule height 1.5pt\relax\vspace{7pt}%
  {\fontsize{15.5}{19}\selectfont\bfseries\@title\par}%
  \vspace{9pt}\hrule height .45pt\relax\vspace{12pt}%
  {\large\@author\par}%
  \vspace{7pt}%
  {\small
  \textsuperscript{1}School of Mathematics and Statistics, Anqing Normal University,
  Anqing, Anhui 246133, China\par
  \textsuperscript{2}School of Science, China University of Mining \& Technology, Beijing 100083, China\par}%
  \vspace{7pt}%
  {\small
  \href{mailto:Y26220046@stu.aqnu.edu.cn}{Y26220046@stu.aqnu.edu.cn}\quad \href{mailto:Y26220004@stu.aqnu.edu.cn}{Y26220004@stu.aqnu.edu.cn}\par
  \href{mailto:060125101@stu.aqnu.edu.cn}{060125101@stu.aqnu.edu.cn}\quad \href{mailto:060922067@stu.aqnu.edu.cn}{060922067@stu.aqnu.edu.cn}\par
  \vspace{3pt}%
  \textsuperscript{*}Corresponding author\quad
  \href{mailto:liuq67@aqnu.edu.cn}{liuq67@aqnu.edu.cn}\par}%
  \endgroup}
\makeatother

\renewenvironment{abstract}{%
  \par\small\begingroup
  \centerline{\bfseries Abstract}\vspace{5pt}%
  \setlength{\parindent}{0pt}%
}{\par\endgroup\normalsize}

\begin{document}
\vspace*{-19pt}
\maketitle
\vspace{5pt}

\begin{abstract}
\setlength{\abovedisplayshortskip}{3pt}
\setlength{\belowdisplayshortskip}{4pt}
\enlargethispage{19pt}
\setlength{\baselineskip}{11.5pt}
\setlength{\abovedisplayskip}{3pt}
\setlength{\belowdisplayskip}{3pt}
\noindent
Let $X$ be a nonzero real Banach space, $1<p<n$ and $p^*=np/(n-p)$.
We study how the geometry of $X$ affects sharp Sobolev inequalities and
their stability. For $u,v\in\D^{1,p}(\R^n;X)$, we prove that
\[
 \left(\int_{\R^n}
 \left(\frac{\norm{u+v}_X^2+\norm{u-v}_X^2}{2}\right)^{p^*/2}
 \,dx\right)^{1/p^*}
 \le S_{n,p}\sqrt{\NJ(X)}
 \left(\int_{\R^n}
 \left[\sum_{j=1}^n\big(\norm{\partial_j u}_X^2+
 \norm{\partial_j v}_X^2\big)\right]^{p/2}\,dx\right)^{1/p}.
\]
The optimal coefficient is the product of the sharp scalar Sobolev constant
$S_{n,p}$ and the square root of the von~Neumann--Jordan constant of $X$
\[
 \left(\,\NJ(X)=\sup_{\substack{a,b\in X\\(a,b)\ne(0,0)}}
 \frac{\norm{a+b}_X^2+\norm{a-b}_X^2}
 {2\big(\norm a_X^2+\norm b_X^2\big)}\,\right).
\]
Equivalently, $\NJ(X)$ is the squared ratio of the sharp Sobolev constant for pairs to $S_{n,p}$.
On real normed planes, the stability rate is
$\min\{t^{\max\{2,p\}},\dNJ(X,t)\}$ up to rescaling, where the von Neumann--Jordan
modulus $\dNJ(X,t)$ measures the drop in this supremum when normalized pairs stay at least $t$ from all maximizers.
{Under the Birkhoff--James constraint $u\perp_B(v-\beta u)$, the squared sharp constant drops by order $|\beta|^3$ on $\ell_{3/2}^2$ and by order $\beta^2$ on $\ell_3^2$ as $\beta\to0$.}
For any fixed $\beta\in\R$, the sharp constant under this constraint equals
$S_{n,p}$ if and only if $X$ is a Hilbert space.

\smallskip
\noindent
For individual $X$-valued maps, we establish a quantitative connection
between Sobolev gradient stability and the modulus of convexity of $X$
\[
 \left(\,\delta_X(s)=\inf_{\substack{\norm a_X=\norm b_X=1\\\norm{a-b}_X\ge s}}
 \left(1-\left\|\frac{a+b}{2}\right\|_X\right),
 \quad 0<s\le2\,\right).
\]
Let $\Delta_X(t)$ be the infimum of the relative Sobolev deficit
over nonzero maps at relative gradient distance at least $t$ from the
family of fixed-direction Aubin--Talenti maps. Setting $r=\max\{2,p\}$,
we prove that
\[
 c\,\Phi_X(ct)\le\Delta_X(t)\le C\,\Phi_X(Ct),
 \qquad \Phi_X(t)=t^r\inf_{t\le s\le2}\frac{\delta_X(s)}{s^r},
\]
for sufficiently small $t>0$, where $c,C>0$ depend only on $n$ and $p$.
For $p=2$, we also obtain several further results concerning reverse stability,
optimal dimensional dependence, and the attainment and nonattainment of
optimal stability constants.
\end{abstract}

\begingroup\small
\smallskip\noindent\textbf{Keywords.} Sobolev inequality, von Neumann--Jordan constant,
quantitative stability, uniform convexity.

\smallskip\noindent\textbf{2020 MSC.} Primary 46E35, 46B20. Secondary 46E40, 46B04, 35J50.\par\endgroup

\begingroup
\setcounter{tocdepth}{1}
\makeatletter
\renewcommand{\l@section}[2]{\@dottedtocline{1}{0pt}{1.6em}{#1}{#2}}
\makeatother
\setlength{\parskip}{0pt}
\renewcommand{\contentsname}{\large Contents}
\small\setlength{\baselineskip}{11pt}\vspace{-6pt}
\tableofcontents
\endgroup
\clearpage

\section{Introduction}

Let $n\ge2$, $1\le p<n$, $q=np/(n-p)$ and let $S=S_{n,p}$ be the best
constant in $\norm{f}_q\le S\norm{\nabla f}_p$ on $\R^n$.
For a map $w$ into a nonzero real Banach space $Y$, put
\[
 D_Yw=\left(\sum_{j=1}^n\norm{\partial_jw}_Y^2\right)^{1/2}.
\]
Applying the scalar inequality to $\norm{w}_Y$ gives the same best
constant for every $Y$, since one can test on a line. For pairs of maps the situation changes.
The sharp coefficient records how far the parallelogram identity can
fail. We ask which other features of the target norm can be recovered
from maps close to equality.

\begingroup
The von Neumann--Jordan constant and the modulus of convexity have
many applications in Banach space theory
\cite{roundness,cotypes,geometrytwo,smoothrenorm,oppenheim}.
For connections with orthogonality, see \cite{how,wangfil,tanaka}.
\par\endgroup

For a nonzero real Banach space $X$ write $E=X\times X$. On $E$ use
the two norms
\[
 G(a,b)=\big(\norm a_X^2+\norm b_X^2\big)^{1/2},\qquad
 F(a,b)=\left(\frac{\norm{a+b}_X^2+\norm{a-b}_X^2}{2}\right)^{1/2}.
\]
Write $D_G$ for the gradient length computed with $G$. Set
\[
 Q_X(z)=\frac{F(z)^2}{G(z)^2}\quad(z\ne0),\qquad
 \NJ(X)=\sup_{z\ne0}Q_X(z),\qquad M=\sqrt{\NJ(X)} .
\]
The map $T(a,b)=((a+b)/\sqrt2,(a-b)/\sqrt2)$ satisfies $T^2=I$ and
$F=G\circ T$. Consequently $1\le M\le\sqrt2$ and $G/M\le F\le MG$.

\begin{theorem}\label{thm:pair}
For every nonempty open set $\Omega\subset\R^n$ and every
$u,v\in W^{1,p}_0(\Omega;X)$ one has
\begin{equation}\label{eq:main}
 \begin{aligned}
 &\left(\int_\Omega
 \left(\frac{\norm{u+v}_X^2+\norm{u-v}_X^2}{2}\right)^{q/2}dx\right)^{1/q}\\
 &\quad\le S_{n,p}\sqrt{\NJ(X)}
 \left(\int_\Omega
 \left[\sum_{j=1}^n\big(\norm{\partial_j u}_X^2+
 \norm{\partial_j v}_X^2\big)\right]^{p/2}dx\right)^{1/p}.
 \end{aligned}
\end{equation}
The coefficient is optimal on each such $\Omega$ and in the homogeneous
whole-space class. It equals $S_{n,p}$ if and only if $X$ is a Hilbert space.
\end{theorem}

For $X=\R$ and $v=0$ this is the sharp inequality of Aubin and Talenti
\cite{aubin,talenti} when $1<p<n$. At $p=1$ it gives the Sobolev form
of the Euclidean isoperimetric inequality with
$S_{n,1}=1/(n|B_1|^{1/n})$ \cite{cnv}. For Hilbert $X$ the two norms
agree on $X\oplus_2 X$. The converse in Theorem~\ref{thm:pair} is
a Sobolev formulation of the Jordan--von Neumann theorem \cite{jvn}.

For any nonzero scalar test function $f$ and any direction $z\ne0$, the quotient for $w=fz$
factors as
\[
 \frac{\norm{F(w)}_q}{\norm{D_Gw}_p}
 =\frac{\norm f_q}{\norm{\nabla f}_p}\sqrt{Q_X(z)} .
\]
The two factors can be optimized independently.\footnote{If the coefficient
in \eqref{eq:main} is written as $S_{n,p}\sqrt K$, testing with $w=fz$
along a scalar extremizing sequence gives $K\ge Q_X(z)$ for every $z\ne0$.
Thus $\NJ(X)=\norm{T}_{G\to G}^2$ is the unique optimal value of $K$.
On normed planes, stability also depends on how rapidly $Q_X$ decreases
away from its maximizers (Theorem~\ref{thm:planes}).}
A map of this form
can lose optimality because $f$ fails to extremize the scalar inequality
or because $z$ fails to maximize $Q_X$. For a general map the direction
can also vary with the base point.

The supremum of $Q_X$ determines the sharp coefficient. To measure how
the quotient falls away from this maximum, let
$Z=\{z\in E:G(z)=1,\ F(z)=M\}$. When $Z\ne\varnothing$, define for $0\le t\le2$
\begin{equation}\label{eq:njmod}
 \NJ(X,t)=\sup_{\substack{G(z)=1\\ \dist_G(z,Z)\ge t}}Q_X(z),
 \qquad
 \dNJ(X,t)=\NJ(X)-\NJ(X,t),
\end{equation}
where $\dist_G(z,Z)=\inf_{\zeta\in Z}G(z-\zeta)$ and the supremum of
an empty class of nonnegative quotients is taken to be zero.
We call $\dNJ$ the \emph{von Neumann--Jordan modulus}.
Thus $\NJ(X,0)=\NJ(X)$ and $\dNJ(X,\cdot)$ is nondecreasing.
For a Hilbert space every unit pair is a maximizer, so our convention gives
$\dNJ(X,t)=1$ for $t>0$.

\begin{corollary}[A Sobolev characterization of the von Neumann--Jordan constant]\label{cor:njsobolev}
Let $1\le p<n$ and let $\Omega\subset\R^n$ be a nonempty open set.
For $H\in\{F,G\}$ define
\[
 \mathcal S_\Omega(H)=
 \sup_{0\ne w\in W^{1,p}_0(\Omega;E)}
 \frac{\norm{H(w)}_{L^q(\Omega)}}{\norm{D_Gw}_{L^p(\Omega)}} .
\]
Then, writing $w=(u,v)$ and taking the supremum over the same class,
\begin{equation}\label{eq:njsobolev}
 \begin{aligned}
 \NJ(X)
 &=\frac{1}{S_{n,p}^{\,2}}\sup_{w\ne0}
 \frac{\displaystyle\left(\int_\Omega
 \left(\frac{\norm{u+v}_X^2+\norm{u-v}_X^2}{2}\right)^{q/2}
 \,dx\right)^{2/q}}
 {\displaystyle\left(\int_\Omega\left[
 \sum_{j=1}^n\big(\norm{\partial_j u}_X^2+
 \norm{\partial_j v}_X^2\big)\right]^{p/2}\,dx\right)^{2/p}}\\[4pt]
 &=\left(\frac{\mathcal S_\Omega(F)}{\mathcal S_\Omega(G)}\right)^2 .
 \end{aligned}
\end{equation}
Both expressions are independent of $\Omega$, $n$ and $p$ in the stated range.

If $Z\ne\varnothing$, denote by $\mathcal S_\Omega(F;t)$ the same supremum
as $\mathcal S_\Omega(F)$ restricted to maps satisfying
$\dist_G(w(x)/G(w(x)),Z)\ge t$ almost everywhere on $\{w\ne0\}$.
Then for $0\le t\le2$,
\begin{equation}\label{eq:njsobmod}
 \NJ(X,t)=\left(\frac{\mathcal S_\Omega(F;t)}{\mathcal S_\Omega(G)}\right)^2,
 \qquad
 \dNJ(X,t)=
 \frac{\mathcal S_\Omega(F)^2-\mathcal S_\Omega(F;t)^2}{\mathcal S_\Omega(G)^2}.
\end{equation}
For $1<p<n$, equality in \eqref{eq:main} is attained by a nonzero
$w\in\D^{1,p}(\R^n;E)$ on the whole space if and only if $Q_X$ attains
its supremum on $E\setminus\{0\}$.
\end{corollary}

\begin{proof}
Theorem~\ref{thm:pair} gives $\mathcal S_\Omega(F)=S_{n,p}M$.
Applying the scalar inequality to $G(w)$ gives
$\mathcal S_\Omega(G)\le S_{n,p}$. For the reverse bound, fix $G(z)=1$
and take $w=fz$. By translation and dilation, any compactly supported
smooth scalar test function $f$ can be placed in a ball in $\Omega$
without changing its Sobolev quotient. Hence $\mathcal S_\Omega(G)=S_{n,p}$,
which proves \eqref{eq:njsobolev}.

For a restricted map we have $F(w)\le\sqrt{\NJ(X,t)}\,G(w)$ pointwise.
Conversely, if $z$ is admissible in \eqref{eq:njmod}, so is $-z$ by
the symmetry of $Z$. Thus every nonzero scalar test $f$ gives an admissible
map $fz$ for $\mathcal S_\Omega(F;t)$. Taking the two suprema gives
$\mathcal S_\Omega(F;t)=S_{n,p}\sqrt{\NJ(X,t)}$. If no direction is
admissible, both sides vanish. This proves \eqref{eq:njsobmod}.

For $1<p<n$, a maximizing direction $z$ gives an extremizer $w=Uz$
with $U$ a scalar Aubin--Talenti extremizer. Conversely, equality in
$\norm{F(w)}_q\le M\norm{G(w)}_q\le MS_{n,p}\norm{D_Gw}_p$
forces $F(w)=M G(w)$ almost everywhere. Thus $Q_X(w(x))=\NJ(X)$
for almost every $x$ with $w(x)\ne0$.
\end{proof}

\begingroup
The characterization in \eqref{eq:njsobolev} has a useful constrained
version. Recall that $a\perp_B b$ means $\norm{a+\lambda b}_X\ge\norm a_X$
for every real $\lambda$. Following Liu, Wang and Bao
\cite[Lemma~5.2 and Theorem~5.4]{how}, write $b=\beta a+y$ with
$a\perp_B y$. If $a\ne0$, one may take
$\beta=\varphi(b)/\norm a_X$, where $\norm{\varphi}_{X^*}=1$ and
$\varphi(a)=\norm a_X$. We keep the longitudinal coefficient $\beta$
fixed and ask how much the sharp Sobolev constant changes.

For $\beta\in\R$ let $\mathcal S^B_{n,p}(X,\beta)$ be the best
constant in \eqref{eq:main} under the pointwise condition
\[
 u(x)\perp_B\big(v(x)-\beta u(x)\big)
 \quad\text{for almost every }x\in\Omega.
\]
Equivalently, for $u\perp_B y$ pointwise, we have the sharp inequality
\begin{equation}\label{bj:ineq}
\begin{aligned}
 &\left(\int_\Omega\!
 \left(\frac{\norm{(1+\beta)u+y}_X^2+\norm{(1-\beta)u-y}_X^2}{2}
 \right)^{q/2}dx\right)^{1/q}\\
 &\quad\le \mathcal S^B_{n,p}(X,\beta)
 \left(\int_\Omega\!
 \left[\sum_{j=1}^n
 \big(\norm{\partial_j u}_X^2+
 \norm{\beta\partial_j u+\partial_j y}_X^2\big)\right]^{p/2}dx\right)^{1/p}.
\end{aligned}
\end{equation}
The proof of Corollary~\ref{cor:njsobolev}, with the pointwise bound
for the constrained quotient and the tests $(u,y)=f(a,b)$ for
$a\perp_B b$, gives
\begin{equation}\label{bj:slice}
\begin{aligned}
 \frac{\mathcal S^B_{n,p}(X,\beta)^2}{S_{n,p}^2}
 &=\sup_{\substack{a\ne0\\a\perp_B b}}
 \frac{\norm{(1+\beta)a+b}_X^2+\norm{(1-\beta)a-b}_X^2}
 {2(\norm a_X^2+\norm{\beta a+b}_X^2)},\\
 \NJ(X)&=\sup_{|\beta|\le1}
 \frac{\mathcal S^B_{n,p}(X,\beta)^2}{S_{n,p}^2}.
\end{aligned}
\end{equation}
Indeed, pairs with first entry zero have quotient one, already obtained
by taking $b=0$ in the first line. In the second line we may put the
longer vector first before choosing the norming functional. This ensures
$|\beta|\le1$. Both formulas hold on every nonempty open set and in the
whole-space class.

The supremum in \eqref{bj:slice} recovers the value of $\NJ(X)$.
To decide whether $\NJ(X)=1$, it suffices to prescribe a single
coefficient, even one outside $[-1,1]$.

\begin{theorem}\label{thm:fixedbj}
Let $X$ be a nonzero real Banach space and $1\le p<n$. Fix any
$\beta_0\in\R$. On every nonempty open set $\Omega\subset\R^n$ and
in the homogeneous whole-space class,
\[
 X\text{ is a Hilbert space}
 \quad\Longleftrightarrow\quad
 \mathcal S^B_{n,p}(X,\beta_0)=S_{n,p}.
\]
\end{theorem}

For $\beta_0=0$, the first formula in \eqref{bj:slice} reduces this
equivalence to the rectangle inequality of Ben\'{\i}tez and del
R\'{\i}o \cite{rectangle}. Amir \cite{amir} observed that the rectangle
criterion extends to relations admitting diagonals, as explained
in \cite[p.~31]{alonso}. In \cite[Corollary~5.6]{how} the geometric
inequality is imposed for all $\beta$ simultaneously. We give a direct
proof for each fixed $\beta_0$ in Section~\ref{sec:sharp}.

\begin{corollary}\label{cor:bjmin}
Under the hypotheses of Theorem~\ref{thm:fixedbj},
\[
 \begin{aligned}
 X\text{ is a Hilbert space}
 &\quad\Longleftrightarrow\quad
 \min_{|\beta|\le1}\mathcal S^B_{n,p}(X,\beta)=S_{n,p}\\
 &\quad\Longleftrightarrow\quad
 \sup_{|\beta|\le1}\mathcal S^B_{n,p}(X,\beta)=S_{n,p}.
 \end{aligned}
\]
In particular, if $X$ is non-Hilbertian, then
\[
 S_{n,p}<\min_{|\beta|\le1}\mathcal S^B_{n,p}(X,\beta)
 \le\sup_{|\beta|\le1}\mathcal S^B_{n,p}(X,\beta)
 =S_{n,p}\sqrt{\NJ(X)}.
\]
\end{corollary}
\begin{proof}
The first supremum in \eqref{bj:slice} is over a fixed family of
continuous functions of $\beta$. Hence $\mathcal S^B_{n,p}(X,\cdot)$
is lower semicontinuous and attains its minimum on $[-1,1]$.
Taking $b=0$ gives the lower bound $S_{n,p}$ for every $\beta$.
Now apply Theorem~\ref{thm:fixedbj} at a minimizer and use the
second identity in \eqref{bj:slice}.
\end{proof}

We also compare the constrained constant with the unrestricted one.
Define the normalized loss
\begin{equation}\label{bj:loss}
 \mathcal D_X^B(\beta)=1-
 \frac{\mathcal S^B_{n,p}(X,\beta)^2}{S_{n,p}^2\NJ(X)}.
\end{equation}
This even function is independent of $n,p$ and $\Omega$.
Vanishing loss throughout $[-1,1]$ does not characterize Hilbert spaces.
Indeed, in $X=\ell_\infty^2$ take $a=(1,1)$ and $b=(1,-1)$. For
$|\beta|\le1$ the functional
\[
 \varphi_\beta(x_1,x_2)=\tfrac12(1+\beta)x_1+\tfrac12(1-\beta)x_2
\]
has norm one and satisfies $\varphi_\beta(a)=1$ and $\varphi_\beta(b)=\beta$. Thus
$a\perp_B(b-\beta a)$, and $Q_X(a,b)=2=\NJ(X)$. By \eqref{bj:slice},
$\mathcal D_X^B(\beta)=0$ throughout this interval, although the
constrained constant is $\sqrt2\,S_{n,p}$.
Proposition~\ref{bj:planes} relates the loss to the stability profile
on a family of planes, and Theorem~\ref{bj:powers} computes its leading
term for $L^s$.
\par\endgroup

{For homogeneous potentials, Theorem~\ref{thm:potential}
extends the Euclidean formula of Barbosa and Montenegro
\cite[Proposition~2.1]{bm}. Theorem~\ref{thm:six} shows that the same
factor $\sqrt{\NJ(X)}$ relates the sharp constants for pairs and for
scalar functions in five further inequalities.}

To study stability, assume $1<p<n$. In the scalar case Bianchi and Egnell \cite{be} proved
gradient stability for $p=2$. Figalli and Zhang \cite[Theorem~1.1]{fz}
obtained the optimal exponent $r=\max\{2,p\}$ for the full range of $p$.
We use their theorem to control the length of a map. The remaining issue
is to control its direction in the gradient norm.

Let $U_{\lambda,b}$ range over the positive scalar Aubin--Talenti
extremizers normalized by $\norm{\nabla U_{\lambda,b}}_p=1$. For
$0\ne w\in\D^{1,p}(\R^n;Y)$ set
\[
 d_Y(w)=\inf_{\lambda>0,\,b\in\R^n,\,z\in Y}
 \frac{\norm{D_Y(w-U_{\lambda,b}z)}_p}{\norm{D_Yw}_p}.
\]
This distance tests approximation by a single fixed direction.
For $\delta_Y$ we use the modulus of convexity on the unit sphere,
as defined in Section~\ref{sec:geo}.

\begin{theorem}[Gradient stability for Banach-valued maps]\label{thm:fz}
Let $Y$ be a nonzero real Banach space and $1<p<n$.
For $\alpha>0$, there exists $c>0$ such that
\begin{equation}\label{eq:fzquotient}
 \frac{\norm{D_Yw}_p}{\norm{w}_{L^q(\R^n;Y)}}-\frac{1}{S}
       \ge c\,d_Y(w)^\alpha
 \qquad\big(0\ne w\in\D^{1,p}(\R^n;Y)\big)
\end{equation}
if and only if $\alpha\ge r$ and $\delta_Y(s)\ge c_0s^\alpha$
for $0<s\le2$ with some $c_0>0$.
Convergence of the quotient to $1/S$ forces $d_Y(w)\to0$ along
every extremizing sequence if and only if $Y$ is uniformly convex.
\end{theorem}

For $Y=\R$ the quotient in \eqref{eq:fzquotient} has the normalization
of Figalli and Zhang \cite[Theorem~1.1]{fz}, whose sharp scalar constant
is $1/S$ in our notation. The sphere modulus of $\R$ is identically one
on $(0,2]$. Thus the least exponent is $r$, and this exponent persists
for precisely the targets with $\delta_Y(s)\ge c_0s^r$.
We use the scalar theorem in the proof of Theorem~\ref{thm:profile}.

For a single target norm, let $\Delta_Y(t)$ be the least relative deficit
among maps at relative gradient distance at least $t$ from all fixed-direction
Aubin--Talenti maps. Theorem~\ref{thm:profile} gives, for small $t$,
\begin{equation}\label{eq:overview}
 \begin{gathered}
 c\,\Phi_Y(ct)\le\Delta_Y(t)\le C\,\Phi_Y(Ct),\\
 \Phi_Y(t)=t^r\inf_{t\le s\le2}\frac{\delta_Y(s)}{s^r}.
 \end{gathered}
\end{equation}
Here $\delta_Y$ is the modulus of convexity and the constants depend
only on $n,p$. Strict convexity determines whether all extremizers have
fixed direction. Uniform convexity determines whether every extremizing
sequence approaches this family.

For the pair inequality we must also determine which directions nearly
maximize the von Neumann--Jordan quotient. Write $R=F/M$ and assume
that $Z=\{G=R=1\}$ is nonempty. The extremizers of
fixed direction are the maps $aU_{\lambda,b}z$ with $a>0$ and $z\in Z$,
where $U_{\lambda,b}$ is a normalized scalar extremizer. Denote the
relative gradient distance to this family by $d_Z$. Put
\[
 \eta(w)=1-\frac{\norm{F(w)}_q}{SM\norm{D_Gw}_p}\qquad(w\ne0).
\]

The stability profile for pairs is
$\Psi_X(t)=\inf\{\eta(w):w\ne0,\ d_Z(w)\ge t\}$. Write $f\sim g$
near zero if $c\,g(ct)\le f(t)\le C\,g(Ct)$ for all sufficiently small
$t>0$ with $0<c<1<C$. We use $\asymp$ for comparison by positive
multiples at the same argument. The restriction in \eqref{eq:njsobmod}
is pointwise, while the constraint in $\Psi_X$ involves a global
gradient distance. The next theorem relates these two measurements.

\begin{theorem}[Stability on normed planes]\label{thm:planes}
Let $1<p<n$ and $r=\max\{2,p\}$. Every real normed plane $X$ satisfies
\begin{equation}\label{eq:planar}
 \Psi_X(t)\sim\min\{t^r,\dNJ(X,t)\}.
\end{equation}
In particular $\Psi_X(t)>0$ for small $t>0$. If $\NJ(X)=1$ or $2$,
then $\Psi_X(t)\asymp t^r$.

Fix $1<\Lambda<2$. For every nondecreasing $f:(0,1]\to(0,\infty)$
with $f(t)\le t^r$, there is a real normed plane $X_f$ such that
\begin{equation}\label{eq:fixedNJ}
 \NJ(X_f)=\Lambda,\qquad d_{\rm BM}(X_f,\ell_2^2)=\sqrt{\Lambda},
 \qquad \dNJ(X_f,\cdot)\sim f,\qquad \Psi_{X_f}\sim f .
\end{equation}
The planes can be chosen with the same eight maximizing pairs in
fixed coordinates. Their squared norms are strongly convex with
Lipschitz gradients, with bounds independent of $f$.
\end{theorem}

Here $d_{\rm BM}$ denotes Banach--Mazur distance. For any $\gamma\ge r$,
taking $f(t)=t^\gamma$ gives least exponent $\gamma$ for the pair
inequality. Taking $t^\gamma/\log(e/t)$ gives all exponents strictly
larger than $\gamma$ and excludes $\gamma$ itself. With
$f(t)=t^r\exp(-1/t^2)$ no finite exponent works. These examples have
the same sharp Sobolev constant $S\sqrt{\Lambda}$.

Even when the least exponent is $r$, the constant in the remainder
term can vary. To compare directly with \eqref{eq:fzquotient}, write
\begin{equation}\label{eq:bestdef}
 \mathcal B_X(w)=\frac{\norm{D_Gw}_p}{\norm{F(w)}_q}-\frac1{SM}
 =\frac{\eta(w)}{SM(1-\eta(w))},\qquad
 b_r(X)=\inf_{d_Z(w)>0}\frac{\mathcal B_X(w)}{d_Z(w)^r}.
\end{equation}
We take the infimum over nonzero whole-space maps. The factor
$1/(1-\eta)$ is bounded near equality, and $d_Z\le1$, so both
deficits admit exactly the same powers.

\begin{corollary}\label{cor:decay}
For every $1<\Lambda<2$ there are uniformly convex, uniformly smooth
real planes $X_\eps$, $0<\eps\le\eps_0$, with $\NJ(X_\eps)=\Lambda$
and least exponent $r$, for which
\[
 b_r(X_\eps)\asymp_{n,p,\Lambda}\eps .
\]
Thus the sharp scalar exponent can persist without any positive
lower bound for the stability constant depending only on $n,p,\Lambda$.
\end{corollary}

Two geometric hypotheses allow us to use the same modulus in higher
dimensions. The first controls midpoints on the entire unit sphere.
The second only requires separation of the maximizing pairs.

\begin{theorem}\label{thm:njmod}
Let $1<p<n$, $r=\max\{2,p\}$ and $Z\ne\varnothing$.
If $\delta_X(s)\ge a s^r$ for $0<s\le2$ and some $a>0$, then
\[
 \Psi_X(t)\sim\min\{t^r,\dNJ(X,t)\}\qquad(t\downarrow0).
\]
If $Z$ is uniformly separated, that is,
$\inf_{z,z'\in Z,\ z\ne z'}G(z-z')>0$, then
$\eta(w_k)\to0$ implies $d_Z(w_k)\to0$ for every sequence of nonzero maps
if and only if $\dNJ(X,t)>0$ for every $0<t\le2$.
In particular, this criterion applies when $Z$ is finite.

Under either hypothesis, for $\alpha>0$ one has
\begin{equation}\label{eq:njpower}
 \begin{aligned}
 &\eta(w)\ge c\,d_Z(w)^\alpha
 \quad\text{for all nonzero }w\in\D^{1,p}(\R^n;E)\\
 &\qquad\Longleftrightarrow\qquad
 \alpha\ge r\quad\text{and}\quad
 \dNJ(X,t)\ge c_0t^\alpha\quad(0<t\le1),
 \end{aligned}
\end{equation}
where $c$ and $c_0$ denote positive constants.
\end{theorem}

The hypotheses matter. In Section~\ref{sec:examples} we show that
$\ell_\infty^2$ and $\ell_\infty^3$ have the same $\dNJ$ near zero.
The first has least stability exponent $r$, while the second admits
extremizing sequences that stay away from the fixed-direction family.
The obstruction is a line segment of maximizing pairs.

The following characterization is a special case of
Theorem~\ref{thm:criterion}. For $\alpha>0$, the estimate
$\eta(w)\ge c\,d_Z(w)^\alpha$ holds on the whole space if and only if
$\alpha\ge r$ and there is $a_0>0$ such that, for all $G$-unit
vectors $x,y$,
\begin{equation}\label{eq:overviewpair}
 1-R(x)\ge a_0\dist_G(x,Z)^\alpha,\qquad
 1-R\left(\frac{x+y}{2}\right)\ge a_0 G(x-y)^\alpha.
\end{equation}
The first condition controls the distance to the maximizing directions.
The second excludes long chords whose midpoints are too close to
attaining the maximum. The examples in Section~\ref{sec:examples} show
that these conditions are independent even at the qualitative level.

The same criterion holds for any norm-one operator $B$ that attains
its norm, with $R(x)=\norm{Bx}$ in the corresponding range space.
For the proof we construct an auxiliary norm at each scale from
linear functionals dominated by $R$. This allows us to control changes
of direction without imposing convexity conditions far from $Z$.

\begingroup
For $p=2$ we study both upper and lower bounds for the squared deficit.
We write
\[
 D=1-(1-\eta)^2,\qquad
 \beta_n(X)=\inf_{d_Z>0}\frac{D}{d_Z^2},\qquad
 \K(X)=\sup_{d_Z>0}\frac{D}{d_Z^2}.
\]
The lower bound quantifies the distance forced by a small deficit.
The reverse bound controls the deficit of a map close to the extremal
family. We obtain three results about these coefficients.

For the reverse inequality, an oscillating perturbation of a scalar bubble
gives an exact formula
for $\K(X)$ in terms of the norm at maximizing pairs
(Proposition~\ref{prop:upper}). For each $1<\Lambda<2$,
\begin{equation}\label{eq:introk}
 \{\K(X):\dim X=2,\ \NJ(X)=\Lambda\}
 =\left[\frac{\Lambda}{2-\Lambda},+\infty\right]
\end{equation}
in the extended real line. Moreover, for each finite value in this
interval, every profile allowed by Theorem~\ref{thm:planes} at $p=2$
can still be realized with that value of $\K(X)$
(Theorems~\ref{thm:range} and~\ref{thm:joint}).

Dolbeault, Esteban, Figalli, Frank and Loss \cite{deffl} obtained the
optimal order $1/n$ for scalar Sobolev stability. For pairs, suppose
there is a Hilbert norm $L$ on $E$ with $R\le L\le G$.
Theorem~\ref{thm:dim} yields
\[
 \beta_n(X)\asymp
 \min\left\{\frac1n,\
 \inf_{\substack{G(y)=1\\y\notin Z}}
       \frac{1-R(y)^2}{\dist_G(y,Z)^2}\right\}
\]
with absolute comparison constants. Both terms are needed, even on
a family of planes with the same von Neumann--Jordan constant.

We also ask when the optimal lower coefficient is attained.
For the scalar Bianchi--Egnell quotient, K\"onig proved a strict
gap below the local threshold \cite{k1} and the existence of a minimizer
\cite{k2}. The threshold is the lower limit of the quotient as the
relative distance to the extremal family tends to zero. What happens
when this limit equals the global infimum?

For each $n\ge3$ we construct two smooth, uniformly convex norms on
$\R^3$ for which the functions $G,F$ agree on a neighborhood of their
common set $Z$. The values of $\NJ$, $\K$ and $\beta_n$ agree
for these two spaces. In both cases $\beta_n$ is positive and equals
the local threshold. In one space the quotient $D/d_Z^2$
has a minimizer. In the other, every minimizing sequence approaches
the extremal family in relative gradient distance. In fact, for every
sufficiently small $t>0$ the latter space satisfies
\begin{equation}\label{eq:introrate}
 \inf_{d_Z(w)\ge t}\frac{D(w)}{d_Z(w)^2}
   =\beta_n+a\exp\!\left(-\frac1{2t^2-t^4}\right)
 \qquad(a>0).
\end{equation}
Changing the deficit can change attainment. Theorem~\ref{thm:attain}
gives separate constructions for $\eta/d_Z^2$ and for the quotient
in \eqref{eq:bestdef}, as well as a formula for each constrained infimum.

The final section compares dual planes, computes the modulus for
$\ell_\infty^d$ near zero, determines the powers for
$L^s$ targets and applies the estimates to a critical elliptic system.
{Theorems~\ref{bj:remainder} and~\ref{bj:powers} quantify, respectively, changes in the direction of a map and the loss caused by prescribing the two longitudinal coefficients.}
\par\endgroup

\section{Geometric preliminaries}\label{sec:geo}
We use $E=X\oplus_2 X$ with norm $G$ and write $\Lambda=M^2=\NJ(X)$.
The identity $T^2=I$ shows that $\norm{T}_{G\to G}=M$ and
$\norm{T^{-1}}_{G\to G}=M$. It follows that
\[
 M^{-1}G\le F\le MG,\qquad
 \Lambda^{-1}G\le R=F/M\le G .
\]
The set $Z$ may be empty in infinite dimensions. Whenever distances to
$Z$ occur below, we assume that $Z$ is nonempty. For finite-dimensional
spaces $X,Y$ of equal dimension we use
$d_{\rm BM}(X,Y)=\inf_J\norm J\norm{J^{-1}}$, with the infimum over
linear isomorphisms. The operator $J\oplus J$ intertwines the two
sum and difference transforms. Taking $Y$ Euclidean gives
$\sqrt{\NJ(X)}\le d_{\rm BM}(X,Y)$.

For a real Banach space $Y$, the modulus of convexity is
\[
 \delta_Y(s)=\inf_{\substack{\norm{x}_Y=\norm{y}_Y=1\\\norm{x-y}_Y\ge s}}
 \left(1-\left\|\frac{x+y}{2}\right\|_Y\right),\qquad 0<s\le2,
 \quad \delta_Y(0)=0.
\]
We use the sphere convention also for $Y=\R$. The space is uniformly
convex if $\delta_Y(s)>0$ for each $s>0$ in this interval.

We use Bochner weak derivatives and the closure of $C_c^\infty(\Omega;Y)$
in $W^{1,p}(\Omega;Y)$ for $W^{1,p}_0(\Omega;Y)$. Write
\[
 \D^{1,p}(\R^n;Y)=
 \{w\in L^q(\R^n;Y):\partial_j w\in L^p(\R^n;Y),\ 1\le j\le n\}.
\]
The coordinates on $\R^n$ are fixed. For a norm $L$ equivalent to the
given norm we write $D_Lw=(\sum_j L(\partial_jw)^2)^{1/2}$.

\begin{lemma}\label{lem:chain}
For a Banach-valued Sobolev map $w$, $|\partial_jL(w)|\le L(\partial_jw)$
almost everywhere. At almost every point where $w\ne0$,
$\partial_jL(w)=\varphi(\partial_jw)$ for every norming functional
$\varphi$ at $w$ with respect to $L$. The scalar function $L(w)$ has
zero boundary values if $w$ does.
\end{lemma}
\begin{proof}
See Arendt and Kreuter \cite[Corollary~4.6 and Theorem~6.7]{ak}.
For the pointwise assertion, on almost every coordinate line $w$ is
locally the primitive of its Bochner derivative and is differentiable
almost everywhere. The reverse triangle inequality gives the bound.
At a common differentiability point of $w$ and $L(w)$ the nonnegative
function $L(w)-\varphi(w)$ has a minimum for every functional norming
$w$ there. Its derivative vanishes, with no exceptional set depending
on $\varphi$.
\end{proof}

The scalar inequality applies to $L(w)$ by zero extension or, in the
homogeneous space, by a cutoff on $B_{2R}$ equal to one on $B_R$.
The additional gradient term has $L^p$ norm at most
$C\norm{L(w)}_{L^q(B_{2R}\setminus B_R)}$, which tends to zero.
This is the critical homogeneous version of the norm argument for
vector-valued embeddings in \cite{ak}.

For $1<p<n$ we write
\[
 U(x)=a_{n,p}(1+|x|^{p/(p-1)})^{-(n-p)/p},
 \quad \norm{\nabla U}_p=1,\qquad
 U_{\lambda,b}(x)=\lambda^{(n-p)/p}U(\lambda(x-b)).
\]
Here $a_{n,p}>0$, $\lambda>0$ and $b\in\R^n$. All nonzero scalar
extremizers are nonzero multiples of these functions
\cite{aubin,talenti,cnv}. We use the word bubble for such a function.
The cone obtained by adjoining zero is closed in the gradient norm,
as follows also by continuity of the Sobolev deficit.

\section{Sharp Sobolev inequalities and rigidity}\label{sec:sharp}

\begingroup
We first prove Theorem~\ref{thm:pair} for homogeneous potentials. Let $P:Y\to[0,\infty)$ be continuous, not
identically zero, and positively homogeneous of degree $q$. Assume
\[
 0<A:=\sup_{\norm z_Y=1}P(z)<\infty,\qquad
 R(y)=(P(y)/A)^{1/q},\qquad Z=\{z:\norm z_Y=R(z)=1\}.
\]
In fact continuity at zero gives $P\le1$ on a ball of radius $r_0>0$,
so homogeneity gives $A\le r_0^{-q}$ even in infinite dimensions.
\par\endgroup
No symmetry of $P$ is assumed. For $1<p<n$, let $U$ be the positive
radial scalar extremizer with $\norm{\nabla U}_p=1$ defined in Section~\ref{sec:geo}, and let $U_{\lambda,b}$ denote its translates
and critical dilates.

\begin{theorem}\label{thm:potential}
For $W^{1,p}_0(\Omega;Y)$ on any nonempty open set and for
$\D^{1,p}(\R^n;Y)$ on the whole space the sharp inequality is
\begin{equation}\label{eq:potential}
 \left(\int P(w)\,dx\right)^{1/q}
 \le S A^{1/q}\norm{D_Yw}_p .
\end{equation}
For $1<p<n$, a nonzero whole-space extremizer exists exactly when
$Z\ne\varnothing$. If $Y$ is strictly convex, all nonzero extremizers
are precisely $aU_{\lambda,b}z$ with $a>0$ and $z\in Z$.
\end{theorem}

\begin{proof}
With $\rho=\norm w_Y$ the successive bounds are
\begin{equation}\label{eq:chain}
 \norm{R(w)}_q\le\norm{\rho}_q\le S\norm{\nabla\rho}_p
 \le S\norm{D_Yw}_p .
\end{equation}
For the reverse bound use $w=fz$ with $f\ge0$ scalar and $z$ a unit
vector. Compactly supported scalar tests may be made nonnegative by
taking absolute values, and moved into a ball of $\Omega$ by translation
and dilation. Taking the two suprema independently gives sharpness.

Now let $1<p<n$ and suppose a nonzero map attains equality on
$\R^n$. Then $\rho=aU_{\lambda,b}$ by the scalar equality theorem
\cite{aubin,talenti,cnv}. Moreover $w/\rho\in Z$ and
$|\partial_j\rho|=\norm{\partial_jw}_Y$ almost everywhere for each $j$.
Conversely any $z\in Z$ gives equality by the product construction.
If $Y$ is strictly convex, a norming functional at $w$ takes value one
on both $w/\rho$ and $\partial_jw/\partial_j\rho$ wherever the latter
is defined. These vectors coincide. Where $\partial_j\rho=0$,
$\partial_jw=0$. Thus $w/\rho$ has zero weak gradient locally, since
$\rho$ is positive and $C^1$. Connectedness gives a single direction.
\end{proof}

For $p=2$, $n\ge3$ and $Y=\R^k$ Euclidean, squaring
\eqref{eq:potential} gives in the notation of Barbosa and Montenegro
\cite[Proposition~2.1]{bm}
\[
 A_0(n,P)=A^{2/2^*}A_0(n),\qquad A_0(n)=S_{n,2}^2 .
\]
The maximizing direction and the positive scalar factor above also
give their Euclidean classification of extremal maps. Theorem~\ref{thm:potential}
allows general $p$ and arbitrary Banach targets for the sharp constant.
The additional rigidity assumption concerns only the equality case.
Gluck \cite[Lemma~3.2]{gluck} obtains a related factorization for
anisotropic systems. With identity coefficient matrix his gradient
energy is $\sum_i\int|\nabla w_i|^p$. For $Y=\ell_p^k$ the energy
$\int(D_Yw)^p$ used here generally differs from it when $p\ne2$,
since the order of the $\ell_2$ and $\ell_p$ norms is reversed.

\begin{proof}[Proof of Theorem~\ref{thm:pair}]
Take $Y=(E,G)$ and $P=F^q$. Then $A=M^q$ and $R=F/M$, proving
\eqref{eq:main}. If $M=1$, the inequalities $G/M\le F\le MG$ imply
the parallelogram identity. The assertion follows from \cite{jvn}.
Conversely, the parallelogram identity gives $M=1$.
\end{proof}

This specialization is also the operator identity $K_B=S\norm B$ for the
best coefficient in $\norm{Bw}_{L^q}\le K_B\norm{D_Yw}_p$ and a bounded
linear map $B$ between Banach spaces. Take $P(y)=\norm{By}^q$ when
$B\ne0$. In particular, testing \eqref{eq:main} on a scalar extremizing
sequence times $((a-b)/2,(a+b)/2)$ yields
\[
 \norm a_X^2+\norm b_X^2
 \le 2\NJ(X)\left(\left\|\frac{a-b}{2}\right\|_X^2+
                      \left\|\frac{a+b}{2}\right\|_X^2\right).
\]
This is the generalized parallelogram inequality in
\cite[Eq.~(5.1)]{niculescu}. The reverse implication uses it pointwise
and then applies the scalar inequality to $G(w)$.

At $p=1$ a nonzero extremizer would give one for the scalar
$W^{1,1}$ inequality. For $0<t<\operatorname{ess\,sup}\rho$ split
$\rho$ into $\min(\rho,t)$ and $(\rho-t)_+$. Their gradient lengths
add almost everywhere. Equality forces proportionality in the
$L^q$ triangle inequality, impossible for these two nonzero functions
with disjoint gradient supports. For $p>1$, zero extension rules out
attainment if $|\R^n\setminus\Omega|>0$, since a positive scalar
extremizer cannot vanish on this complement.

For $1<p<n$, we now characterize the
maximizing directions that force rigidity. In the next proposition
let $R$ be a seminorm with $R\le\norm{\cdot}_Y$ and $Z\ne\varnothing$.
This includes $R=F/M$ on $(E,G)$ whenever $Q_X$ attains its supremum.

\begin{proposition}\label{prop:extreme}
All nonzero extremizers of \eqref{eq:potential} on the whole space have
fixed direction if and only if every $z\in Z$ is an extreme point of
the closed unit ball of $Y$.
\end{proposition}
\begin{proof}
Suppose first that all points of $Z$ are extreme. For an extremizer put
$f=\norm w_Y$ and $e=w/f$. On almost every line parallel to a coordinate
axis, $e$ is continuous with values in the closed set $Z$ and
$\norm{w'}_Y=|f'|$ almost everywhere. On the decreasing half of the
scalar profile take $t<s$. Then
\[
 e(t)=\frac{f(s)}{f(t)}e(s)+
 \left(1-\frac{f(s)}{f(t)}\right)\frac{w(t)-w(s)}{f(t)-f(s)} .
\]
The last quotient lies in the closed unit ball by integration.
Extremality gives $e(t)=e(s)$. Interchanging the points on the
increasing half gives the same conclusion. Continuity joins the two
halves, so all partial derivatives of $e$ vanish and $e$ is constant.

Conversely write $z=(x+y)/2\in Z$ with distinct $x,y$ in the unit ball.
By Hahn--Banach there is a linear functional $\varphi$ with
$|\varphi|\le R$ and $\varphi(z)=1$. It takes value one on both
endpoints, so both have $Y$-norm one. Put $d=(x-y)/2$ and choose $0<a<\max U$.
For $w=Uz+(U-a)_+d$ this functional gives $R(w)\ge U$ and
$D_Yw=|\nabla U|$ almost everywhere. Equality follows from
\eqref{eq:chain}. The direction varies since $x$ and $z$ cannot be
collinear.
\end{proof}

In particular, for $R=\norm{\cdot}_Y$, fixed direction of all
extremizers is equivalent to strict convexity. For the pair problem
the corresponding condition concerns only the maximizing directions.

\begin{proof}[Proof of Theorem~\ref{thm:fixedbj}]
In a Hilbert space every quotient in the first line of
\eqref{bj:slice} equals one by the parallelogram identity.
Conversely, suppose $\mathcal S^B_{n,p}(X,\beta_0)=S_{n,p}$.
Replacing $b$ by $-b$ in \eqref{bj:slice} shows that the constant
is even in $\beta_0$. With $\beta=|\beta_0|$ we therefore have
\[
 \norm{a+b}^2+\norm{a-b}^2\le 2\norm a^2+2\norm b^2
 \qquad\text{whenever }a\perp_B(b-\beta a).
 \tag{*}\label{eq:fixedbjtest}
\]
Here and throughout this proof $\norm{\cdot}$ is the norm of $X$.
We show that every two-dimensional subspace is Euclidean. This
suffices by the parallelogram law, and the one-dimensional case
is immediate.

On a fixed plane choose unit vectors $x,y$ maximizing the absolute
value of a nonzero alternating bilinear form. Such a pair exists by compactness.
After rescaling the form we have
\[
 [x,y]=1,\qquad |[v,w]|\le\norm v\,\norm w .
\]
In particular, $x\perp_B y$ and $y\perp_B x$, since adding a multiple
of one vector to the other preserves the determinant.

For any unit vectors $u\perp_B v$ in the plane put
$g_{u,v}(t)=\norm{tu+v}^2-t^2$ for $t\in\R$. This function is
nonnegative by orthogonality. If $\beta>0$, take $a=tu/\beta$ and
$b=tu+v$ in \eqref{eq:fixedbjtest}. Subtracting the quadratic terms gives
\[
 g_{u,v}(t)\ge
 \frac{g_{u,v}((1+1/\beta)t)+g_{u,v}((1-1/\beta)t)}{2}.
 \tag{**}\label{eq:fixedbjrec}
\]

Suppose first that $0\le\beta<1$. Consider
\[
 P(t)=\sum_{\sigma=\pm1}
 \big(\norm{tx+\sigma y}^2+\norm{ty+\sigma x}^2\big)-4(1+t^2).
\]
Since $[tx+\sigma y,ty-\sigma x]=1+t^2$, the product of the
two corresponding norms is at least $1+t^2$. The arithmetic--geometric
mean inequality and the triangle inequality give
$0\le P(t)\le8|t|$. For $\beta=0$, applying \eqref{eq:fixedbjtest} to
$(tx,y)$ and $(ty,x)$ gives $P(t)\le0$. For $0<\beta<1$, the function
$P$ equals $\sum_{\sigma=\pm1}(g_{x,\sigma y}+g_{y,\sigma x})-4$.
It therefore satisfies \eqref{eq:fixedbjrec}. With $k=1+1/\beta>2$,
nonnegativity gives
\[
 0\le P(t)\le 2^m P(t/k^m)\le 8|t|(2/k)^m\longrightarrow0 .
\]
Thus $P(t)=0$ in both cases. Equality in the two arithmetic--geometric
mean inequalities forces all four squared norms to equal $1+t^2$.
In particular $\norm{tx+y}^2=1+t^2$ for all $t$, so the plane is
Euclidean in the basis $(x,y)$.

Suppose now that $\beta\ge1$. For each $\varepsilon>0$ the function
$g_{u,v}(t)+\varepsilon t$ on $[0,\infty)$ tends to infinity and
satisfies \eqref{eq:fixedbjrec}, since both arguments are nonnegative and
their mean is $t$. Let $t_0$ be its largest minimizer. If $t_0>0$,
then \eqref{eq:fixedbjrec} forces $(1+1/\beta)t_0$ to be a minimizer as well.
Thus $t_0=0$. Letting $\varepsilon\downarrow0$ gives
$g_{u,v}(t)\ge g_{u,v}(0)=1$ for $t\ge0$. Replacing $u$ by $-u$
and using homogeneity yields
\[
 \norm{su+tv}^2\ge s^2+t^2
 \qquad(s,t\in\R,\ \norm u=\norm v=1,\ u\perp_B v).
\]
For any unit vector $u$ choose a unit vector $v$ in the kernel of
a norming functional of $u$ on the plane, so $u\perp_B v$. In the basis $(u,v)$ the
coordinate columns of $x,y$ thus have Euclidean lengths at most one.
The absolute determinant of these columns is $1/|[u,v]|\ge1$.
Equality in Hadamard's inequality forces the columns to be
orthonormal. Hence $u$ has Euclidean length one in the fixed basis
$(x,y)$. As $u$ was arbitrary, the norm in this basis is Euclidean.
\end{proof}

The factor $\sqrt{\NJ(X)}$ also occurs in five other sharp inequalities.
We state the six formulas together to make the role of the two norms
explicit. Throughout this comparison $n\ge2$ and the exponents are
local to each row of Table~\ref{tab:six}. We take
$w=(u,v)\in C_c^\infty(\R^n;E)$. For the trace inequality we use
restrictions of these maps to the closed half-space
$\overline{\R^n_+}=\{x_n\ge0\}$, with $\operatorname{Tr}w(x')=w(x',0)$.
All unqualified integral norms are taken on $\R^n$.

For the fractional and Morrey inequalities, respectively, set
\[
 \begin{aligned}
 {}[w]_{s,p;G}
 &=\left(\int_{\R^n}\!\int_{\R^n}
       \frac{G(w(x)-w(y))^p}{|x-y|^{n+sp}}\,dx\,dy\right)^{1/p},\\
 {}[w]_{\alpha;F}
 &=\sup_{x\ne y}\frac{F(w(x)-w(y))}{|x-y|^\alpha}.
 \end{aligned}
\]
For the fractional inequality take $0<s<1$, $1<p<n/s$ and
$p_s^*=np/(n-sp)$. For Morrey's inequality take $n<p<\infty$
and $\alpha=1-n/p$. In the other four rows take $1<p<n$ and write
\[
 p^*=\frac{np}{n-p},\qquad
 p_\beta^*=\frac{p(n-\beta)}{n-p}\quad(0<\beta<p),\qquad
 p_{\rm tr}=\frac{p(n-1)}{n-p}.
\]
In the Gagliardo--Nirenberg row, $1\le q<r<p^*$ and $0<\theta<1$
is determined by
\[
 \frac1r=\theta\left(\frac1p-\frac1n\right)+\frac{1-\theta}{q}.
\]
For each row the scalar inequality is obtained by taking real-valued
$f$ in the same test class and replacing both $F$ and $G$ by absolute
value, so that $D_Gw$ becomes $|\nabla f|$. Denote the scalar best
constants, in order, by $S_{n,p}$, $S_{n,s,p}$, $H_{n,p,\beta}$,
$T_{n,p}$, $A_{n,p,q,r}$ and $M_{n,p}$. These constants multiply the
right-hand side in norm form. For background on the scalar inequalities,
see \cite{aubin,talenti,cnv} for Sobolev and interpolation inequalities,
\cite{dnpv,dengtian} for the fractional and weighted cases,
\cite{nazaret} for traces and \cite{hyndseuffert} for Morrey's inequality.

The exponent in the weighted row follows from H\"older's inequality,
\[
 \int_{\R^n}\frac{|f|^{p_\beta^*}}{|x|^\beta}\,dx
 \le\left(\int_{\R^n}\frac{|f|^p}{|x|^p}\,dx\right)^{\beta/p}
    \left(\int_{\R^n}|f|^{p^*}\,dx\right)^{1-\beta/p}.
\]
Hardy's inequality and the Sobolev inequality give finiteness of
$H_{n,p,\beta}$. Similarly, interpolation between $L^q$ and $L^{p^*}$
gives finiteness of $A_{n,p,q,r}$. In both cases we use the optimal
scalar constant defined by the supremum of the corresponding quotient.

\begin{theorem}[Sharp constants for related functional inequalities]\label{thm:six}
Let $X$ be a nonzero real Banach space. In each row of
Table~\ref{tab:six}, the quantity in the second column is bounded by
the product of the last two columns, with the optimal constant shown.
In particular, each of the six inequalities separately gives the identity
\begin{equation}\label{eq:sixratio}
 \NJ(X)=
 \left(\frac{\text{best constant for pairs of $X$-valued maps}}
 {\text{best constant for scalar functions}}\right)^2 .
\end{equation}
In each case the two constants agree if and only if $X$ is a Hilbert space.
\end{theorem}

\begin{center}
\begin{minipage}{\linewidth}
\refstepcounter{table}\label{tab:six}
\centering\small
\textsc{Table \thetable.} Sharp constants for $F$ and $G$. See \eqref{eq:variants} for other geometric constants.\par
\smallskip
\setlength{\tabcolsep}{3pt}
\renewcommand{\arraystretch}{1.63}
\begin{tabular*}{\linewidth}{@{\extracolsep{\fill}}lccc@{}}
\hline
Inequality & Left-hand side & Right-hand factor & Sharp constant\\
\hline
Sobolev & $\norm{F(w)}_{p^*}$ & $\norm{D_Gw}_p$
 & $S_{n,p}\sqrt{\NJ(X)}$\\
Fractional Sobolev & $\norm{F(w)}_{p_s^*}$ & $[w]_{s,p;G}$
 & $S_{n,s,p}\sqrt{\NJ(X)}$\\
Hardy--Sobolev & $\norm{F(w)}_{L^{p_\beta^*}(|x|^{-\beta}dx)}$
 & $\norm{D_Gw}_p$ & $H_{n,p,\beta}\sqrt{\NJ(X)}$\\
Trace & $\norm{F(\operatorname{Tr}w)}_{L^{p_{\rm tr}}(\R^{n-1})}$
 & $\norm{D_Gw}_{L^p(\R^n_+)}$ & $T_{n,p}\sqrt{\NJ(X)}$\\
Gagliardo--Nirenberg & $\norm{F(w)}_r$
 & $\norm{D_Gw}_p^\theta\,\norm{G(w)}_q^{1-\theta}$
 & $A_{n,p,q,r}\sqrt{\NJ(X)}$\\
Morrey & $[w]_{\alpha;F}$ & $\norm{D_Gw}_p$
 & $M_{n,p}\sqrt{\NJ(X)}$\\
\hline
\end{tabular*}
\end{minipage}
\end{center}

\begin{proof}
For the first five rows put $\rho=G(w)$. We have $F(w)\le M\rho$
and $|\nabla\rho|\le D_Gw$ by Lemma~\ref{lem:chain}. At the boundary,
$\operatorname{Tr}\rho=G(\operatorname{Tr}w)$. For the fractional
seminorm the reverse triangle inequality gives
\[
 |\rho(x)-\rho(y)|\le G(w(x)-w(y)),\qquad
 [\rho]_{s,p}\le [w]_{s,p;G}.
\]
Applying the scalar inequality to $\rho$ now gives the claimed bound in
each of these rows. In particular the lower-order factor in the
interpolation inequality is exactly $\norm{\rho}_q^{1-\theta}$.

To justify these scalar tests, mollify the compactly supported Lipschitz
function $\rho$ on $\R^n$ before restricting to the half-space when
needed. The approximants converge uniformly and in $W^{1,p}$, with
a common compact support and a uniform Lipschitz bound. This gives
convergence of the traces and of the weighted norms since $\beta<n$.
For the fractional seminorm, dominated convergence applies to the
difference quotients. Indeed, their $p$th powers including the kernel
are bounded by a constant times
$\min\{1,|x-y|^p\}|x-y|^{-n-sp}$ on the set where at least one variable
belongs to the common support, and vanish elsewhere.

For Morrey's inequality fix $x\ne y$ and choose $\varphi\in E^*$ of
dual norm one with respect to $G$ such that
$\varphi(w(x)-w(y))=G(w(x)-w(y))$. The scalar inequality applied to
$\varphi\circ w$ gives
\[
 F(w(x)-w(y))
 \le M |\varphi(w(x))-\varphi(w(y))|
 \le M M_{n,p}|x-y|^\alpha\norm{D_Gw}_p .
\]
Taking the supremum proves the final bound.

For sharpness take $w=fz$ with $0\ne z\in E$ and a nonzero real scalar
test $f$. In every row the left-hand side acquires the factor $F(z)$
and the right-hand factor acquires $G(z)$. In the interpolation row
the exponents add to one. Taking the two suprema independently gives
the scalar best constant multiplied by $\sup_{z\ne0}F(z)/G(z)=M$.
This argument requires no maximizer for either supremum.
Equation~\eqref{eq:sixratio} follows, and the last assertion is the
Jordan--von Neumann characterization \cite{jvn}.
\end{proof}

The bounds extend by continuity to the completions in the right-hand
norms, using $\norm{D_Gw}_p+\norm{G(w)}_q$ for Gagliardo--Nirenberg
and H\"older functions modulo constants as the target for Morrey.
Sharpness follows from the original test class.

The same argument also explains how other geometric constants arise.
Write $d_\pm(t)=\norm{a\pm tb}_X$, $d_\pm=d_\pm(1)$, and let $S_X$ be the
unit sphere of $X$, with $\dim X\ge2$. Following \cite[p.~136]{amp}, we write the
Zb\u{a}ganu and modified von Neumann--Jordan constants as
\[
 C_Z(X)=\sup_{(a,b)\ne(0,0)}\frac{d_+d_-}{G(a,b)^2},
 \qquad C'_{\rm NJ}(X)=\sup_{a,b\in S_X}\frac{d_+^2+d_-^2}{4}.
\]
For the James constant and the modulus of smoothness we use
\[
 J(X)=\sup_{a,b\in S_X}\min\{d_+,d_-\},\qquad
 \rho_X(t)=\sup_{a,b\in S_X}\frac{d_+(t)+d_-(t)}2-1
 \quad(t\ge0).
\]
In the smooth test classes of Table~\ref{tab:six}, retain the right-hand
factor and replace $F(a,b)$ on the left by the expression in the second column.
The third column gives the multiplier of the scalar best constant.
The references identify the geometric quantities used in each row.
\begin{equation}\label{eq:variants}
\renewcommand{\arraystretch}{1.48}
\setlength{\arraycolsep}{6pt}
\begin{array}{@{}lccc@{}}
 \text{Inequality} & \text{Pair expression} & \text{Multiplier} & \text{Source}\\
 \hline
 \text{Fractional Sobolev} & \sqrt{d_+d_-/2} & \sqrt{C_Z(X)} & \text{\cite{zbaganu}}\\
 \text{Hardy--Sobolev or Morrey} & \min\{d_+,d_-\} & J(X)/\sqrt2 & \text{\cite[p.~102]{gaolau}}\\
 \text{Trace} & F(a,b) & \sqrt{C'_{\rm NJ}(X)} & \text{\cite{amp,gaopyth}}\\
 \text{Gagliardo--Nirenberg} & (d_+(t)+d_-(t))/2 & (1+\rho_X(t))/\sqrt2 & \text{\cite[p.~241]{lind}}\\
 \text{Morrey} & d_+/2 & (1-\delta_X(\varepsilon))/\sqrt2 & \text{\cite{clarksonuc,hanner}}
\end{array}
\end{equation}
The first row allows arbitrary pairs. In all other rows require
$\norm a_X=\norm b_X$, with the additional condition
$d_-\ge\varepsilon\norm a_X$ in the last row, where $0<\varepsilon\le2$.
These conditions apply to the values of $w$, to its boundary values
for the trace inequality, and to every increment $w(x)-w(y)$ for
Morrey's inequality. 
Dividing the pair expression by $G(a,b)$ and taking the supremum
over admissible nonzero pairs gives the stated multiplier. The pointwise bound
gives the upper estimate as in Theorem~\ref{thm:six}, and $w(x)=f(x)(a,b)$
preserves all the stated constraints and proves sharpness. For equal
lengths, $G(a,b)=\sqrt2\,\norm a_X$ accounts for the normalization.

\medskip
\noindent\emph{Example.}
Even taken together, the six sharp constants in Table~\ref{tab:six}
do not determine all the constants in \eqref{eq:variants}. Consider the
dual pair of planes in \cite[Examples~2 and~3]{amp}. Under the usual
coordinate pairing, their norms are
\[
 \bigl(\norm{x}_X,\norm{x}_{X^*}\bigr)=
 \begin{cases}
  (\norm{x}_2,\norm{x}_2), & x_1x_2\ge 0,\\
  (\norm{x}_\infty,\norm{x}_1), & x_1x_2<0 .
 \end{cases}
\]
By \cite[p.~148]{amp}, $\NJ(X)=\NJ(X^*)=3/2$, so Theorem~\ref{thm:six}
gives the same multiplier $\sqrt{3/2}$ for both spaces in every row of
Table~\ref{tab:six}. Substituting the values of $C_Z$ and $C'_{\rm NJ}$
from the same source into \eqref{eq:variants} gives
\[
 \renewcommand{\arraystretch}{1.4}
 \setlength{\arraycolsep}{10pt}
 \begin{array}{@{}lcc@{}}
  \text{Sharp constant in \eqref{eq:variants}} & X & X^*\\
  \hline
  \text{Fractional Sobolev} & \sqrt{3/2}\,S_{n,s,p} & 2^{1/4} S_{n,s,p}\\
  \text{Trace, $\norm{\operatorname{Tr}u}=\norm{\operatorname{Tr}v}$ pointwise} &
  \frac{1+\sqrt{2}}{2}\,T_{n,p} & \sqrt{3/2}\,T_{n,p}
 \end{array}
\]
For these two variants, passing from $X$ to $X^*$ strictly decreases
the fractional Sobolev constant and strictly increases the trace constant.

\section{Quantitative stability}\label{sec:stability}
We return to $1<p<n$ and $q=np/(n-p)$.
Consider a nonzero real Banach space $Y$ with the same norm in the
potential and in the gradient. With the notation of Section~\ref{sec:geo},
let
\[
 \mathcal M_Y=\{U_{\lambda,b}z:\ \lambda>0,\ b\in\R^n,\ z\in Y\}.
\]
We measure the distance to this cone even when other extremizers exist.
For $w\ne0$ write
\[
 \eta_Y(w)=1-\frac{\norm{w}_{L^q(\R^n;Y)}}{S\norm{D_Yw}_p},
 \qquad
 \Delta_Y(t)=\inf_{w\ne0,\,d_Y(w)\ge t}\eta_Y(w),
\]
where $d_Y$ is the relative gradient distance from the introduction.
For $0<t\le2$ let $r=\max\{2,p\}$ and set

\begin{equation}\label{prof:phi}
 \Phi_Y(t)=t^r\inf_{t\le s\le2}\frac{\delta_Y(s)}{s^r}.
\end{equation}

Taking $s=2$ gives $\Phi_Y(t)\le(t/2)^r$. The ratio
$\Phi_Y(t)/t^r$ is nondecreasing.

\begin{theorem}\label{thm:profile}
There are constants $c\in(0,1)$, $C>1$ and $t_0>0$, depending only
on $n,p$, such that for every $Y$ as above,
\[
 c\,\Phi_Y(ct)\leq\Delta_Y(t)\leq C\,\Phi_Y(Ct)
 \qquad (0<t\leq t_0).
\]
\end{theorem}

The factor $(t/s)^p$ for $p\geq2$ comes from placing a change of
direction of size $s$ on a portion of the bubble carrying a fraction
$(t/s)^p$ of its gradient energy. For $p<2$ a short subchord of a
nearly flat chord gives the factor $(t/s)^2$.

\begin{lemma}\label{prof:poincare}
Let $f$ be a positive multiple of $U_{\lambda,b}$. If
$v\in W^{1,p}_{\rm loc}(\R^n;Y)$ and $fD_Yv\in L^p$, there exists
$z\in Y$ such that
\[
 \norm{|\nabla f|\,\norm{v-z}_Y}_p\leq C_{n,p}\norm{fD_Yv}_p .
\]
\end{lemma}

\begin{proof}
By scaling it suffices to take $f=U$. The equation
$-\Delta_p U=S^{-q}U^{q-1}$ yields
\[
 \operatorname{div}(U|\nabla U|^{p-2}\nabla U)
   =|\nabla U|^p-S^{-q}U^q .
\]
Choose $R$ depending only on $n,p$ so that
$S^{-q}U^q\leq|\nabla U|^p/2$ outside $B_R$, which is possible
since $U^q/|\nabla U|^p$ is a constant times $|x|^{-p/(p-1)}$.
Take $z$ to be the Bochner average of $v$ on $B_R$ and
$h=\norm{v-z}_Y$. On this ball,
\[
 \int_{B_R}U^q h^p\leq C_{n,p}\int_{B_R} U^p(D_Yv)^p .
\]
Indeed, $U$ is bounded above and below there and the usual proof of
Poincar\'e's inequality by integration over segments applies to $Y$.
For smooth maps one bounds $\norm{v(x)-v(y)}_Y$ by
\mbox{$|x-y|\int_0^1 D_Yv((1-t)x+ty)\,dt$}, uses Jensen's inequality and
integrates in $x$ for $t\leq1/2$ and in $y$ for $t\geq1/2$.
Local mollification gives the general case.

Multiply the divergence identity by $h^p$ on $B_L$ for $L>R$.
The outward flux is nonpositive, and $|\nabla h|\leq D_Yv$.
Thus, with $I_L=\int_{B_L}|\nabla U|^p h^p$,
\[
 I_L\leq \tfrac12 I_L+C_{n,p}\norm{UD_Yv}_p^p
           +pI_L^{(p-1)/p}\norm{UD_Yv}_p .
\]
The integration by parts holds for almost every $L$ by radial
cutoffs, since $h^p\in W^{1,1}_{\rm loc}$ and the flux is locally
bounded. Young's inequality and passage to the limit prove the claim.
\end{proof}

\begin{proof}[Proof of the lower bound in Theorem~\ref{thm:profile}]
Normalize $\norm{D_Yw}_p=1$ and write $\eps=\eta_Y(w)$,
$D=D_Yw$, $\rho=\norm{w}_Y$ and $g_j=\norm{\partial_jw}_Y$.
All constants in the proof depend only on $n,p$. We may suppose that
$\eps$ is small, since $\Phi_Y(t)\leq t^r$. The inequalities
\[
 1-\eps=\norm{\rho}_q/S\leq\norm{\nabla\rho}_p\leq1
\]
imply that the scalar deficit
$S\norm{\nabla\rho}_p/\norm{\rho}_q-1$ is at most
$\eps/(1-\eps)$. By Figalli and Zhang \cite[Theorem~1.1]{fz},
choosing a near-minimizer when $\eps>0$, we obtain a positive
bubble $f$ such that
\begin{equation}\label{prof:fz}
 \norm{\nabla(\rho-f)}_p\leq C\eps^{1/r}.
\end{equation}
A negative bubble cannot approximate the nonnegative $\rho$ in $L^q$
at this scale. For $\eps=0$ take $f=\rho$ using scalar equality.

Set $e=w/\rho$ where $\rho>0$ and $e=0$ elsewhere. For $g_j>0$ let
\[
 b_j=\frac{\norm{\partial_jw-e\partial_j\rho}_Y}{g_j},
 \qquad
 d\mu(x,j)=D^{p-2}g_j^2\,dx,\quad 1\leq j\leq n .
\]
We set $b_j=0$ when $g_j=0$ and the density to zero when $D=0$.
The measure $\mu$ on $\R^n\times\{1,\ldots,n\}$ is a probability.
On $\{\rho=0\}$ all derivatives vanish almost everywhere, by absolute
continuity on coordinate lines and differentiation at density points
of the zero set. At almost every remaining point take any norming
functional $\varphi$ at $e$. By Lemma~\ref{lem:chain},
$\varphi(\partial_jw)=\partial_j\rho$. Choose the sign of
$y=\pm\partial_jw/g_j$ so that $\varphi(y)=|\partial_j\rho|/g_j=\alpha$.
Then $b_j=\norm{y-\alpha e}_Y\leq2\norm{y-e}_Y$. Extending
$\delta_Y$ by $\delta_Y(0)=0$ gives
\[
 \delta_Y(b_j/2)\leq1-\left\|\frac{y+e}{2}\right\|_Y
 \leq\frac{1-\alpha}{2}\leq\frac{1-\alpha^2}{2}.
\]
Consequently
\begin{equation}\label{prof:angular}
 \int\delta_Y(b_j/2)\,d\mu
 \leq\tfrac12\int_{\{D>0\}}D^{p-2}(D^2-|\nabla\rho|^2)
 \leq C\int_{\R^n}(D^p-|\nabla\rho|^p)\leq C\eps .
\end{equation}
Here $1-u^2\leq C_p(1-u^p)$ on $[0,1]$.

Write $B=(\int b_j^r\,d\mu)^{1/r}$. We have
\[
 \left\|\left(\sum_j g_j^2 b_j^2\right)^{1/2}\right\|_p\leq B.
\]
For $p\geq2$ apply Jensen's inequality with the weights $g_j^2/D^2$
at each point. For $p<2$ use concavity of $u^{p/2}$ with respect to
the probability $D^p\,dx$. To recover a single vector, set $v=w/f$.
The identity
\[
 f\partial_jv=\partial_jw-e\partial_j\rho
        +e\partial_j(\rho-f)+e(f-\rho)\frac{\partial_j f}{f}
\]
together with $|\nabla f|/f\leq(n-p)/((p-1)|x-b|)$, where $b$ is
the center of $f$, gives
$\norm{fD_Yv}_p\leq B+C\eps^{1/r}$ by Hardy's inequality and
\eqref{prof:fz}. Lemma~\ref{prof:poincare} applied to $v$ now yields
\begin{equation}\label{prof:dist}
 d_Y(w)\leq\norm{D_Y(w-fz)}_p\leq C_0(B+\eps^{1/r})
\end{equation}
for some $z\in Y$. If $d_Y(w)\geq t$, either
$\eps\geq(t/(2C_0))^r$ or $B\geq t/(2C_0)$. In the latter case
put $u=t/(8C_0)$, increasing $C_0$ to at least one. Then
$\int_{\{b_j/2\geq u\}}(b_j/2)^r\,d\mu\geq(2^r-1)u^r$.
On this set $\delta_Y(b_j/2)\geq\Phi_Y(u)(b_j/(2u))^r$.
Integration and \eqref{prof:angular} finish the lower bound.
\end{proof}

\begin{proof}[Proof of the upper bound in Theorem~\ref{thm:profile}]
For each sufficiently small $\tau>0$ we construct maps at distance
at least $c_0\tau$, with $c_0$ independent of $Y$. We first treat the
scalar term $\tau^r$. Scalar examples extend to any $Y$ by multiplication
by a unit vector, since applying its norming functional to a vector
bubble produces a scalar bubble or zero.

For $p\geq2$ choose $a\in(0,\max U)$ so that
$\int_{\{U>a\}}|\nabla U|^p=\tau^p$. This choice is possible by
radial monotonicity and continuity. Set $w=U-2(U-a)_+$.
Then $\norm{\nabla w}_p=1$. Testing the scalar equation with
$(U-a)_+$ and using H\"older's inequality gives
\[
 \norm{w}_q S^{q-1}\geq\int U^{q-1}w=S^q(1-2\tau^p).
\]
In the inner ball $\{U>a\}$ the radial derivative of $w$ about zero
is $|\nabla U|$. Every positive scalar bubble with center $b$ has
nonpositive radial derivative where $x\cdot b\leq0$, a set carrying
at least half of the gradient energy of that ball. For a negative
bubble use the same half-space outside the ball, where the two signs
are reversed. This proves $d_{\R}(w)\geq 2^{-1/p}\tau$ for small $\tau$.

For $1<p<2$ choose a smooth $\chi$ compactly supported in $(1,3)$,
positive on one subinterval and negative on another. Put
$w=U+\tau x_1\chi(|x|)$. On the support of the perturbation $U$ and
$|\nabla U|$ are bounded away from zero. The first variations vanish
by reflection in $x_1=0$, so Taylor's formula gives
$\eta_{\R}(w)\leq C\tau^2$ and $\norm{\nabla w}_p\to1$.
For any scalar bubble $v$, the difference
$v(x_1,x')-v(-x_1,x')$ has a fixed weak sign on $x_1>0$.
The corresponding difference for $w$ is $2\tau x_1\chi(|x|)$.
Its positive and negative parts on this half-space both have $L^q$
norm at least $c\tau$. It follows that $\norm{w-v}_q\geq c\tau$,
which gives the required gradient distance by Sobolev's inequality.

We next describe the construction for a chord of the unit sphere.
Take unit vectors $x,y$ with $\norm{x-y}_Y\geq s$, $0<s\leq2$, and put
\[
 m=(x+y)/2,\qquad d=(x-y)/2,\qquad \eta=1-\norm{m}_Y .
\]
Suppose $\eta\leq1/2$. Choose a norming functional at $m$ and, by
interchanging the endpoints if necessary, make its value on $d$
nonnegative. For $0<\theta\leq1/2$ choose $a$ as above with
$\int_{\{U>a\}}|\nabla U|^p=\theta$. Define
\[
 w=Um+(U-a)_+d .
\]
The chosen functional gives $\norm{w}_Y\geq U\norm{m}_Y$ pointwise.
The gradient is $\nabla U$ times $x$ inside the ball and $m$ outside,
so
\[
 \norm{D_Yw}_p^p=\theta+(1-\theta)\norm{m}_Y^p,\qquad
 \eta_Y(w)\leq
 1-\big[1+\theta(\norm{m}_Y^{-p}-1)\big]^{-1/p}\leq C_p\theta\eta .
\]
For every line $L$ through zero in $Y$,
\[
 \min\{\norm{x-y}_Y,\norm{x+y}_Y\}
 \leq 2\big(\operatorname{dist}(x,L)+\operatorname{dist}(y,L)\big).
\]
Indeed, approximate each vector by a multiple of a unit generator
and replace each multiple by the nearer of the two unit generators,
at most doubling the error. The left-hand side is at least $s/2$.
Since $y=2m-x$, we obtain
$\operatorname{dist}(x,L)+\operatorname{dist}(m,L)\geq s/8$.
For each bubble $v$ valued in $L$,
\[
 \norm{D_Y(w-v)}_p^p
 \geq\theta\operatorname{dist}(x,L)^p
       +(1-\theta)\operatorname{dist}(m,L)^p .
\]
We have therefore proved
\begin{equation}\label{prof:chord}
 d_Y(w)\geq c_p\theta^{1/p}s,\qquad
 \eta_Y(w)\leq C_p\theta\eta .
\end{equation}

Fix $\tau\leq s\leq2$. For $p\geq2$, take
$\theta=(\tau/s)^p/2$ in \eqref{prof:chord}. If $\eta>1/2$ the
scalar example already gives deficit at most $C_p(\tau/s)^p\eta$.

For $1<p<2$ the scalar example suffices when $\eta\geq s/64$, since
$(\tau/s)^2\eta\geq\tau^2/128$. Otherwise set $h=\tau/(4s)$ and
$P(u)=\norm{m+ud}_Y$ for $|u|\leq1$. Convexity gives
$1-2\eta\leq P\leq1$, and the secant slope bounds give Lipschitz
constant $8\eta$ on $[-3/4,3/4]$. Thus
\[
 \int_{-1/2}^{1/2}\big(P(u+h)+P(u-h)-2P(u)\big)\,du
 \leq16\eta h^2 .
\]
Indeed, after translation only the differences
$P(b+v)-P(b-v)$ at $b=\pm1/2$ remain, integrated over $0<v<h$.
Choose $u$ where the integrand is at most this bound. Let $x',y'$
be the normalizations of $m+(u+h)d$ and $m+(u-h)d$.
Writing $P_\pm=P(u\pm h)$, we have
\[
 \norm{x'-y'}_Y\ge P_+\norm{x'-y'}_Y
 \ge 2h\norm d_Y-|P_+-P_-|\ge hs-16\eta h\ge hs/2 .
\]
For a norming functional at $m+ud$, the two errors between the norms of the
unnormalized endpoints and their functional values sum to the
second difference at $u$. On normalization each error increases
by at most $(1-2\eta)^{-1}$. Hence
\[
 1-\left\|\frac{x'+y'}2\right\|_Y
 \leq\frac{8\eta h^2}{1-2\eta}<\frac12 .
\]
Applying \eqref{prof:chord} to $x',y'$ with $\theta=1/2$ gives
distance at least $c\tau$ and deficit at most $C(\tau/s)^2\eta$.

Taking the infimum first over the chords and then over $s$, and
including the scalar examples, yields
$\Delta_Y(c_0\tau)\leq C_1\Phi_Y(\tau)$. The function $\Phi_Y$
is nondecreasing by \eqref{prof:phi}. Rescaling $\tau$ proves the
claimed upper bound.
\end{proof}

\begin{proof}[Proof of Theorem~\ref{thm:fz}]
For the deficit in \eqref{eq:fzquotient} we have the exact identity
{
\[
 \frac{\norm{D_Yw}_p}{\norm{w}_{L^q(\R^n;Y)}}-\frac1S
       =\frac{\eta_Y(w)}{S(1-\eta_Y(w))}.
\]
}
The two deficits are comparable when $\eta_Y\le1/2$ and both
are bounded below by positive constants otherwise. Since $d_Y\le1$,
it suffices to prove the assertions for $\eta_Y$.%

Uniform convexity gives $\Phi_Y(t)>0$ for every $t>0$ in its domain
by monotonicity of $\delta_Y$. Failure of uniform convexity gives
$\Phi_Y(t)=0$ for all small $t$. For the power estimate, necessity
follows from $\Phi_Y(t)\leq\min\{t^r,\delta_Y(t)\}$ and the upper
bound of Theorem~\ref{thm:profile} at $t=s/C$ for small $s$.
Monotonicity extends the resulting power bound on $\delta_Y$ to
$(0,2]$. Conversely, when $\alpha\geq r$,
$(t/s)^r s^\alpha\geq t^\alpha$ for $s\geq t$, so the asserted bound
holds at small distances. Use monotonicity of $\Delta_Y$ and
$d_Y(w)\leq1$ for the remaining distances.
\end{proof}

We return to $P,A,R,Z$ from Section~\ref{sec:sharp} and assume
$Z\ne\varnothing$. For $w\ne0$ in the homogeneous space let
\[
 \begin{gathered}
 \mathcal T_Z=\{aU_{\lambda,b}z:a\ge0,\ \lambda>0,\ b\in\R^n,\ z\in Z\},\\
 \eta(w)=1-\frac{\norm{R(w)}_q}{S\norm{D_Yw}_p},\qquad
 d_Z(w)=\inf_{v\in\mathcal T_Z}
       \frac{\norm{D_Y(w-v)}_p}{\norm{D_Yw}_p}.
 \end{gathered}
\]
Distances on $Y$ use its given norm. Define the two functions
\[
 \begin{aligned}
 \Psi(t)&=\inf\{\eta(w):w\ne0,\ d_Z(w)\ge t\},\\
 m(t)&=\inf\{1-R(z):\norm z_Y=1,\ \dist(z,Z)\ge t\}.
 \end{aligned}
\]
{Here $\Psi$ is defined on $[0,1]$ and $m$ on $[0,2]$. We take $\inf\varnothing=+\infty$.} The second function measures
whether near-maximizers of the potential approach its maximizing set.

\begin{theorem}\label{thm:transfer}
Suppose $L$ is a norm on $Y$ with
$R\le L\le\norm{\cdot}_Y\le K L$. Write $\Delta_L$ for the single-norm
profile of $(Y,L)$. For small positive $t$,
\begin{equation}\label{eq:sandwich}
 c\min\{\Delta_L(ct),m(ct)\}\le\Psi(t)
 \le C\min\{t^r,m(2t)\},\qquad r=\max\{2,p\},
\end{equation}
where the constants and the range of $t$ depend only on $n,p,K$.
In particular $L=\norm{\cdot}_Y$ is always admissible.
\end{theorem}

\begin{proof}
Normalize $\norm{D_Yw}_p=1$ and write $\eta=\eta(w)$. Then
\[
 S(1-\eta)=\norm{R(w)}_q\le\norm{L(w)}_q
 \le S\norm{D_Lw}_p\le S .
\]
The single-norm deficit for $L$ is at most $\eta$. If its relative
distance to the fixed-direction family is at least $ct$, then
$\eta\ge\Delta_L(ct)$. Otherwise there is $v=U_{\lambda,b}z_0$
with $\norm{D_Y(w-v)}_p\le e=Kct$. In particular
$|\norm{z_0}_Y-1|\le e$ and $\norm{w-v}_{L^q(Y)}\le Se$.

Take $\eta<1/2$, since larger deficits satisfy the asserted lower
bound for small $t$ by the scalar tests in the proof of the upper
bound in Theorem~\ref{thm:profile}.
Use the probability measure $\rho^q dx/\norm{\rho}_q^q$ where
$\rho=\norm w_Y$. On $\{\rho>0\}$, put $\xi=w/\rho$. With respect to
this probability,
\[
 \int \left(\frac{\norm{w-v}_Y}{\rho}\right)^q
        \frac{\rho^q dx}{\norm{\rho}_q^q}\le(2e)^q,\qquad
 \int (1-R(\xi))\frac{\rho^q dx}{\norm{\rho}_q^q}
 \le 1-(1-\eta)^q\le q\eta.
\]
The second inequality uses $R(\xi)\ge R(\xi)^q$. Hence some point
satisfies $\norm{w-v}_Y/\rho\le8e$ and $1-R(\xi)\le4q\eta$.
For $\eta=0$ the latter holds almost everywhere. Since
$\norm{v/\rho}_Y$ differs from one by at most $8e$, normalizing $v$
there gives $\norm{\xi-z_0/\norm{z_0}_Y}_Y\le16e$. Consequently
\begin{equation}\label{eq:selection}
 d_Z(w)\le18e+\dist(\xi,Z),\qquad 1-R(\xi)\le4q\eta .
\end{equation}
Indeed use $U_{\lambda,b}z$ with $z\in Z$ as comparison map.
Choosing $c$ so that $18Kc\le1/2$ shows that $d_Z(w)\ge t$ implies
$m(t/2)\le4q\eta$ in this case. Adjusting $c$ proves the lower bound.

For the scalar upper bound take $w=fz$ with $z\in Z$ and the scalar
tests from the proof of Theorem~\ref{thm:profile}. Both tests are
nonnegative for small perturbations. For the folded profile this follows
from $a\to\max U$, and for the other test from compact support of the
perturbation. Projection by a norming functional at $z$ gives
$d_Z(w)\ge d_{\R}(f)$ and $\eta(w)=\eta_{\R}(f)$.
For the other bound take $w=Uz$ with $\norm z_Y=1$. For every
$\zeta\in Z$ and $b\ge0$,
$\norm{z-\zeta}_Y\le2\norm{z-b\zeta}_Y$ by the reverse triangle
inequality. Applied pointwise, this gives
\[
 \norm{Uz-v}_{L^q(Y)}\ge\tfrac12 S\dist(z,Z)
       \qquad(v\in\mathcal T_Z).
\]
Thus $d_Z(Uz)\ge\dist(z,Z)/2$ and $\eta(Uz)=1-R(z)$.
Taking the infimum proves \eqref{eq:sandwich}.
\end{proof}

\begin{corollary}\label{cor:hilbert}
If $\delta_L(s)\ge a s^r$ for some admissible $L$ and $a>0$,
in particular for a Hilbert target with its given norm, then
\[
 c\min\{t^r,m(ct)\}\le\Psi(t)\le C\min\{t^r,m(2t)\}
\]
for small $t$. For $\alpha>0$ a bound $\eta(w)\ge c\,d_Z(w)^\alpha$
holds exactly when $\alpha\ge r$ and
$1-R(z)\ge c'\dist(z,Z)^\alpha$ on the unit sphere.
\end{corollary}
\begin{proof}
Use Theorem~\ref{thm:fz} in \eqref{eq:sandwich}.
Monotonicity and $d_Z\le1$ give the global estimate. Necessity follows
from the two types of tests in the preceding proof.
\end{proof}

This gives a quantitative extension of the Euclidean extremizer
description in \cite{bm}.

We treat the operator in the pair inequality in a general setting.
Let $(Y,G)$ and $V$ be real Banach spaces, let $B:Y\to V$ be a
norm-one operator, and put
\[
 R(y)=\norm{By}_V,\qquad Z=\{z:G(z)=R(z)=1\}.
\]
We assume $Z\ne\varnothing$ and apply Theorem~\ref{thm:transfer} with
$P=R^q$ and $A=1$. In particular,
\[
 \eta(w)=1-\frac{\norm{Bw}_{L^q(V)}}{S\norm{D_Gw}_p},\qquad
 m(t)=\inf_{\substack{G(z)=1\\ \dist_G(z,Z)\ge t}}(1-R(z)).
\]
Here $d_Z$ is the relative gradient distance to $\mathcal T_Z$, and
$\Psi(t)$ is the infimum of $\eta(w)$ over $d_Z(w)\ge t$. The
condition $m(t)>0$ for every $t>0$ is precisely
$B\in\mathcal A_{\|\cdot\|}(Y,V)$ in the terminology of Dantas, Jung
and Rold\'an \cite[Definition~1.1]{djr}. It concerns the approximation of vectors at
which a fixed operator almost attains its norm. To control changes of
direction within a map we need a second quantity. For $0<t\le2$ put
\begin{equation}\label{eq:kappa}
 \kappa(t)=
 \inf_{\substack{G(x)=G(y)=1\\G(x-y)\ge t}}
       \left(1-R\left(\frac{x+y}{2}\right)\right),\qquad
 H(t)=t^r\inf_{t\le s\le2}\frac{\kappa(s)}{s^r}.
\end{equation}
Thus $\kappa$ tests long chords whose midpoints nearly attain the
operator norm. An antipodal pair gives $0\le H(t)\le(t/2)^r$.

\begin{theorem}\label{thm:criterion}
Suppose $1<p<n$, $r=\max\{2,p\}$ and $B$ is as above. There are
$c\in(0,1)$, $C>1$ and $t_0>0$, depending only on $n,p$, such that
\begin{equation}\label{eq:two}
 c\min\{m(ct),H(ct)\}\le\Psi(t)
 \le C\min\{t^r,m(Ct),\kappa(Ct)\}
 \qquad(0<t\le t_0).
\end{equation}
Every sequence of nonzero maps in $\D^{1,p}(\R^n;Y)$ with
$\eta(w_k)\to0$ satisfies $d_Z(w_k)\to0$ if and only if $m(s)>0$
and $\kappa(s)>0$ for every $0<s\le2$.

For $\alpha>0$, the estimate $\eta(w)\ge c_1 d_Z(w)^\alpha$ for all
nonzero $w$ in this space holds with some $c_1>0$ if and only if
\begin{equation}\label{eq:powerpair}
 \alpha\ge r,\qquad
 m(s)\ge c_2s^\alpha,\qquad \kappa(s)\ge c_2s^\alpha
 \quad(0<s\le2)
\end{equation}
for some $c_2>0$.
\end{theorem}

The lower bound in \eqref{eq:two} uses $H$ and the upper bound
uses $\kappa$. Even without a comparison between these two functions,
the bounds determine all admissible powers, including the endpoint
whenever it holds. When $B$ is the identity, $m=+\infty$ and
$\kappa=\delta_Y$. In that case Theorem~\ref{thm:profile} gives the
more precise upper bound in terms of $H$.

\begin{proof}
The scalar and constant-direction tests in Theorem~\ref{thm:transfer}
give the terms $t^r$ and $m(2t)$. For a chord with $G(x)=G(y)=1$,
$G(x-y)\ge s$, put $z=(x+y)/2$ and $d=(x-y)/2$. Assume $R(z)\ge1/2$.
Choose a linear functional $\varphi$ with $|\varphi|\le R$ and
$\varphi(z)=R(z)$. Interchange the endpoints so that $\varphi(d)\ge0$.
Choose $a$ with $\int_{\{U>a\}}|\nabla U|^p=1/2$ and set
\[
 w=Uz+(U-a)_+d .
\]
Then $R(w)\ge U R(z)$ and $\norm{D_Gw}_p\le1$. Since $G(z)\ge1/2$,
the line estimate used in \eqref{prof:chord} gives $d_Z(w)\ge c_p s$.
Thus $\Psi(c_p s)\le1-R(z)$. For $R(z)<1/2$ the scalar test gives
this estimate up to a constant for small $s$. Taking the infimum and
rescaling proves the upper bound.

For the lower bound we need to control the transverse component of the gradient even
when $G$ has flat chords away from $Z$. Direct application of the modulus of $G$ would also
count chords far from $Z$. We construct a norm which controls the
transverse part of a derivative using only \eqref{eq:kappa}.

Fix $0<u\le1$ with $h=H(u)>0$ and put
\[
 \lambda=\frac{h}{2u^r}\le 2^{-r-1},\qquad K=1+h/r .
\]
We shall find a norm $L$ with
\[
 G/2\le L\le KG,\qquad R\le L ,
\]
such that for every $G$-unit vector $e$ there is a norming functional
$\psi$ at $e$ for $L$ satisfying
\begin{equation}\label{eq:support}
 \lambda\min\{G(y-e),G(y+e)\}^r
 \le C_r\big(K-|\psi(y)|\big) \qquad(G(y)=1).
\end{equation}

For each linear functional $\varphi$ with $|\varphi|\le R$, choose
a $G$-unit vector $z_\varphi$ such that
$\varphi(z_\varphi)\ge \norm{\varphi}_{G^*}-h$.
Write $d_\varphi(y)=\dist_G(y,\R z_\varphi)$. We claim that
\begin{equation}\label{eq:linegap}
 |\varphi(y)|^r+2\lambda d_\varphi(y)^r\le1+h
 \qquad(G(y)=1).
\end{equation}
If $d_\varphi(y)<u$, the second term is at most $h$. Otherwise
replace $y$ by $-y$ if necessary so that $\varphi(y)\ge0$.
With $d=d_\varphi(y)\le G(y-z_\varphi)$ we have
\[
 2\lambda d^r\le \kappa(d)
 \le 1-\frac{|\varphi(y)|+\varphi(z_\varphi)}{2}
 \le 1-|\varphi(y)|+h/2 .
\]
This proves \eqref{eq:linegap}. Define
\[
 L_\varphi(y)=\big(|\varphi(y)|^r+\lambda d_\varphi(y)^r\big)^{1/r},
 \qquad L(y)=\max\{G(y)/2,\ \sup_{|\varphi|\le R}L_\varphi(y)\}.
\]
Each $L_\varphi$ is a seminorm. The asserted bounds on $L$ follow
from \eqref{eq:linegap}, the inequality $(1+h)^{1/r}\le K$ and
the Hahn--Banach theorem. The term $G/2$ also covers operators
with a nontrivial kernel.

Suppose $G(e)=1$ and $L_\varphi(e)>0$. Take any functional $\psi_\varphi$
dominated in absolute value by $L_\varphi$ with
$\psi_\varphi(e)=L_\varphi(e)$. Write
\[
 a=\frac{|\varphi(e)|}{L_\varphi(e)},\qquad
 b=\frac{\lambda^{1/r}d_\varphi(e)}{L_\varphi(e)},\qquad a^r+b^r=1.
\]
Bounding the two components of $L_\varphi(e\pm t y)$ by the triangle
inequality and taking right derivatives at $t=0$ gives
\[
 |\psi_\varphi(y)|\le
 a^{r-1}|\varphi(y)|+b^{r-1}\lambda^{1/r}d_\varphi(y).
\]
Let $\gamma=3/2$. By Young's inequality and \eqref{eq:linegap},
for $G(y)=1$ this is at most
\[
 \begin{aligned}
 &\frac{r-1}{r}\big(a^r+\gamma^{-1/(r-1)}b^r\big)
   +\frac{|\varphi(y)|^r+\gamma\lambda d_\varphi(y)^r}{r}\\
 &\hspace{9mm}\le K-\frac{r-1}{r}
   \big(1-\gamma^{-1/(r-1)}\big)b^r
       -\frac{2-\gamma}{r}\lambda d_\varphi(y)^r .
 \end{aligned}
\]
Since $L_\varphi(e)\le K\le2$, the last two terms subtract at least
$c_r\lambda(d_\varphi(e)^r+d_\varphi(y)^r)$. The line estimate used to prove
\eqref{prof:chord} gives
$\min\{G(y-e),G(y+e)\}\le2(d_\varphi(e)+d_\varphi(y))$.
Thus \eqref{eq:support} holds with $\psi_\varphi$ in place of $\psi$.

If $L(e)=1/2$, use a norming functional for $G/2$ at $e$ in
\eqref{eq:support}. Otherwise choose $\varphi_k$ with
$L_{\varphi_k}(e)\to L(e)$ and $L_{\varphi_k}(e)>0$.
The functionals $\psi_{\varphi_k}$ lie in the dual unit ball for $L$.
A weak-star convergent subnet exists by Banach--Alaoglu. Its limit
norms $e$ for $L$ and satisfies \eqref{eq:support} for every $G$-unit vector $y$.

We apply this auxiliary norm to the gradient.
Normalize $\norm{D_Gw}_p=1$. Use $D=D_Gw$, $g_j=G(\partial_jw)$,
$\rho=G(w)$ and $e=w/\rho$ on $\{\rho>0\}$. As in
the proof of the lower bound in Theorem~\ref{thm:profile}, let
\[
 b_j=\frac{G(\partial_jw-e\partial_j\rho)}{g_j},\qquad
 d\mu(x,j)=D^{p-2}g_j^2\,dx ,
\]
with the same zero conventions. At points with $g_j>0$ and $\rho>0$
set $y=\partial_jw/g_j$. For any norming functional $\xi$ of $G$
at $e$, Lemma~\ref{lem:chain} gives
\[
 b_j=G(y-\xi(y)e)\le2\min\{G(y-e),G(y+e)\}.
\]
The same lemma for $L$ gives $\psi(y)=\partial_j L(w)/g_j$ for
the functional in \eqref{eq:support}. Both identities hold for
all norming functionals off a common null set, so no measurable
choice of a functional is needed. We obtain
\[
 \lambda b_j^r\le C_r\left(K-\frac{|\partial_j L(w)|}{g_j}\right).
\]
Since $1-v\le1-v^2$ and $1-v^2\le C_p(1-v^p)$ for $0\le v\le1$,
integration gives
\begin{equation}\label{eq:cost}
 \begin{aligned}
 \lambda\int b_j^r\,d\mu
 &\le C_r K\int_{\{D>0\}}D^p
          \left(1-\frac{|\nabla L(w)|^2}{K^2D^2}\right)\,dx\\
 &\le C_p K\left(1-K^{-p}\norm{\nabla L(w)}_p^p\right)
 \le C_p(h+\eta(w)).
 \end{aligned}
\end{equation}
The last inequality follows from
$S\norm{\nabla L(w)}_p\ge\norm{L(w)}_q\ge S(1-\eta(w))$.

If $\eta(w)\le h$, then \eqref{eq:cost} and the choice of $\lambda$
give $(\int b_j^r\,d\mu)^{1/r}\le C_p u$. Also
$\eta_{(Y,G)}(w)\le \eta(w)\le (u/2)^r$.
Apply \eqref{prof:dist} to the original norm $G$. For small $u$
there is a fixed-direction bubble $v=U_{\lambda',b'}z_0$ with
$\norm{D_G(w-v)}_p\le C_0 u$, where $C_0$ depends only on $n,p$.
The selection argument in \eqref{eq:selection} now gives a $G$-unit
vector $z$ such that
\[
 d_Z(w)\le18 C_0u+\dist_G(z,Z),\qquad
 1-R(z)\le4q\eta(w).
\]
For $d_Z(w)\ge t$, take $u=c_0t$ with $c_0\le1/2$ and
$18C_0c_0\le1/2$. Either $\eta(w)>H(u)$ or
$m(t/2)\le4q\eta(w)$. If $H(u)=0$ the desired lower bound is trivial.
Monotonicity of $m$ and $H$ proves \eqref{eq:two}.

If $\kappa(s)>0$ for all $s>0$ in its domain, then
$H(t)\ge(t/2)^r\kappa(t)>0$. This observation and the two bounds
prove the sequential assertion. Under \eqref{eq:powerpair},
$H(t)\ge c_2t^\alpha$, since $(t/s)^r s^\alpha\ge t^\alpha$
for $s\ge t$. This proves the power estimate at small distances.
Monotonicity of $\Psi$ and $d_Z\le1$ extend it to all distances.
Conversely the upper bound in \eqref{eq:two} forces $\alpha\ge r$
and both inequalities in \eqref{eq:powerpair} at small scales.
Monotonicity extends them to $(0,2]$ after decreasing $c_2$.
\end{proof}

We now specialize to $Y=V=(E,G)$ and $B=T/M$ as in the
introduction. Suppose that $Q_X$ attains its supremum. We write
$m_X$ and $\Psi_X$ for $m$ and $\Psi$ in Theorem~\ref{thm:criterion}.
Set $\Lambda=\NJ(X)$ and $\bar m_X(t)=\min\{1,m_X(t)\}$. Since
$Q_X(z)=\Lambda R(z)^2$ for $G(z)=1$, we have
\begin{equation}\label{eq:modlink}
 \frac{\dNJ(X,t)}{\Lambda}
  =1-(1-\bar m_X(t))^2
  =\bar m_X(t)(2-\bar m_X(t)).
\end{equation}
Indeed, $1-\bar m_X(t)$ is the supremum of $R$ over the admissible
unit pairs in \eqref{eq:njmod}, including the value zero for an empty
class. Thus $\bar m_X(t)\le\dNJ(X,t)/\Lambda\le2\bar m_X(t)$.
For $B=T/M$, condition \eqref{eq:powerpair} is precisely $\alpha\ge r$
together with \eqref{eq:overviewpair}. In finite dimensions compactness
gives $m_X(s)>0$ automatically, and $\kappa(s)=0$ exactly when some
chord of length at least $s$ has midpoint in $Z$.
By Proposition~\ref{prop:extreme}, stability then holds precisely when
every nonzero extremizer has fixed direction.

\begin{proof}[Proof of Theorem~\ref{thm:njmod}]
First suppose that $\delta_X(s)\ge a s^r$ on $(0,2]$.
The elementary $\ell_2$-sum estimate in Lemma~\ref{lem:sum} gives
$\delta_{(E,G)}(s)\ge a' s^r$ for some $a'>0$. Applying
Corollary~\ref{cor:hilbert} with $L=G$ gives
$\Psi_X(t)\sim\min\{t^r,m_X(t)\}$. For $t\le1$ the minimum is unchanged
when $m_X$ is replaced by $\bar m_X$. Hence \eqref{eq:modlink} proves the
profile formula and \eqref{eq:njpower}, using monotonicity to pass from
small distances to the stated ranges.

Now suppose that distinct points of $Z$ are at $G$-distance at least
$\sigma>0$. We claim that
\begin{equation}\label{eq:sepchord}
 \kappa(s)\ge\tfrac12\bar m_X(s/2)
 \ge\frac{\dNJ(X,s/2)}{4\Lambda}\qquad(0<s\le\sigma).
\end{equation}
Otherwise take $G$-unit vectors $x,y$ with $G(x-y)\ge s$ and
$b=1-R((x+y)/2)<\bar m_X(s/2)/2$. Choose a linear functional
$\varphi$ with $|\varphi|\le R$ and $\varphi((x+y)/2)=1-b$.
Since $\varphi(x),\varphi(y)\le1$, both are at least $1-2b>0$.
Every $v$ on the segment $[x,y]$ therefore satisfies
\[
 0<1-2b\le\varphi(v)\le R(v)\le G(v)\le1,\qquad
 1-R(v/G(v))\le2b<m_X(s/2).
\]
The continuous path $v/G(v)$ lies in the union of the open $G$-balls
of radius $s/2$ centered at the points of $Z$. These balls are disjoint,
so connectedness forces the entire path into one of them. This forces $G(x-y)<s$, a contradiction.
The second inequality in \eqref{eq:sepchord} follows from \eqref{eq:modlink}.

Consequently positivity of $\dNJ$ at every positive scale implies the
same for $m_X$ and $\kappa$. A lower bound $c_0t^\alpha$ for $\dNJ$
likewise gives lower bounds of the same power for both functions,
first near zero and then on $(0,2]$ by monotonicity.
The reverse implications follow from \eqref{eq:modlink} using $m_X$
alone. The two criteria now follow from Theorem~\ref{thm:criterion}.
\end{proof}

Now let $X=(\R^2,N)$ be a real normed plane.
In two dimensions a variance calculation controls the second of
the two geometric conditions in \eqref{eq:overviewpair}.

\begin{lemma}\label{lem:corners}
For every real normed plane $X$ there is $k_X>0$ with
$\kappa(s)\ge k_Xs^2$ for $0<s\le2$.
\end{lemma}
\begin{proof}
When $M=1$, $T^2=I$ implies $F=G$ and the parallelogram identity gives
the assertion. Suppose $M>1$. Take $v=(a,b)$ and $w=(c,d)$ with $G(v)=G(w)=1$, and set
$z=(v+w)/2$. Choose $f_1,f_2\in S_{X^*}$ norming, respectively,
the sum and the difference of the components of $z$. At a zero vector
choose any unit functional. Define
\[
 L(u,v')=\frac{(f_1(u+v'),f_2(u-v'))}{\sqrt2\,M}.
\]
Then $|L\xi|_2\le R(\xi)\le G(\xi)$ and $|Lz|_2=R(z)$.
Let $A$ be uniform on the two choices $a,c$ and $B$ independently
uniform on $b,d$. We have $\mathbb E G(A,B)^2=1$. Expanding the
Euclidean variance gives
\[
 1-R(z)^2\ \ge\ \mathbb E|L(A,B)-Lz|_2^2
 =\frac{1}{8M^2}\sum_{i=1}^2
       \left(f_i(a-c)^2+f_i(b-d)^2\right).
\]
If $f_2=\pm f_1$, then $|Lz|_2\le G(z)/M\le1/M$. Thus whenever
$R(z)\ge (1+1/M)/2$, the two functionals are independent. The tuples
$(v,w,f_1,f_2)$ satisfying the unit, norming and threshold conditions
form a compact set. Since $\dim X=2$, the minimum of
$f_1(h)^2+f_2(h)^2$ over these tuples and $N(h)=1$ is positive.
This proves the claim in this range. Below the threshold use
$G(v-w)\le2$ and $1-R(z)>(1-1/M)/2$.
\end{proof}

\begin{proof}[Proof of \eqref{eq:planar}]
Lemma~\ref{lem:corners} gives $H(t)\ge k_X 2^{2-r}t^r$. The
two bounds in \eqref{eq:two} give $\Psi_X(t)\sim\min\{t^r,m_X(t)\}$.
Equation~\eqref{eq:modlink} gives \eqref{eq:planar}.
Here $m_X(t)>0$ for $t>0$ by compactness. If $M=1$ then
$m_X=+\infty$, giving the scalar rate. When $M=\sqrt2$, equality
in $F(x,y)\le N(x)+N(y)\le\sqrt2G(x,y)$ forces equal lengths.
After rescaling, we have $N(x)=N(y)=1$ and $N(x\pm y)=2$.
Functionals norming $x+y$ and $x-y$ show that $N(sx+ty)=|s|+|t|$.
Thus $X$ is isometric to $\ell_1^2$. We verify the required
quadratic bound for $m_X$ just after \eqref{eq:planediag} below.
\end{proof}

The example of $\ell_\infty^3$ in Section~\ref{sec:examples} shows why
the dimension matters. In that space two independent norming
functionals can have a common nonzero kernel.

\begin{proof}[Proof of the realization assertion in Theorem~\ref{thm:planes}]
Fix $f$ as in the theorem. Let $a=\sqrt{\Lambda}$ and choose $b>0$ with $b^2<2-a^2$. We use $|\cdot|$
for Euclidean length. Extend $f$ constantly beyond $1$ and set $f(0)=0$.
Choose a nonnegative smooth probability density $\chi$ compactly supported
in $(1,2)$. Put
\[
 \omega(t)=\int_1^2 f(tu)\chi(u)\,du,\qquad
 \sigma(v)=\frac{2|v_1v_2|}{|v|^2}\quad(v\ne0).
\]
Then $f(t)\le\omega(t)\le f(2t)$. Changing variables to $s=tu$ and
differentiating $t^{-1}\chi(s/t)$ shows that
$|t^k\omega^{(k)}(t)|\le C_k f(2t)$ for $k=1,2$.
In particular $\omega(|t|)$ is $C^{1,1}$ at zero because $f(2t)=O(t^2)$.

For $v\ne0$ define
\[
 A(v)=|v|^2(1+\eps\omega(\sigma(v)))^2,\qquad
 B(v)=\frac{a^2+b^2}{2}|v|^2+(a^2-b^2)|v_1v_2|,
\]
with value zero at the origin. The Hessian of $A$ on $|v|=1$ off
the axes is $2I+O(\eps)$ uniformly in $f$. Homogeneity gives the
same estimate at all nonzero points off the axes. The first derivatives
match across the axes and vanish at the origin. Integrating along
segments gives a Lipschitz gradient and strong convexity for small
$\eps$. The function $B$ is the maximum of two quadratic forms with
eigenvalues $b^2,a^2$. Hence $B-b^2|\cdot|^2$ is convex.

Choose $\eps>0$ as above with $1+\eps<a$. Choose $0<\delta<1$ so small that
\[
 (1+\delta)(a^2+b^2)/2<1,\qquad
 \frac{1+\delta}{1-\delta}(1+\eps)^2<a^2.
\]
Let $\rho$ be a smooth even probability density supported in $(-1,1)$
and set
\begin{equation}\label{eq:buildplane}
 N(v)^2=\int_{-1}^1\max\{A(v),(1+\delta u)B(v)\}\rho(u)\,du .
\end{equation}
This even, strongly convex, two-homogeneous function is the square
of a norm, as is seen by taking the gauge of its unit sublevel set.
Near the axes it equals $A$ and near the diagonals it equals $B$.
Away from the axes it has the form $B\,J(A/B)$, with
$J(s)=\int\max\{s,1+\delta u\}\rho(u)\,du$ smooth. Thus it is $C^{1,1}$
on a unit annulus with uniform bounds and its gradient is globally
Lipschitz by homogeneity. The contact sets are given by
\[
 |v|\le N(v)\le a|v|,\qquad
 \begin{cases}
 N(v)=|v|&\Longleftrightarrow v_1v_2=0,\\
 N(v)=a|v|&\Longleftrightarrow |v_1|=|v_2|.
 \end{cases}
\]
Indeed $N^2\ge A$ by construction. If $A\le(1-\delta)B$ then $N^2=B$.
Otherwise $N^2\le(1+\delta)A/(1-\delta)<a^2|v|^2$ for $v\ne0$.

For a constant $\mu>0$ independent of $f$, the function
$N^2-\mu|\cdot|^2$ is convex. In fact the two branches in
\eqref{eq:buildplane} have this property for every $u$ in the support of
$\rho$, so their maximum and its average do as well. For $N(x)=N(y)=1$
we obtain $1-N((x+y)/2)^2\ge\mu N(x-y)^2/(4a^2)$.
The same estimate holds for $G$, since $G^2-\mu L^2$ is convex
for $L(x,y)^2=|x|^2+|y|^2$. Also, the Lipschitz bound on $\nabla N^2$
gives $N(x+y)^2+N(x-y)^2\le2N(x)^2+C N(y)^2$ by integration
along segments. These bounds give uniform convexity and uniform
smoothness with constants independent of $f$.

Since $L(Tz)=L(z)$,
\[
 F\le aL\le aG,\qquad
 Z=\{(\epsilon_1 e_i,\epsilon_2 e_j)/\sqrt2:
       \epsilon_1,\epsilon_2\in\{-1,1\},\ \{i,j\}=\{1,2\}\}.
\]
Equality in both comparisons requires both inputs on coordinate axes and both
outputs on diagonals. Thus the inputs lie on different axes and have
equal lengths. Each of the eight pairs gives equality, so $M=a$.
For any isomorphism $J:X\to\ell_2^2$ the map $J\oplus J$ commutes
with the sum and difference transform, whence
$M\le\norm J\norm{J^{-1}}$. The identity map gives the reverse bound for
the Banach--Mazur distance.

To bound $m_X$ from below, it suffices by symmetry to examine $G(z)=1$ near
$z_*=(e_1,e_2)/\sqrt2$. Write $z=(x,y)$, $x=(u,v)$ and $y=(w,l)$.
Then $u,l$ are positive and bounded away from zero. Put $D=a^2-F(z)^2$.
We have
\begin{equation}\label{eq:planesplit}
 D=a^2(G(z)^2-L(z)^2)+a^2 L(z)^2-F(z)^2 .
\end{equation}
Both terms are nonnegative. The first is bounded below by
$c[f(c|v|)+f(c|w|)]$ by the formula for $A$ near the axes.
Near $z_*$ the two components of $Tz$ use the diagonal formula $B$.
Their coordinates perpendicular to the respective diagonals are
$(u-l+w-v)/2$ and $(u-l+v-w)/2$. Thus
\begin{equation}\label{eq:planediag}
 a^2L(z)^2-F(z)^2=\tfrac12(a^2-b^2)\big((u-l)^2+(v-w)^2\big).
\end{equation}
Comparing $z$ with the vector $((u+l)e_1,(u+l)e_2)/2$ and normalizing
the latter gives
$\dist_G(z,Z)\le C(|v|+|w|+|u-l|)$.
Since $f(t)\le t^2$, the largest of these three quantities controls
$f(c\dist_G(z,Z))$ through \eqref{eq:planesplit}. Compactness away from
$Z$ and $D=a^2(1+R(z))(1-R(z))$ give $m_X(t)\ge c f(ct)$.

For $X=\ell_1^2$ use the same calculation with $a^2=2$, $b=0$ and
$N^2=B$ everywhere. The first term in \eqref{eq:planesplit} now equals
$4(|uv|+|wl|)$, which together with \eqref{eq:planediag} gives the quadratic
bound $m_X(t)\ge c t^2$ needed for the endpoint $\NJ(X)=2$.

For the matching upper bound, take $0<h\ll1$ and set
$v_h=(e_1+h e_2,e_2+h e_1)$ and $z_h=v_h/G(v_h)$.
The components of $Tv_h$ are diagonal and those of $v_h$ lie
near the axes. In particular $G(v_h)=\sqrt{2+2h^2}\,(1+\eps\omega(2h/(1+h^2)))$.
It follows that
\begin{equation}\label{eq:plane-test}
 1-R(z_h)=
 \frac{\eps\omega(2h/(1+h^2))}{1+\eps\omega(2h/(1+h^2))}
 \le\eps f(4h),\qquad \dist_G(z_h,Z)\ge c h .
\end{equation}
The distance follows from the two off-axis entries and separation of
the other seven pairs. Hence $m_X\sim f$ and, by
\eqref{eq:modlink}, $\dNJ(X,\cdot)\sim f$.
Since $f(t)\le t^r$, \eqref{eq:planar} gives \eqref{eq:fixedNJ}.
Alternatively, the comparison $R\le L\le G\le aL$ gives the same
conclusion by Corollary~\ref{cor:hilbert}.
\end{proof}

\begin{proof}[Proof of Corollary~\ref{cor:decay}]
Fix $a=\sqrt{\Lambda}$ and $b^2=(2-a^2)/2$.
Use \eqref{eq:buildplane} with $\omega(t)=t^r$ directly, without
preliminary averaging. The estimates for the first two derivatives
on $(0,1]$ still hold since $r\ge2$. Choose the same $\delta$ and
$\rho$ for all $0<\eps\le\eps_0\le1$ by imposing the two strict
inequalities on $\delta$ at $\eps_0$. Use subscripts $\eps$ for the
resulting norms, and put
\[
 D_\eps(z)=a^2G_\eps(z)^2-F_\eps(z)^2,\qquad
 W(v)=|v|^2\sigma(v)^r\ (v\ne0),\qquad W(0)=0.
\]
To obtain a uniform lower bound, observe that the maximum in
\eqref{eq:buildplane} is nondecreasing and $1$-Lipschitz as a
function of its first argument. Consequently
\[
 \begin{aligned}
 N_\eps(v)^2-|v|^2&\ge 2\eps W(v),\\
 0\le N_{\eps_0}(v)^2-N_\eps(v)^2
   &\le A_{\eps_0}(v)-A_\eps(v)\le 4\eps_0W(v).
 \end{aligned}
\]
Thus $G_\eps^2-L^2\ge(\eps/(3\eps_0))(G_{\eps_0}^2-L^2)$.
The other term in \eqref{eq:planesplit} satisfies
$a^2L^2-F_\eps^2\ge a^2L^2-F_{\eps_0}^2\ge0$, whence
\[
 D_\eps(z)\ge \frac{\eps}{3\eps_0}D_{\eps_0}(z).
\]
For $G_\eps(z)=1$, put $s=G_{\eps_0}(z)\in[1,a]$. The set $Z$ is
independent of $\eps$. For $\zeta\in Z$, the reverse triangle inequality
gives $G_\eps(z-\zeta)\le2G_\eps(z-s\zeta)$. In particular
$\dist_{G_{\eps_0}}(z/s,Z)$ is at least
$\dist_{G_\eps}(z,Z)/(2a)$. The direction estimate at $\eps_0$,
homogeneity and compactness now imply
$m_{X_\eps}(t)\ge c\eps t^r$ for $0<t\le2$.

Since $F_\eps/a\le L\le G_\eps\le aL$, Theorem~\ref{thm:transfer}
with the fixed Euclidean norm $L$ gives
$\Psi_{X_\eps}(t)\ge c\eps t^r$ on a common interval near zero.
Monotonicity and $d_Z\le1$ extend the bound to all distances.
Equation~\eqref{eq:bestdef} yields $b_r(X_\eps)\ge c\eps$.

For the reverse bound take $w_h=Uz_h$ from \eqref{eq:plane-test}.
For any $G_\eps$-unit $z$, $d_Z(Uz)=\dist_{G_\eps}(z,\R Z)$.
Indeed, comparison with a multiple of $U$ gives one inequality, and
each derivative of any comparison map lies in the same fixed line,
giving the other after integration. For small $h$ the closest line
to $z_h$ is $\R z_*$. The Euclidean projection attains the distance
also for $G_\eps$, since its residual consists of two axis vectors
and $L\le G_\eps$. With $k_h=2h/(1+h^2)$ this gives
\[
 d_Z(w_h)=\frac{h}{\sqrt{1+h^2}(1+\eps k_h^r)},\qquad
 \mathcal B_{X_\eps}(w_h)=\frac{\eps k_h^r}{Sa}.
\]
Hence $b_r(X_\eps)\le 2^r\eps/(Sa)$ by letting $h\downarrow0$.
No exponent below $r$ is possible by Theorem~\ref{thm:criterion}.
\end{proof}

\begingroup
We can also recover the prescribed rate by varying just the coefficient
in \eqref{bj:ineq}. This uses the location of the maximizing directions
in the preceding construction.

\begin{proposition}\label{bj:planes}
For the planes $X_f$ constructed in \eqref{eq:buildplane} for
Theorem~\ref{thm:planes}, we have
\[
 \mathcal D_{X_f}^B(0)=0,\qquad
 \mathcal D_{X_f}^B(t)\sim\dNJ(X_f,t)\sim\Psi_{X_f}(t)\sim f(t)
 \qquad(t\downarrow0).
\]
\end{proposition}
\begin{proof}
Write $N$ for the norm of the plane. For $a\ne0$ the unique coefficient
such that $a\perp_B(b-\beta a)$ is
$\beta=DN(a)[b]/N(a)$. Indeed, the derivative of the convex function
$\lambda\mapsto N(a+\lambda(b-\beta a))$ vanishes at zero.
On the $G$-unit sphere this coefficient vanishes at every point of $Z$
and is Lipschitz in a neighborhood of $Z$, by the $C^{1,1}$ regularity
of $N$ away from zero. Thus a normalized pair with coefficient $t>0$
small has distance at least $ct$ from $Z$. This is automatic outside
that neighborhood, including the case $a=0$. By \eqref{bj:slice},
$\NJ(X_f)\mathcal D_{X_f}^B(t)\ge\dNJ(X_f,ct)$.

For the reverse bound take $a_h=(1,h)$, $b_h=(h,1)$ and
$\sigma_h=2h/(1+h^2)$ with $h>0$ small. Differentiating the formula
for $N$ near the first axis gives
\[
 \frac{DN(a_h)[b_h]}{N(a_h)}
 =\sigma_h+\frac{2\eps(1-\sigma_h^2)\omega'(\sigma_h)}
                   {1+\eps\omega(\sigma_h)}.
\]
The right side extends continuously to zero with value zero.
Since $\omega$ is nondecreasing, it is at least $\sigma_h\ge h$.
For every small $t>0$ the intermediate value theorem therefore gives
$0<h\le t$ realizing the coefficient $t$. Equation~\eqref{eq:plane-test}
yields
\[
 \mathcal D_{X_f}^B(t)\le 1-R(z_h)^2\le2\eps f(4t).
\]
The pair of coordinate vectors gives equality at $t=0$.
The remaining comparisons follow from \eqref{eq:fixedNJ}.
\end{proof}

There is a second use of the decomposition behind \eqref{bj:slice}.
Apply it in $E=X\oplus_2X$ to the value of a map $w=(u,v)$ and
each of its derivatives. Write $\rho=G(w)$ and set
\begin{equation}\label{bj:trans}
 H_j(w)=\partial_j w-\frac{\partial_j\rho}{\rho}w
 \quad(\rho>0),\qquad H_j(w)=0\quad(\rho=0),\qquad
 T_w=\left(\sum_{j=1}^nG(H_j(w))^2\right)^{1/2}.
\end{equation}
By Lemma~\ref{lem:chain}, every $G$-norming functional at $w$ annihilates
$H_j(w)$ almost everywhere on $\{\rho>0\}$. Thus $w\perp_B H_j(w)$
in $E$. The quantity $T_w$ measures variation of the direction of $w$.
It vanishes for each fixed-direction map, even if its direction does
not maximize $Q_X$.

\begin{theorem}\label{bj:remainder}
Let $1<p\le2$, $p<n$, and $X=L^s(\mu;\R)$ with $1<s<\infty$ and
$\dim X\ge3$. The largest constant $c_s$ for which
\begin{equation}\label{bj:sharp}
 \norm{D_Gw}_p^2
 -\frac{\norm{F(w)}_q^2}{S_{n,p}^2\NJ(X)}
 \ge c_s\norm{T_w}_p^2
 \qquad(w\in\D^{1,p}(\R^n;E))
\end{equation}
is $s-1$ for $1<s\le2$ and zero for $s>2$.
\end{theorem}

\begin{proof}
For $1<s\le2$, the Ball--Carlen--Lieb inequality \cite{bcl},
applied to the two components and added, gives
\[
 \tfrac12\big(G(z+h)^2+G(z-h)^2\big)
 \ge G(z)^2+(s-1)G(h)^2 .
\]
It follows by midpoint convexity and continuity that
$t\mapsto G(z+th)^2-(s-1)t^2G(h)^2$ is convex. When $z\perp_B h$
its derivative at zero vanishes, since $G^2$ is differentiable.
Taking $z=w\,\partial_j\rho/\rho$ and $h=H_j(w)$ gives
\[
 (D_Gw)^2\ge|\nabla\rho|^2+(s-1)T_w^2
 \quad\text{almost everywhere}.
\]
The zero set causes no difficulty since the derivatives vanish there
almost everywhere. For nonnegative functions the $L^{p/2}$ functional is
superadditive when $p\le2$, by concavity after normalizing the two terms.
Consequently
\[
 \norm{D_Gw}_p^2\ge\norm{\nabla\rho}_p^2+(s-1)\norm{T_w}_p^2.
\]
Now use $\norm{F(w)}_q\le M\norm{\rho}_q\le MS_{n,p}\norm{\nabla\rho}_p$.
For $s>2$ the bound with $c_s=0$ follows from \eqref{eq:main}.

To prove optimality, take three disjoint unit vectors $e_1,e_2,e_3$
of $X$, and put $a_\pm=2^{-1/s}(e_1\pm e_2)$. Choose
\[
 (z,y)=
 \begin{cases}
 ((a_+,e_3)/\sqrt2,\ (a_-,0)),&1<s\le2,\\
 ((a_+,a_-)/\sqrt2,\ (e_3,0)),&2<s<\infty .
 \end{cases}
\]
In either case $G(z)=G(y)=1$, $DG(z)[y]=0$ and $F(z)=M$,
by Clarkson's formula $\NJ(X)=2^{|2/s-1|}$ \cite{clarkson}.
For both signs, direct computation gives
\begin{equation}\label{bj:test}
 G(z\pm\eps y)^2=
 \begin{cases}
 \displaystyle\frac12+\frac12
 \left(\frac{|1+\sqrt2\eps|^s+|1-\sqrt2\eps|^s}{2}\right)^{2/s},
       &1<s\le2,\\[5pt]
 \displaystyle\frac12+(2^{-s/2}+\eps^s)^{2/s},&s>2.
 \end{cases}
\end{equation}

Let $U>0$ be a scalar bubble with $\norm{\nabla U}_p=1$.
For fixed $\eps>0$ take the periodic triangular function
$H(t)=\dist(t,\mathbb Z)$ and
$w_k=Uz+\eps k^{-1}H(kU)y$. The Lipschitz chain rule gives
\[
 \partial_jw_k=(z+\eps H'(kU)y)\partial_jU,\qquad
 |H'(kU)|=1\quad\text{almost everywhere}.
\]
Indeed the exceptional levels of the strictly decreasing radial
profile form a countable union of null sets. Thus
$\norm{D_Gw_k}_p^2=G(z+\eps y)^2$ by \eqref{bj:test}.
Since $k^{-1}H(kU)\le U$, we have $w_k\to Uz$ in $L^q$ and
$w_k/G(w_k)\to z$ pointwise. The derivative of $G$ is continuous
near $z$, so
\[
 H_j(w_k)=\eps H'(kU)y\,\partial_jU+o_{L^p}(1).
\]
Here the error tends to zero by dominated convergence, using
$DG(z)[z]=1$, $DG(z)[y]=0$ and the bound
$G(H_j(w_k))\le2(1+\eps)|\partial_jU|$.
Hence $\norm{T_{w_k}}_p\to\eps$. Passing first to the limit in $k$
and then letting $\eps\downarrow0$ in \eqref{bj:test}, we obtain
\[
 c_s\le\lim_{\eps\downarrow0}\frac{G(z+\eps y)^2-1}{\eps^2}
 =\begin{cases}s-1,&1<s\le2,\\0,&s>2.\end{cases}
\]
This proves the claim.
\end{proof}
\par\endgroup

\begingroup
\section{Reverse stability inequalities}\label{sec:reverse}

In this section and the next two we take $p=2$, $n\ge3$, $q=2n/(n-2)$
and $S=S_{n,2}$. Recall that $E=X\times X$, $F=G\circ T$,
$\Lambda=\NJ(X)$ and $R=F/\sqrt{\Lambda}$. Assume $Z=\{G=R=1\}\ne
\varnothing$. Let $\M$ be the cone of real multiples of the scalar
Aubin--Talenti bubbles, including zero. For $w\in\D^{1,2}(\R^n;E)$ set
\[
 \A(w)=\norm{D_Gw}_2,\qquad
 \PP(w)=\frac{\norm{F(w)}_q}{S\sqrt{\Lambda}},\qquad
 h(w)=\inf_{f\in\M,\,z\in Z}\A(w-fz).
\]
Write $\E(w)=\A(w)^2-\PP(w)^2$. For $w\ne0$ we have
\[
 d_Z(w)=h(w)/\A(w),\qquad
 D(w)=\E(w)/\A(w)^2=2\eta(w)-\eta(w)^2 .
\]
We study the least $\K(X)\in[0,\infty]$ such that
$D(w)\le\K(X)d_Z(w)^2$ for all nonzero $w$, with the value
$+\infty$ when no finite bound holds. For $1<p<n$, the sharp scalar powers in the lower and
upper bounds near the extremal family are respectively $\max\{2,p\}$ and $\min\{2,p\}$ by
Figalli and Zhang \cite[Theorem~1.1]{fz} and Ignat and Zuazua
\cite[Corollary~3.5 and Remark~3.6]{iz}. At $p=2$, the optimal
upper coefficient for pairs depends only on the target geometry.

\begin{theorem}[Range of the upper coefficient]\label{thm:range}
For $1<\Lambda<2$ the exact range in the extended real line is
\[
 \{\K(X):\dim X=2,\ \NJ(X)=\Lambda\}
     =\left[\frac{\Lambda}{2-\Lambda},+\infty\right].
\]
The lower bound holds in every dimension when $Z\ne\varnothing$
and is strict for strictly convex spaces. Every finite value above
the left endpoint occurs on a uniformly convex and uniformly smooth
plane. For $\Lambda=1$ we have $\K(X)=1$, and for $\Lambda=2$
we have $\K(X)=+\infty$ provided $Z\ne\varnothing$.
\end{theorem}

To prove Theorem~\ref{thm:range}, we first express $\K(X)$ in terms of
the norm at the maximizing pairs. For every $z\in Z$ choose a real linear functional
$\varphi_z$ with $\varphi_z(z)=1$ and $|\varphi_z|\le R$, by Hahn--Banach.
\begin{proposition}\label{prop:upper}
For any such choices,
\begin{equation}\label{up:identity}
 \K(X)=\sup_{z\in Z,\ y\in E\setminus\{0\}}
 \frac{G(z+y)^2-1-2\varphi_z(y)}{G(y)^2}.
\end{equation}
The same constant is optimal on each set $\{w\ne0:d_Z(w)\le r\}$, $r>0$.
The same identity holds for $R(y)=\norm{By}$ when $B$ is a norm-one
linear operator from $(E,G)$ into a real Banach space and attains its norm, using
$Z=\{G=R=1\}$ and $\PP(w)=S^{-1}\norm{R(w)}_q$.
\end{proposition}
\begin{proof}
Suppose the right side of \eqref{up:identity} is finite and denote it by $K$.
Taking $y=z$ gives $K\ge1$. Homogeneity gives, for real $s$,
\[
 G(sz+y)^2\le s^2+2s\varphi_z(y)+K G(y)^2 .
\]
For $v=w-fz$ apply this to each partial derivative and integrate to obtain
\[
 \A(w)^2\le \norm{\nabla f}_2^2+
 2\int_{\R^n}\nabla f\cdot\nabla\varphi_z(v)\,dx+K\A(v)^2 .
\]
The first two terms sum to at most $S^{-2}\norm{\varphi_z(w)}_q^2\le\PP(w)^2$.
Indeed, the convex functional $S^{-2}\norm{u}_q^2$ touches
$\norm{\nabla u}_2^2$ from below at the scalar optimizer $f$, so their
derivatives there agree. Taking the infimum over $fz$ gives $\E(w)\le K h(w)^2$.

Conversely assume $D\le Kd_Z^2$ whenever $d_Z\le r$. Fix $z,y$ as in
\eqref{up:identity} and a positive radial bubble $U$ with $\norm{\nabla U}_2=1$.
For $0<\theta<1/2$ let $c=\theta/(1-\theta)$. Take a continuous periodic
piecewise linear function $H$ with $H(0)=0$, period one, and slopes $1,-c$
on $(0,\theta),(\theta,1)$ respectively. Put
\[
 w_k=Uz+h_k,\qquad h_k=k^{-1}H(kU)y .
\]
Since $|H(kU)|/k\le\min\{U,1/k\}$, we have $\PP(w_k)\to1$ by dominated
convergence. The maps are admissible by the scalar Lipschitz chain rule
and cutoff approximation. The pushforward of $|\nabla U|^2 dx$ by $U$
has an $L^1$ density by radial substitution. Thus the two slopes occur with
limiting weights $\theta,1-\theta$ by periodic averaging (first for interval
indicators, then by $L^1$ approximation). Consequently
\[
 \A(h_k)^2\to cG(y)^2,\qquad
 \A(w_k)^2\to\theta G(z+y)^2+(1-\theta)G(z-cy)^2\ge1 .
\]
Choose $\theta$ so small that $\sqrt c\,G(y)<r$. Then $d_Z(w_k)\le
\A(h_k)/\A(w_k)<r$ for large $k$. Passing to the limit yields
\[
 \theta G(z+y)^2+(1-\theta)G(z-cy)^2-1\le KcG(y)^2 .
\]
Use $G(z-cy)^2\ge1-2c\varphi_z(y)$, divide by $\theta$ and let
$\theta\downarrow0$. This proves \eqref{up:identity} even for the local bound.
\end{proof}
The triangle inequality and $\PP(fz)=\A(fz)$ give $0\le\eta\le2d_Z$.
Since $D=\eta(2-\eta)$, the least coefficient for $\eta\le C d_Z^2$ on
$d_Z\le r$ tends to $\K(X)/2$ as $r\downarrow0$. For the quotient deficit
$\A(w)/\norm{F(w)}_q-1/(S\sqrt\Lambda)=\eta/(S\sqrt\Lambda(1-\eta))$
the corresponding limit is $\K(X)/(2S\sqrt\Lambda)$.

We now derive the lower bound in Theorem~\ref{thm:range}.
Write $N$ for the norm of $X$. Take $z=(a,b)\in Z$ and $y=(b,a)$. Apply \eqref{up:identity} with
$\pm ty$, $t>0$. Adding cancels the linear terms. The triangle inequality
and the quadratic mean inequality give
\begin{equation}\label{up:cross}
 \begin{aligned}
 1+\K(X)t^2
 &\ge\frac{G(z+ty)^2+G(z-ty)^2}{2}\\
 &\ge\frac{(1+t)^2}{4}\big(N(a+b)^2+N(a-b)^2\big)
 =\frac{\Lambda(1+t)^2}{2}.
 \end{aligned}
\end{equation}
Indeed, add the components of $z+ty$ and subtract those of $z-ty$.
Take $t=(2-\Lambda)/\Lambda$ if $\Lambda<2$, and let $t\downarrow0$
if $\Lambda=2$. This proves the claimed lower bound.
If $1<\Lambda<2$ and $X$ is strictly convex, equality at this $t$ forces
$a+tb=b+ta$ by equality for the strictly convex function $N^2$. This
would give $a=b$, contradicting $\Lambda>1$. For $\Lambda=1$, $T^2=I$
gives $F=G$ and the parallelogram identity makes $X$ Hilbert, so
\eqref{up:identity} gives $\K=1$.

To realize the full range, we use norms on $\R^2$ with prescribed
points of contact with Euclidean circles. Write $|\cdot|$ for Euclidean
length and suppose
\begin{equation}\label{up:contact}
 |v|\le N(v)\le\sqrt\Lambda\,|v|,
\end{equation}
with equality on the left exactly on the axes and on the right exactly on
the diagonals $|v_1|=|v_2|$. Write $L(x,y)^2=|x|^2+|y|^2$.
Then $F\le\sqrt\Lambda L\le\sqrt\Lambda G$ since $T$ preserves $L$.
Equality requires both inputs on axes and both outputs on diagonals.
Thus $\NJ(X)=\Lambda$ and
\[
 Z=\{(\pm e_i,\pm e_j)/\sqrt2:\{i,j\}=\{1,2\}\}.
\]
Also $d_{\rm BM}(X,\ell_2^2)=\sqrt\Lambda$. The identity yields the
upper bound and $J\oplus J$ intertwines $T$ with a Euclidean isometry
for every isomorphism $J:X\to\ell_2^2$, yielding the reverse bound.

For $z\in Z$, $|\varphi_z|\le R\le L$ forces $\varphi_z$ to be Euclidean
pairing with $z$. Assume $N$ is invariant under signs and permutations.
Then
\begin{equation}\label{up:axis}
 \K(X)=\sup_{t>0}\frac{N(1,t)^2-1}{t^2}.
\end{equation}
Indeed, if the right side is $K<\infty$, then $K\ge1$ by \eqref{up:contact}
and $N(u,v)^2\le u^2+K v^2$ by homogeneity and continuity.
Thus $N(e_1+h)^2\le1+2h_1+K N(h)^2$. Rescale and add the two
axis bounds to use \eqref{up:identity}. For the reverse bound take
$z=(e_1,e_2)/\sqrt2$ and $y=t(e_2,e_1)/\sqrt2$ in \eqref{up:identity}.

To obtain $\K(X)=+\infty$ for $1<\Lambda<2$, put
$s=2/(1+\log_2\Lambda)\in(1,2)$.
The norm of $\ell_s^2$ satisfies \eqref{up:contact} with the stated contact
sets by the power mean inequality. In \eqref{up:axis} the quotient is
$((1+t^s)^{2/s}-1)/t^2\to+\infty$ as $t\downarrow0$.
This example is uniformly convex and uniformly smooth.

The remaining finite values in Theorem~\ref{thm:range} can be realized
while prescribing the lower stability profile of Theorem~\ref{thm:planes}.

\begin{theorem}\label{thm:joint}
Fix $1<\Lambda<2$ and $\Lambda/(2-\Lambda)\le K<\infty$.
For each nondecreasing $f:(0,1]\to(0,\infty)$ with $f(t)\le t^2$,
there exists a real normed plane $X$ satisfying \eqref{up:contact}
with the stated equality sets and
\[
 \NJ(X)=\Lambda,\qquad \K(X)=K,\qquad
 \dNJ(X,\cdot)\sim f,\qquad \Psi_X\sim f .
\]
If $K>\Lambda/(2-\Lambda)$, the squared norms can be taken strongly
convex with Lipschitz gradients, with bounds independent of $f$.
\end{theorem}

\begin{proof}
We use \eqref{eq:buildplane} with $a^2=\Lambda$ and $b^2=\beta$
for a parameter $0\le\beta<2-\Lambda$. To choose $\beta$, write
\[
 B(v)=a_0|v|^2+2c_0|v_1v_2|,\qquad
 a_0=\frac{\Lambda+\beta}{2},\qquad c_0=\frac{\Lambda-\beta}{2}.
\]
Maximizing a quadratic in $1/t$ gives
\[
 \max_{t>0}\frac{B(1,t)-1}{t^2}
 =a_0+\frac{c_0^2}{1-a_0}
 =2\Lambda-1+\frac{(\Lambda-1)^2}{1-a_0},
 \qquad t_*=\frac{1-a_0}{c_0}\in(0,1)
\]
with unique maximizer $t_*$. The maximum increases continuously
from $\Lambda/(2-\Lambda)$ to $+\infty$ as $\beta$ increases from
zero to $2-\Lambda$. Choose $\beta$ so that this maximum equals $K$.
Then $B(v)\le Q(v):=v_1^2+K v_2^2$, with equality at $(1,t_*)$.

For the axis term $A$ of \eqref{eq:buildplane}, the bound
$\omega(s)\le f(2s)\le4s^2$ implies
$A(1,t)\le1+t^2+C\eps t^2$ uniformly in $t$ and $f$.
Decrease $\eps$ so that
$A(1,t)\le1+(K+1)t^2/2$. In particular $A\le Q$ by homogeneity.
Choose the smoothing parameter $\delta$ in \eqref{eq:buildplane}
as in the proof of Theorem~\ref{thm:planes}. On the unit circle, near
$|v_2|=t_*|v_1|$, we have $A<(1-\delta)B$ after decreasing
$\delta$, since $A<B=Q$ at the contact points. Thus $N^2=B$
there by the evenness of the averaging density. On the remaining
compact set $B<Q$, so we can arrange $(1+\delta)B\le Q$ there.
Both choices are uniform in $f$ by the strict quadratic bound on $A$.
Consequently $N^2\le Q$ everywhere, with equality at $(1,t_*)$.

When $\beta>0$ all regularity and contact assertions follow from
the proof of Theorem~\ref{thm:planes}. When $\beta=0$, the two
quadratic forms defining $B$ are positive semidefinite, so
\eqref{eq:buildplane} still defines a norm, since $N^2$ is convex,
even, two-homogeneous and dominates $|\cdot|^2$. The contact sets
are unchanged. Thus \eqref{up:axis} gives $\K(X)=K$ for every such $\beta$.
In both cases \eqref{eq:planesplit} and
\eqref{eq:planediag} give the same lower bound
$m_X(t)\ge c f(ct)$ because $\Lambda-\beta>0$, and
\eqref{eq:plane-test} gives the matching upper bound.
Now \eqref{eq:modlink}, \eqref{eq:planar} and $f(t)\le t^2$ yield
$\dNJ(X,\cdot)\sim f$ and $\Psi_X\sim f$.
This also completes the proof of Theorem~\ref{thm:range}.
\end{proof}

For instance $f(t)=t^2\exp(-1/t^2)$ rules out every power lower
bound even when the sharp upper coefficient is fixed and finite.
\par\endgroup

\begingroup
\section{Optimal dimensional dependence}\label{sec:dim}

Keep $p=2$, $n\ge3$ and $Z\ne\varnothing$. We compare the best lower
coefficient for the squared deficit with a quantity defined on the unit
sphere of the target. Put
\[
 \beta_n(X)=\inf_{d_Z(w)>0}\frac{D(w)}{d_Z(w)^2},\qquad
 \mu_X=\inf_{\substack{G(y)=1\\ y\notin Z}}
        \frac{1-R(y)^2}{\dist_G(y,Z)^2},
 \qquad \inf\varnothing=+\infty .
\]
The modulus in \eqref{eq:njmod} gives the equivalent formula
\[
 \mu_X=\frac{1}{\Lambda}
 \inf_{\substack{0<t\le2\\\NJ(X,t)>0}}\frac{\dNJ(X,t)}{t^2}.
\]
Indeed, the constraint $\NJ(X,t)>0$ excludes exactly the empty
classes, since $F$ is a norm. For an admissible $y$ one has
$1-R(y)^2\ge\mu_X t^2$. Conversely, testing the infimum on the right
at $t=\dist_G(y,Z)$ for each unit $y\notin Z$ proves the reverse
inequality. When every unit pair maximizes, both infima are infinite.

Here $n$ is the dimension of the domain. The definition of $\beta_n(X)$
uses the squared deficit, whereas $b_2(X)$ in \eqref{eq:bestdef} uses
the reciprocal quotient.

\begin{theorem}\label{thm:dim}
Suppose a Hilbert norm $L$ on $E$ satisfies $R\le L\le G$. Then
\begin{equation}\label{eq:dimrate}
 \beta_n(X)\asymp \min\{n^{-1},\mu_X\}
\end{equation}
with absolute comparison constants, independent of both $n$ and $X$.
\end{theorem}

The comparison is uniform because $T^2=I$ gives
$G\le\sqrt\Lambda F=\Lambda R\le2L$. The two upper bounds in
\eqref{eq:dimrate} come from scalar maps and from changes of a constant
direction, respectively. For the lower bound we first control the number
of independent scalar components with small deficit.

Write $\norm g_\nabla=\norm{\nabla g}_2$ for the Dirichlet norm, also
for maps with values in a Hilbert space, and $\langle\cdot,\cdot\rangle_\nabla$
for its inner product. For any nonnegative density satisfying
$\norm{d\sigma/dx}_{q/(q-2)}\le S^{-2}$ define on $\D^{1,2}(\R^n)$
\[
 P_\sigma(g)=\norm g_\nabla^2-\int g^2\,d\sigma
 \ge \norm g_\nabla^2-S^{-2}\norm g_q^2\ge0.
\]
If $f,g$ are Dirichlet orthonormal, then
\begin{equation}\label{eq:trace}
 P_\sigma(f)+P_\sigma(g)\ge \tau_n:=1-2^{-2/n}.
\end{equation}
Indeed, the continuous odd function
$u\mapsto\norm{u_+}_q-\norm{u_-}_q$ has a zero on the unit circle of
their span. At such a zero the two scalar Sobolev inequalities give
\[
 1=\norm{u_+}_\nabla^2+\norm{u_-}_\nabla^2
 \ge S^{-2}\big(\norm{u_+}_q^2+\norm{u_-}_q^2\big)
 =2^{2/n}S^{-2}\norm u_q^2 .
\]
Compute the trace of $P_\sigma$ in an orthonormal basis containing $u$
and use positivity on the other basis vector.

Let $\beta_n^{\rm sc}$ denote the best constant of Bianchi and Egnell
\cite{be} in the normalization
\[
 \norm g_\nabla^2-S^{-2}\norm g_q^2
 \ge \beta_n^{\rm sc}\inf_{U\in\M}\norm{g-U}_\nabla^2.
\]
By Dolbeault, Esteban, Figalli, Frank and Loss
\cite[Theorem~1.1]{deffl} and K\"onig \cite{k1},
$c/n\le\beta_n^{\rm sc}<4/(n+4)$ for an absolute $c>0$.

\begingroup
\begin{lemma}\label{bj:hilbert}
Let $H$ be a real Hilbert space with norm $L$ and $w\in\D^{1,2}(\R^n;H)$.
If $\E_L(w)=\norm w_\nabla^2-S^{-2}\norm{L(w)}_q^2$, then
\begin{equation}\label{eq:hilbertdim}
 \inf_{U\in\M,\,y\in H}\norm{w-Uy}_\nabla^2
 \le \left((\beta_n^{\rm sc})^{-1}+2/\tau_n\right)\E_L(w)
 \le Cn\E_L(w).
\end{equation}
\end{lemma}
\begin{proof}
We may assume $w\ne0$ and restrict $H$ to the separable closed subspace
generated by the essential ranges of $w$ and its derivatives. Set
$d\sigma=S^{-2}(L(w)/\norm{L(w)}_q)^{q-2}\,dx$. The positive operator
$\sum_j\int\partial_j w\otimes\partial_j w\,dx$ has trace
$\norm w_\nabla^2$. In an orthonormal eigenbasis $(e_i)$, the components
$f_i=\langle w,e_i\rangle_H$ are Dirichlet orthogonal. Parseval's
identity and monotone convergence give
\[
 \sum_i P_\sigma(f_i)=\norm w_\nabla^2-\int L(w)^2\dd=\E_L(w).
\]
By \eqref{eq:trace} applied to normalized nonzero components, at most
one index $k$ satisfies $P_\sigma(f_k)<\tau_n\norm{f_k}_\nabla^2/2$.
If none does, choose any nonzero component. In either case
$\sum_{i\ne k}\norm{f_i}_\nabla^2\le2\E_L(w)/\tau_n$.
For any $\eps>0$ scalar stability gives a single $U\in\M$ with
$\norm{f_k-U}_\nabla^2\le(\beta_n^{\rm sc})^{-1}P_\sigma(f_k)+\eps$.
Keeping just the direction $e_k$ yields
\[
 \norm{w-Ue_k}_\nabla^2
 =\norm{f_k-U}_\nabla^2+\sum_{i\ne k}\norm{f_i}_\nabla^2
 \le \left((\beta_n^{\rm sc})^{-1}+2/\tau_n\right)\E_L(w)+\eps .
\]
Let $\eps$ decrease to zero and use $\tau_n\asymp 1/n$.
\end{proof}
\par\endgroup

\begin{proof}[Proof of Theorem~\ref{thm:dim}]
For the upper bounds, fix $z\in Z$. For every scalar $g$ one has
$h(gz)=\inf_{U\in\M}\norm{g-U}_\nabla$. One inequality follows by
testing the direction $z$. For the other, apply a $G$-norming functional
of $z$ to each comparison map and use that $\M$ is a cone. Thus
$\beta_n(X)\le\beta_n^{\rm sc}$. Next take $G(y)=1$ and a positive
scalar bubble $U$ with $\norm U_\nabla=1$. Then
\[
 h(Uy)=\dist_G(y,\R Z)\ge\tfrac12\dist_G(y,Z).
\]
Indeed, comparison with $fz$ bounds the error from below by the
distance to the line $\R z$ after factoring out $|\partial_jU|$
in each derivative. Multiples of $U$ give equality. The last inequality
follows by normalizing a nonzero point on the line, using $Z=-Z$.
Since $D(Uy)=1-R(y)^2$, we obtain $\beta_n(X)\le4\mu_X$.

For the converse take $\A(w)=1$ and assume $\mu_X>0$. Write $D=D(w)$.
Since $R\le L\le G$, $\E_L(w)\le D$. By \eqref{eq:hilbertdim} and
$G\le2L$, for every $\varepsilon>0$ we can choose $v=Uy$ with $U>0$
a scalar bubble, $\norm U_\nabla=1$, and
$\A(w-v)\le e=C_1\sqrt{nD}+\varepsilon$ for an absolute $C_1$.
It suffices to consider $D\le1/4$ and $C_1\sqrt{nD}<1/4$, since
$d_Z(w)\le1$. Take $\varepsilon$ small enough that $e<1/4$.

Use $d\sigma=S^{-2}(R(w)/\norm{R(w)}_q)^{q-2}\,dx$. Then
\[
 \int R(w)^2\,d\sigma=1-D,\qquad
 \int G(w)^2\,d\sigma\le1,\qquad
 \int G(w-v)^2\,d\sigma\le e^2.
\]
By homogeneity,
$\dist_G(w,\R Z)^2\le (G(w)^2-R(w)^2)/\mu_X$ pointwise, with the
right side interpreted as zero if the whole unit sphere is $Z$.
Consequently
\[
 \dist_G(y,\R Z)\norm U_{L^2(\sigma)}
 \le e+\sqrt{D/\mu_X},\qquad
 G(y)\norm U_{L^2(\sigma)}\ge\sqrt{1-D}-e .
\]
Since $G(y)=\A(v)\le1+e$, we have $\norm U_{L^2(\sigma)}\ge1/3$.
Comparison with the maps $U\lambda z$ gives
$d_Z(w)\le e+\dist_G(y,\R Z)\le4e+3\sqrt{D/\mu_X}$.
Letting $\varepsilon\downarrow0$ proves the lower bound.
\end{proof}

Two families of normed planes illustrate the two terms in
\eqref{eq:dimrate}. On $\R^2$ use Euclidean length $|\cdot|$ and put
\[
 P(x)=\frac{4x_1^2x_2^2}{|x|^2},\qquad
 J(x)=|x|^2-P(x)=\frac{(x_1^2-x_2^2)^2}{|x|^2},\qquad P(0)=J(0)=0.
\]

\begin{lemma}\label{lem:baseplane}
For sufficiently small $\delta>0$, let $A$ be the plane with
$N_A(x)^2=|x|^2+\delta P(x)$. Its squared norm is strongly convex
with Lipschitz gradient, $\NJ(A)=\Lambda=1+\delta$, and
\[
 \begin{gathered}
 Z_A=\{(\pm e_i,\pm e_k)/\sqrt2:\{i,k\}=\{1,2\}\},\\
 \mu_A\asymp\delta,\qquad b_A:=\beta_n(A)\asymp\min\{n^{-1},\delta\}.
 \end{gathered}
\]
In particular $\E_A(v)\ge b_A h_A(v)^2$ for every planar pair $v$.
\end{lemma}
\begin{proof}
The Hessian of $P$ is bounded off zero by homogeneity and its gradient
extends continuously to zero. This proves the asserted convexity and
regularity, so the unit sublevel set defines a norm. The bounds
$|x|\le N_A(x)\le\sqrt\Lambda |x|$ are equalities on the axes and the
diagonals, respectively, and only there. Thus $R_A\le|\cdot|\le G_A$
on the product and the eight stated pairs attain the maximum.
For $y=(x,x')$ and $(l,l')=Ty$ we have
\begin{equation}\label{eq:basegap}
 \Lambda G_A(y)^2-F_A(y)^2
 =\delta\{\Lambda[P(x)+P(x')]+J(l)+J(l')\}.
\end{equation}
The expression in braces vanishes precisely on $\R Z_A$. The functions
$P,J$ are comparable to squared Euclidean distances to the unions of
axes and diagonals, respectively. Near $(e_1,e_2)/\sqrt2$ the sum
therefore controls $x_2^2+(x'_1)^2+(x_1-x'_2)^2$. Indeed the two
squared distances of $l,l'$ to the relevant diagonals add up to
$((x_1-x'_2)^2+(x_2-x'_1)^2)/2$. By symmetry, compactness on the rest
of the unit sphere and homogeneity, the braces dominate a fixed multiple
of $\dist(y,\R Z_A)^2$. Comparing the norms and normalizing on each
line now gives $\mu_A\ge c\delta$. The test $y=(e_1,0)$ gives the
opposite bound. Conclude by Theorem~\ref{thm:dim}.
\end{proof}

\begin{corollary}\label{cor:dimplane}
Fix $1<\lambda<2$. For all sufficiently small $\eps>0$ the planes
$X_\eps$ defined by
\[
 N_\eps(x)^2=\max\left\{|x|^2+\eps P(x),
                       \frac{\lambda}{2}(|x_1|+|x_2|)^2\right\}
\]
satisfy $\NJ(X_\eps)=\lambda$, $Z_{X_\eps}=Z_A$, and
\[
 \beta_n(X_\eps)\asymp_\lambda\min\{n^{-1},\eps\}
 \qquad(n\ge3).
\]
\end{corollary}
\begin{proof}
Choose $\eps<(\lambda-1)/2$ small enough for Lemma~\ref{lem:baseplane}.
The maximum defines a norm with the same axis and diagonal contact sets.
We have $N_\eps(x)^2-|x|^2\ge\eps P(x)$ and
$\lambda |x|^2-N_\eps(x)^2\ge c_\lambda J(x)$.
For the second estimate the first branch gives at least
$(\lambda-1)|x|^2/2$, and the other gives
$\lambda(|x_1|-|x_2|)^2/2$. Splitting the gap as in
\eqref{eq:basegap} therefore yields $\mu_{X_\eps}\ge c_\lambda'\eps$.
Conversely, normalize $(e_1+t e_2,e_2+t e_1)$ in $G_\eps$.
For small $t>0$ the inputs use the first branch and the outputs are
diagonal. Writing $y_t$ for the normalized pair, we have
\[
 1-R_\eps(y_t)^2=\frac{\eps P(1,t)}{1+t^2+\eps P(1,t)}\le4\eps t^2 .
\]
The two off-axis coordinates give distance at least $c_\lambda t$
from $Z_A$. Apply Theorem~\ref{thm:dim}.
\end{proof}
\par\endgroup

\begingroup
\section{Attainment and nonattainment}\label{sec:attain}

For scalar functions K\"onig \cite{k1,k2} proved that the best
Bianchi--Egnell coefficient lies strictly below the local threshold
$4/(n+4)$ and is attained. Nonattainment at a local threshold also
arises in the one-dimensional fractional problem, as reported by
Fang \cite[Theorem~1]{fang}. We keep $n\ge3$ and the first-order
gradient fixed. We ask whether agreement of the target norms near
the maximizing directions determines attainment when the global and
local coefficients coincide.

Put $d=d_Z(w)$ and, for $d>0$, define
\[
 \Q_j(w)=\frac{D_j(w)}{d^2},\qquad
 (D_0,D_1,D_2)=\left(D,\eta,\frac{\eta}{1-\eta}\right).
\]
In particular $\inf\Q_0=\beta_n(X)$ and
$\inf\Q_2=S\sqrt\Lambda\,b_2(X)$ by \eqref{eq:bestdef}.
For each $j$ write
\[
 B_j(X)=\inf_{d>0}\Q_j,\qquad B_j^{\mathrm{loc}}(X)=
 \lim_{t\downarrow0}\inf_{0<d\le t}\Q_j,\qquad
 B_j(X;r)=\inf_{d\ge r}\Q_j .
\]
Here $r$ denotes a distance, independently of the exponent used earlier.
The three deficits are comparable near equality. Attainment is sensitive
to their precise normalization.

\begin{theorem}[Attainment at the local threshold]\label{thm:attain}
Fix $n\ge3$ and $j\in\{0,1,2\}$. There are two uniformly convex and
uniformly smooth norms on $\R^3$, smooth away from zero, with
\[
 \NJ(X_\pm)=\Lambda>1,\qquad
 d_{\rm BM}(X_\pm,\ell_2^3)=\sqrt{\Lambda},\qquad
 \K(X_\pm)=1+4(\Lambda-1).
\]
They have the same eight maximizing pairs $Z$. Their functions $G$ and
$F$ coincide on a neighborhood of $Z$ in $\R^3\times\R^3$. For some
$\gamma_j>0$ one has
\[
 B_j(X_+)=B_j^{\mathrm{loc}}(X_+)
 =B_j(X_-)=B_j^{\mathrm{loc}}(X_-)=\gamma_j .
\]
The infimum is attained on $X_+$. On $X_-$ every minimizing sequence
has $d_Z\to0$, and the infimum is not attained. For all sufficiently
small $r>0$ the constrained infima are given by \eqref{att:exactformula}.
In particular, for $j=0$ they satisfy
\[
 B_0(X_+;r)=\gamma_0,\qquad
 B_0(X_-;r)=\gamma_0+a\exp\!\left(-\frac1{2r^2-r^4}\right)
 \quad(a>0).
\]
\end{theorem}

The pair of norms depends on $j$. In every case $\K$ refers to the
squared deficit of Section~\ref{sec:reverse}. The agreement near $Z$
is a property of finite-dimensional norms. It does not assert equality
of the two quotients on any neighborhood in the Sobolev space.

\begin{proof}[Proof of Theorem~\ref{thm:attain}]
Fix the plane $A$ of Lemma~\ref{lem:baseplane}, with $\delta>0$ small
and $\Lambda=1+\delta$. We will choose $c>0$ after fixing $n$ and
$\delta$. The proof calibrates the change in the target norm so that
the prescribed quotient equals its lower bound on a test map.
Write $D=T_j(D_j)$, where $T_0(s)=s$, $T_1(s)=2s-s^2$ on $[0,1]$,
and $T_2(s)=1-(1+s)^{-2}$ on $[0,\infty)$. These scalar functions are
increasing and concave. For a small parameter $c>0$ set
\[
 \gamma_0=2c,\quad \gamma_1=\gamma_2=c,\quad \beta=\delta-2\Lambda c,\quad
 a=\beta/\Lambda,\qquad L_j(z)=2cz-T_j(\gamma_jz).
\]
Here $L_0=0$, $L_1(z)=c^2z^2$, and for $0\le z\le1$ all three satisfy
$L_j(0)=L_j'(0)=0$, $0\le L_j''(z)\le6c^2$. We take $c$ so small that
$\beta>\delta/2$ and $\beta+3\Lambda c^2<\delta$.

Use smooth cutoffs in $[0,1]$, all valued in $[0,1]$. Take $\psi=1$ near
$0$, vanishing on $[1/16,1]$, and $\xi=0$ on $[0,1/16]$, equal to one
on $[1/8,1]$. Take $\zeta=1$ near $0$, zero on $[1/2,1]$, and $\chi_0=0$
on $[0,1/2]$, equal to one on $[3/4,1]$. Choose a smooth bump $\omega$
supported in $(3/4,1)$ with $\omega(u_0)=1$ at one interior point. Put
\[
 \chi_-(u)=\chi_0(u)(1-e^{-1/(1-u)}),\qquad
 \chi_+(u)=\chi_-(u)+\omega(u)(1-\chi_-(u)),
\]
extending at $u=1$ by continuity. For $(x,t)\in\R^2\times\R$ nonzero set
\[
 m=|x|^2+t^2,\quad z=t^2/m,\quad
 u=4x_1^2x_2^2/m^2,\quad \ell=t\,\xi(x_2^2/m)\zeta(u).
\]
For fixed $j$ write $\alpha_0=0$, $\alpha_1=\alpha_2=\delta/100$ and define
\begin{equation}\label{att:norm}
 \begin{aligned}
 N_\pm(x,t)^2={}& N_A(x)^2+t^2+\delta\psi(1-z)J(x)+\alpha_j\ell^2\\
 &+\chi_\pm(u)\,[\beta t^2+\Lambda m L_j(z)] .
 \end{aligned}
\end{equation}
\begingroup
At the origin take value zero. To check smoothness near the vertical
axis, note that $N_A(x)^2+\delta J(x)=\Lambda|x|^2$ where $\psi=1$,
and both remaining corrections vanish there. The two functions
$\chi_\pm$ extend smoothly at $u=1$ because $\exp(-1/(1-u))$
is flat there and $\omega$ vanishes near one. On the rest of the unit
sphere, away from a fixed neighborhood of the vertical axis, $|x|$ is
bounded below. Thus $P,J$ and all cutoff factors there have bounded
derivatives through order two. As $L_j(0)=L_j'(0)=0$ and
$0\le L_j''\le6c^2$, the product rule gives, on $m=1$,
\[
 \big\|\nabla^2(N_\pm^2-m)\big\|_{\rm op}
 \le C\big(\delta+\alpha_j+\beta+\Lambda c^2\big)\le C'\delta.
\]
The constants depend only on the fixed cutoffs. The Hessian is
zero-homogeneous, so after taking $\delta$ small and then $c$ small
we have $I_3\le\nabla^2N_\pm^2\le3I_3$ off the origin. The gradients
extend by zero there by homogeneity. Integrating along segments,
splitting at the origin if necessary, gives global strong convexity
and Lipschitz gradients. Since $N_\pm^2$ are even and two-homogeneous,
their unit sublevel sets define norms. The Hessian bounds give uniform
convexity and uniform smoothness of these norms.
\par\endgroup

The three corrections have disjoint nonzero sets. On them respectively
$|x|^2\le t^2/15$, $t^2\le15|x|^2$, and $t^2\le(\sqrt2-1)|x|^2$.
Using $L_j(z)\le3c^2z^2$ gives
\begin{equation}\label{att:bounds}
 N_A(x)^2+t^2\le N_\pm(x,t)^2\le
 \min\{N_A(x)^2+(1+\beta+3\Lambda c^2)t^2,\ \Lambda N_A(x)^2+t^2\}.
\end{equation}
Thus $|\cdot|\le N_\pm\le\sqrt\Lambda|\cdot|$. Since $1+\beta+3\Lambda c^2
<\Lambda$, the maximizing pairs have zero third coordinates. The planar
tests give $\NJ(X_\pm)=\Lambda$ and exactly the same $Z$ as on the plane.
The bump vanishes near both the axes and the planar diagonals, so
$G_+=G_-$ and $F_+=F_-$ on a neighborhood of $Z$. The Banach--Mazur distance to $\ell_2^3$ equals $\sqrt\Lambda$ in both cases. In fact any isomorphism
$J_0:X_\pm\to\ell_2^3$ gives $\sqrt\Lambda=\norm{T}_{G\to G}\le
\norm{J_0}\norm{J_0^{-1}}$ by applying $J_0$ to both inputs. The
Euclidean comparison gives the converse.

We next bound the quotient for an arbitrary competitor.
Fix $j$ and either choice of sign. We write $\A,h,\E,R$ for the
quantities associated with this norm. In block coordinates write
$w=(v,s)$, with
$v$ the planar pair and $s$ the two third coordinates. Set
\[
 d\sigma=S^{-2}\left(\frac{R(w)}{\norm{R(w)}_q}\right)^{q-2}dx,\quad
 A_0=\A_A(v),\quad B=\norm s_\nabla,\quad I=\A(w)^2-A_0^2-B^2,
\]
\[
 V=A_0^2-\int R_A(v)^2\dd,\qquad H=B^2-\int |s|^2\dd .
\]
All three errors $I,V,H$ are nonnegative by \eqref{att:bounds} and H\"older.
In particular $V\ge\E_A(v)\ge b_Ah_A(v)^2$. Comparing $w$ with $fz$
by \eqref{att:bounds} also gives
\begin{equation}\label{att:distance}
 B^2+h_A(v)^2\le h^2\le B^2+\Lambda h_A(v)^2.
\end{equation}
For each output $(x_i,t_i)$ of $Tw$, define $m_i,z_i,u_i$ as just
before \eqref{att:norm}, setting the ratios to zero at the origin. Define
\[
 L=\int\sum_{i:\,u_i\le1/2} t_i^2\dd,\quad
 W=\int\sum_i m_i L_j(z_i)\dd,\quad
 \varpi(z)=\exp[-1/(2z-z^2)]\ (0<z\le1),\quad \varpi(0)=0.
\]
Hereafter write $f_j(z)=(az+L_j(z))\varpi(z)$, and use $\epsilon_-=1$,
$\epsilon_+=0$. At one output put
$\Delta=N_A(x)^2+(1+\beta)t^2+\Lambda m L_j(z)-N_\pm(x,t)^2$.
Then
\begin{equation}\label{att:point}
 \Delta/\Lambda\ge
 \epsilon_\pm m f_j(z)+\rho\,{\bf1}_{\{u\le1/2\}}t^2,\qquad
 \rho=a(1/2-e^{-1})>0.
\end{equation}
Indeed, if $u>1/2$ the first two corrections vanish and
$1-\chi_-(u)\ge \varpi(z)$ since $u\le(1-z)^2$.
If $u\le1/2$, $\chi_\pm=0$ and the other corrections cost at most
$\beta t^2/2$, while $\varpi(z)\le e^{-1}$. Since $\E=\A^2-\int R(w)^2\dd$, integration gives
\[
 \E\ge I+V+2cB^2+(1-2c)H+\rho L-W
       +\epsilon_\pm\int\sum_i m_i f_j(z_i)\dd .
\]
We control the nonlinear correction by
\begin{equation}\label{att:moment}
 W\le\A^2 L_j(B^2/\A^2)+C c^2(I+V+H+L).
\end{equation}
For $j=0$ this is immediate. We prove \eqref{att:moment} for $j=1,2$
after establishing \eqref{att:exactformula}. The constant $C$ is
independent of small $c$.

Normalize $\A=1$. By \eqref{att:distance}, $0\le d^2-B^2\le\Lambda V/b_A$.
Take $c$ small enough to absorb $Cc^2(I+V+H+L)$ and
$2c(d^2-B^2)$, using $\rho\ge\delta(1/2-e^{-1})/(2\Lambda)$.
Since $L_j$ is nondecreasing, some $k>0$ satisfies
\begin{equation}\label{att:master}
 D\ge T_j(\gamma_j d^2)+k(I+V+H+L)
        +\epsilon_\pm\int\sum_i m_i f_j(z_i)\dd .
\end{equation}
In particular $\Q_j\ge \gamma_j$. The last integral is essential to the exact
lower bound away from the extremal family.

For small $t>0$ define
\[
 \theta_j(t)=\frac{T_j^{-1}\big(T_j(\gamma_jt)+f_j(t)\big)}{t}.
\]
Thus $\theta_j(t)>\gamma_j$ and $\theta_j(t)\to \gamma_j$ as $t\downarrow0$. For all
sufficiently small $r>0$ we claim
\begin{equation}\label{att:exactformula}
 \boxed{\displaystyle
 B_j(X_-;r)=\theta_j(r^2),\qquad
 B_j(X_+;r)=\gamma_j .}
\end{equation}
For $j=0$, $\theta_0(t)=2c+a\,\varpi(t)$, as in Theorem~\ref{thm:attain}.

To prove the lower bound for $X_-$, take $\A=1$ and put $t=r^2$.
\begingroup
For small $t$ the tangent at $t$ supports $f_j$ on all of $[0,1]$
and touches it only at $t$. In fact, with $g(z)=2z-z^2$ one has
\[
 \varpi'(z)=\varpi(z)\frac{g'(z)}{g(z)^2},\qquad
 \varpi''(z)=\frac{\varpi(z)}{g(z)^4}
 \big((1-2g(z))g'(z)^2+g(z)^2g''(z)\big).
\]
Both are positive near zero. The factor $az+L_j(z)$ is positive,
increasing and convex there, so $f_j$ is strictly convex on some
$[0,z_0]$. On $[z_0,1]$ its minimum is positive, whereas the tangent
lines converge uniformly to zero since $f_j(0)=f_j'(0)=0$.
Write $l=f_j'(t)>0$ and $b=tl-f_j(t)>0$.
\par\endgroup
As $\int\sum m_i\dd\le A_0^2+B^2\le1$ and
$\int\sum t_i^2\dd=B^2-H$, we have
\[
 \int\sum m_i f_j(z_i)\dd
 \ge l(B^2-H)-b\ge l d^2-b-l(\Lambda V/b_A+H).
\]
Since $l\to0$, the error terms use at most half of $k(V+H)$ in \eqref{att:master}. For
$\nu=d^2\ge t$, {$l\nu-b-\nu f_j(t)/t=b(\nu/t-1)\ge0$, with equality only for $\nu=t$.} Moreover
\[
 \frac{T_j(\theta_j(t)\nu)-T_j(\gamma_j\nu)}{\nu}
   =\int_{\gamma_j}^{\theta_j(t)} T_j'(y\nu)\,dy
   \le \frac{f_j(t)}t
\]
{Indeed $T_j'$ is nonincreasing, so the integral is bounded by its
value at $\nu=t$, which equals $f_j(t)/t$ by the definition of
$\theta_j$. Here $t$ is small enough that $\theta_j(t)<1$.} This proves
$D\ge T_j(\theta_j(t)d^2)$ and hence the lower bound.

To obtain equality, let $U$ be a positive scalar bubble, take
$z_*=(e_1,e_2)/\sqrt2$, and set
$w_\tau=U(z_*,\tau e_1)$ in block coordinates. For $\nu=\tau^2/(1+\tau^2)$
with $(1-\nu)^2>3/4$, the input corrections vanish and \eqref{att:distance}
gives $d^2=\nu$. The two outputs have $z_i=\nu$ and $u_i=(1-\nu)^2$.
In fact, dividing the squared output norm by $\Lambda$ times the squared input norm gives
\[
 1-D=1-\nu+\nu/\Lambda+\chi_\pm((1-\nu)^2)\,[a\nu+L_j(\nu)].
\]
Thus for $X_-$ we have $D=T_j(\gamma_j\nu)+f_j(\nu)$. Taking $\nu=r^2$
gives equality. For $X_+$ take $\nu=1-\sqrt{u_0}>0$ to get
$D=T_j(\gamma_j\nu)$. For $\nu\downarrow0$ these same tests give the common
local threshold, since $\omega$ vanishes near one. This proves
\eqref{att:exactformula} and forces $d\to0$ along every minimizing sequence
for $X_-$.

For $X_-$, equality forces $d=r$ since $b>0$, and $I=V=H=L=0$.
Thus $v=Uz$ for a scalar bubble and $z\in Z$ by Lemma~\ref{lem:baseplane}
and closedness of the scalar extremal cone. Here $v\ne0$ by
\eqref{att:distance} and $I=0$. Since $U$ is nonzero almost everywhere, both $m_i$ and the density of $\sigma$ are positive almost everywhere. The tangent equality gives $z_i=r^2$
for both outputs almost everywhere. Hence $|(Ts)_i/U|=r/\sqrt{2(1-r^2)}$
where $s$ denotes the third-coordinate pair. The signs are constant
since these ratios belong to $W^{1,2}_{\rm loc}$ and have constant
nonzero modulus. Inverting $T$, the minimizers are precisely
$U(z,\pm r e_i/\sqrt{1-r^2})$, with either input index $i$ for $j=0$
and the input on the $e_1$ axis for $j=1,2$. Indeed the alternative would
activate $\ell$ at the $e_2$ input and violate $I=0$.

We return to the nonlinear correction in \eqref{att:moment} for $j=1,2$.
Normalize $A_0^2+B^2=1$ and
write $b=B^2$, so $\A^2=1+I$. The density $d\sigma/dx$ is unchanged
by this rescaling. If $b>1/2$, the region $u_i>1/2$ satisfies
$t_i^2\le(\sqrt2-1)|x_i|^2$, whence
\[
 H+L\ge b-(\sqrt2-1)(1-b)\ge(2-\sqrt2)/2 .
\]
As $W\le3c^2b$, this suffices. Assume $b\le1/2$. Put
$\mathcal R=I+V+H$ and assume $\mathcal R$ small, since otherwise
$W\le3c^2$ suffices. All constants below may depend on $n$, the plane
and the fixed cutoffs.

By $b_Ah_A^2\le V$, choose a scalar bubble $g$, $\norm g_\nabla=1$,
and $z\in Z$ such that, writing $\lambda=\sqrt{1-b}$,
\[
 \norm{v-\lambda g z}_\nabla^2\le C V .
\]
Indeed one can replace the coefficient of an approximant by $A_0$
using the reverse triangle inequality. For $V=0$ use closedness.
As $\sum P_\sigma(v_i)\le V$ and $\lambda^2\ge1/2$, this implies
$P_\sigma(g)\le CV$. Let $y_i=\langle s_i,g\rangle_\nabla$.
By \eqref{eq:trace} the form $P_\sigma$ is bounded below on $g^\perp$
by $\tau_n/2$ times the squared Dirichlet norm. Using
$P_\sigma(s_i-y_i g)\le 2P_\sigma(s_i)+2y_i^2 P_\sigma(g)$, we get
\[
 b-|y|^2=\norm{s-gy}_\nabla^2
 \le C\sum P_\sigma(s_i-y_i g)\le C(H+V).
\]
Let $k$ index the input of $z$ on the $e_2$ axis. Then
$\ell(\lambda z_k,y_k)=y_k$ since $\lambda^2/(\lambda^2+2y_k^2)\ge1/3$.
The function $\ell$ in \eqref{att:norm} is homogeneous of degree one for
real scalars and Lipschitz, by smoothness on the sphere.
Apply it to each derivative of the $k$th input of $w$ and of
$g(\lambda z,y)$. The sum of the squared $L^2$ norms for the former
is at most $I/\alpha_j$ by \eqref{att:norm}, so $y_k^2\le C\mathcal R$.
Choose $y_0$ supported on the other input with length $\sqrt b$ and
matching sign. Then $|y-y_0|^2\le 2y_k^2+b-|y|^2$. We obtain
\[
 w_0=g(\lambda z,y_0),\qquad \norm{w-w_0}_\nabla^2\le C\mathcal R.
\]

The functions $(x,t)\mapsto (t^2-bm)/\sqrt m$ are uniformly Lipschitz
for $0\le b\le1$, with value zero at the origin. Both outputs of $Tw_0$
annihilate this function. {In fact the planar and vertical parts of each output have squared lengths $(1-b)g^2/2$ and $bg^2/2$, respectively. The Lipschitz bound also follows by differentiating $t^2/\sqrt m-b\sqrt m$ off zero, where its gradient is bounded by $4$.} Since $\int |w-w_0|^2\dd\le\norm{w-w_0}_\nabla^2$,
\[
 \int\sum_i m_i(z_i-b)^2\dd\le C\mathcal R .
\]
Taylor's formula at $b$ with $L_j''\le6c^2$ now gives
\[
 W\le L_j'(b)(b-H)+[L_j(b)-bL_j'(b)]\int\sum_i m_i\dd+Cc^2\mathcal R
 \le L_j(b)+Cc^2\mathcal R.
\]
\begingroup
For clarity, let $M_0=\int\sum_i m_i\dd$. The orthogonality of $T$
for the Euclidean norm and $R_A(v)\le|v|$ give
\[
 1\ge M_0=\int(|v|^2+|s|^2)\dd
 \ge (A_0^2-V)+(b-H)=1-V-H.
\]
Since $0\le bL_j'(b)-L_j(b)=\int_0^b zL_j''(z)\,dz\le3c^2$ and
$L_j'(b)\ge0$, replacing $M_0$ by one in the preceding upper bound
costs at most $3c^2(V+H)$. Finally, the derivative of
$uL_j(b/u)$ is $L_j(b/u)-(b/u)L_j'(b/u)$, of absolute value at
most $3c^2$ for $u\ge1$. Integrating from $1$ to $1+I=\A^2$ gives
$L_j(b)\le(1+I)L_j(b/(1+I))+3c^2 I$. This proves \eqref{att:moment}
for both remaining normalizations.
\par\endgroup

It remains to verify the assertion about $\K$. Write $K=1+4\delta$.
For the plane $A$, $N_A(x)^2\le x_1^2+Kx_2^2$, with the same bound
after exchanging the indices. Moreover
$(N_A(1,t)^2-1)/t^2\to K$ as $t\to0$. Thus \eqref{up:axis}
gives $\K(A)=K$. By \eqref{att:bounds}, $F_\pm(w)\ge F_A(v)$ and
\eqref{att:distance},
\[
 \E_\pm(w)\le\E_A(v)+(1+\beta+3\Lambda c^2)B^2
 \le K\big(h_A(v)^2+B^2\big)\le K h_\pm(w)^2.
\]
On planar tests both the deficit and the distance are unchanged.
This proves $\K(X_\pm)=K$.
\end{proof}

To see why the construction depends on $j$, take the two norms built
for $j=0$. For either norm, whenever $d>0$ we have
\[
 \frac{\eta}{d^2}=\frac{\Q_0}{2-\eta}>\frac{\gamma_0}{2}.
\]
The tests $w_\tau$ as $\tau\downarrow0$ approach this bound.
Hence neither space admits a minimizer for $\Q_1$ or $\Q_2$ with
these norms. For the two norms built for $j=2$ we instead obtain
\[
 b_2(X_\pm)=
 \inf_{d_Z(w)>0}\frac{1}{d_Z(w)^2}
 \left(\frac{\norm{D_Gw}_2}{\norm{F(w)}_q}-\frac{1}{S\sqrt\Lambda}\right)
 =\frac{c}{S\sqrt\Lambda} .
\]
This time only $X_+$ admits a minimizer for that quotient.
For each separate construction, the mean value theorem gives
\[
 \lim_{r\downarrow0}
 \frac{B_j(X_-;r)-\gamma_j}{\exp(-1/(2r^2-r^4))}
 =\frac{a}{T_j'(0)}.
\]
Thus the excess over the local threshold is positive and smaller than
every positive power of $r$ for small $r$.
\par\endgroup

\section{Examples and applications}\label{sec:examples}
We first illustrate the reverse estimate at $p=2$. We then return to
general $1<p<n$ to compare stability in different target spaces and
to treat a critical variational problem.

\begingroup
Dual planes can have the same von Neumann--Jordan constant and
different upper coefficients. Let $1<s<2$, $\Lambda=2^{2/s-1}$ and
$r=s/(s-1)>2$. Then
\[
 \NJ(\ell_r^2)=\NJ(\ell_s^2)=\Lambda,\qquad
 \K(\ell_r^2)=r-1,\qquad \K(\ell_s^2)=+\infty .
\]
Indeed, in rotated and rescaled coordinates the norm of $\ell_r^2$ is
$N(x,y)=(\tfrac12(|x+y|^r+|x-y|^r))^{1/r}$. The power mean and the
inequality $\norm{\cdot}_r\le\norm{\cdot}_2$ give \eqref{up:contact}
with the required equality sets. Write $A(t)$ for the average of
$|1+t|^r$ and $|1-t|^r$. Then $H(t)=N(1,t)^2=A(t)^{2/r}$ satisfies
\[
 H''(t)\le (2/r)A(t)^{2/r-1}A''(t)\le2(r-1)
\]
by the power mean inequality for exponents $r-2$ and $r$.
Since $H'(0)=0$ and $H''(0)=2(r-1)$, \eqref{up:axis} gives the claim.

Even when both coefficients are fixed, the optimal lower power can vary.
Take $\Lambda=3/2$ and $K=5$. Then $\beta=1/3$, $a_0=11/12$
and $t_*=1/7$ in the proof of Theorem~\ref{thm:joint}.
Apply that theorem to $f_1(t)=t^2$ and $f_2(t)=t^6$.
The resulting planes have the same sharp Sobolev coefficient $S\sqrt{3/2}$,
Banach--Mazur distance $\sqrt{3/2}$ to $\ell_2^2$, eight maximizing
pairs and optimal upper coefficient $5$ for $D$. Their least powers in
a lower estimate $\eta\ge c\,d_Z^\alpha$ are $2$ and $6$, respectively.
For either plane the local sharp upper coefficient for $\eta$ is $5/2$.
\par\endgroup

We return to $1<p<n$, $q=np/(n-p)$, $S=S_{n,p}$ and
$r=\max\{2,p\}$.
The next two examples show that the conditions on $m$ and $\kappa$
in Theorem~\ref{thm:criterion} are independent.

For $X=\ell_\infty^3$ one has $M=\sqrt2$. The $G$-unit vectors
\[
 x=2^{-1/2}\big((1,1,1),(1,-1,0)\big),\qquad
 y=2^{-1/2}\big((1,1,-1),(1,-1,0)\big)
\]
have midpoint in $Z$. Here $m(s)>0$ for every $s>0$ in its domain,
but $\kappa(\sqrt2)=0$. Thus the sequential conclusion of
Theorem~\ref{thm:criterion} fails.

In fact, even the exact values of $\dNJ$ near zero cannot distinguish
this example from $\ell_\infty^2$, which has stability by
Theorem~\ref{thm:planes}. For every integer $d\ge2$ we have
\begin{equation}\label{eq:cubemod}
 \dNJ(\ell_\infty^d,t)=2t^2-\tfrac12t^4
 \qquad(0<t\le 1/16).
\end{equation}
To prove this, fix $G(a,b)=1$ and put $A=\norm a_\infty$,
$B=\norm b_\infty$, $h=1/\sqrt2$ and $L=A+B$. Write
\[
 \rho=\big((A-h)^2+(B-h)^2\big)^{1/2},\qquad
 e=\max_{\pm}\{L-\norm{a\pm b}_\infty\},\qquad
 g(s)=2s^2-\tfrac12s^4.
\]
Since $\rho^2=2-\sqrt2 L$ and $1\le L\le\sqrt2$, we obtain
\[
 2-F(a,b)^2\ge 2-L^2+\tfrac12 Le
 \ge g(\rho)+\tfrac12 e .
\]
Here $\NJ(\ell_\infty^d)=2$, as witnessed by
$a=h(e_1+e_2)$, $b=h(e_1-e_2)$ in the standard basis.
Every maximizing unit pair has component norms $h,h$.

Suppose $\dist_G((a,b),Z)\ge t$. Since $g$ is increasing on
$[0,\sqrt2]$, it remains to consider $\rho<t$ and $F(a,b)^2>1$.
Choose coordinates $i,j$ attaining $\norm{a+b}_\infty$ and
$\norm{a-b}_\infty$, respectively. They are distinct, since a common
coordinate would give $F(a,b)^2=a_i^2+b_i^2\le1$.
Let $\varepsilon$ and $\tau$ be the signs of $a_i+b_i$ and $a_j-b_j$.
Replace $(a_i,b_i)$ by $(\varepsilon h,\varepsilon h)$ and
$(a_j,b_j)$ by $(\tau h,-\tau h)$, and project all remaining entries
of both vectors onto $[-h,h]$. This produces an element of $Z$.
At coordinate $i$ the nonnegative numbers $A-\varepsilon a_i$ and
$B-\varepsilon b_i$ sum to at most $e$, and at $j$ the same holds
for $A-\tau a_j$ and $B+\tau b_j$. Thus the two vectors change by
at most $|A-h|+e$ and $|B-h|+e$ in the sup norm. It follows that
\[
 t\le \rho+\sqrt2 e,\qquad
 g(t)-g(\rho)\le4t(t-\rho)\le4\sqrt2\,t e\le e/2.
\]
This proves the lower bound in \eqref{eq:cubemod}.
For equality choose $A,B\ge0$ on the unit circle with $\rho=t$
and put $a=A(e_1+e_2)$, $b=B(e_1-e_2)$. The component norms of every
maximizer give a distance of at least $\rho$, and replacing $A,B$
by $h,h$ realizes that distance. Since $F(a,b)=A+B$, the loss is
exactly $g(t)$.

To see that the other condition in Theorem~\ref{thm:criterion} is
also essential, fix $2<s_0<\infty$ and a sequence
$2<s_1<s_2<\cdots$ increasing to $s_0$. Take
\[
 X=\left(\bigoplus_{k=0}^\infty\ell_{s_k}^2\right)_{\ell_2}.
\]
The $k$-th summand has constant $2^{1-2/s_k}$ \cite{clarkson}.
The quotient $Q_X$ is an average of the block quotients weighted by
the squared block $G$-lengths. Hence $Z$ consists of maximizers in
block zero. Unit maximizing pairs in blocks $k\ge1$ have distance
$\sqrt2$ from $Z$ and their quotients tend to $\NJ(X)$.
Thus $m(1)=0$. On the other hand the coordinate spaces have a common
convexity bound $c t^{s_0}$ by Clarkson's inequalities \cite{clarksonuc}.
The next lemma gives the same power for $G$, so
$\kappa(t)\ge\delta_{(E,G)}(t)>0$.

\begin{lemma}\label{lem:sum}
An $\ell_2$ sum of spaces with $\delta_i(t)\ge a t^\beta$,
$\beta\ge2$, has modulus at least $c(a,\beta)t^\beta$.
\end{lemma}
\begin{proof}
Write two unit vectors componentwise as $a_i u_i,b_i v_i$ with
$a_i,b_i\ge0$ and unit directions. Set $l_i=(a_i+b_i)/2$,
$m_i=\min(a_i,b_i)$ and $h_i=\norm{u_i-v_i}$ in the $i$-th space.
By extracting the common length $m_i$, the midpoint component has
norm at most $l_i-a m_i h_i^\beta$. The deficit in the squared norm
of the midpoint is therefore at least
\[
 \frac14\sum_i(a_i-b_i)^2+a\sum_i m_i^2h_i^\beta .
\]
Since $\sum_i m_i^2\le1$, the last sum without $a$ dominates
$(\sum_i m_i^2h_i^2)^{\beta/2}$ by Jensen's inequality. The distance
between the vectors is at most
$\norm{(a_i-b_i)}_2+(\sum_i m_i^2h_i^2)^{1/2}$.
The first term is at most two. Passing from the squared norm deficit
to the norm deficit loses at most a factor of two.
\end{proof}

For Lebesgue spaces, the geometry of the maximizing pairs determines
the sharp stability exponent explicitly.

\begin{theorem}\label{thm:Lr}
Let $X=L^s(\mu;\R)$, $1<s<\infty$, with $\dim X\ge2$. Put
\[
 \beta=\begin{cases}
 2,&\dim X=2,\\
 \max\{2,s\},&\dim X\ge3 .
 \end{cases}
\]
The sharp coefficient in \eqref{eq:main} is $S_{n,p}2^{|1/s-1/2|}$.
For $s\ne2$ the following quantities have the same order,
\begin{equation}\label{eq:geomorder}
 \dNJ(X,t)\asymp_s m(t)\asymp_s \kappa(t)\asymp_s t^\beta
 \qquad(t\downarrow0).
\end{equation}
For all $1<s<\infty$ the stability profile satisfies
\begin{equation}\label{eq:dimension}
 \Psi(t)\asymp_{n,p,s} t^\alpha,\qquad
 \alpha=\begin{cases}
 \max\{2,p\},&\dim X=2,\\
 \max\{2,p,s\},&\dim X\ge3 .
 \end{cases}
\end{equation}
Here $\asymp$ means two-sided bounds by positive constant multiples
at the same argument. The constants and the range of small $t$
depend only on the indicated parameters. In particular $\alpha$
is the least exponent in $\eta(w)\ge c\,d_Z(w)^\alpha$.
\end{theorem}

\begin{proof}
Write $c=(a+b)/\sqrt2$, $d=(a-b)/\sqrt2$ and
$V=\norm{(|a|^2+|b|^2)^{1/2}}_s=\norm{(|c|^2+|d|^2)^{1/2}}_s$.
For now set $M_s=2^{|1/s-1/2|}$. We recall the inequalities giving
Clarkson's value $\NJ(X)=M_s^2$ \cite{clarkson}, since their
near-equality cases are needed below.
\[
 \begin{array}{ll}
 s>2:& F\le M_s(\norm c_s^s+\norm d_s^s)^{1/s}\le M_s V\le M_s G,\\
 s<2:& F\le V\le(\norm a_s^s+\norm b_s^s)^{1/s}\le M_s G .
 \end{array}
\]
For the first line use Minkowski's inequality in $L^{s/2}$ at the
last step. For the second line apply the triangle inequality of
$\ell_{2/s}^2$ to the integral of $(|c|^s,|d|^s)$ at the first step.
For $s>2$ equality holds exactly when $c,d$ are disjointly supported
and have equal norms. For $s<2$ this condition applies to $a,b$.
Necessity follows from the strict power-mean comparison off equality
and the pointwise middle inequality. Substitution proves sufficiency.
Two disjoint unit vectors exist in every $L^s$ of dimension at least
two. Indeed, if a nonzero function cannot be split into two nonzero
restrictions, the functions on its support span only one dimension,
as seen by taking ratios. This reasoning also gives three disjoint
unit vectors when the dimension is at least three. For $s=2$,
$F=G$ and $Z$ is the whole $G$-unit sphere.
Corollary~\ref{cor:hilbert} with $m=+\infty$ gives
$\Psi(t)\asymp_{n,p} t^r$.

For $s\ne2$ normalize $G=1$, put $\tau=1-F/M_s$ and denote the
two functions required to be disjoint by $u,v$. Then
\begin{equation}\label{eq:overlap}
 \big|\norm u_s-\norm v_s\big|\le C_s\sqrt{\tau},
 \qquad
 \int\min\{|u|,|v|\}^s\,d\mu\le C_s\tau .
\end{equation}
For the first estimate in \eqref{eq:overlap}, restrict the comparison of the two power means
to the positive quadrant of the Euclidean unit circle. The unique
equality point is at angle $\pi/4$, where the second derivative of
$\cos^s\theta+\sin^s\theta$ is nonzero. The length of the pair of
norms is bounded above and below. For the second estimate take the
$s$-th powers in the middle comparison. The absolute difference of
$(A^2+B^2)^{s/2}$ and $A^s+B^s$ dominates $c_s\min(A,B)^s$ for
$A,B\ge0$, by division by the smaller power and the limit at infinity.

Keep $u$ on $\{|u|\ge|v|\}$ and $v$ on the complement. The change in
each norm is at most $C_s\tau^{1/s}$. For small $\tau$ both retained
norms stay bounded below. Equalize them by scaling, invert $T$ if
needed, and normalize in $G$. By \eqref{eq:overlap} this proves
\[
 \dist((a,b),Z)\le C_s(\tau^{1/s}+\sqrt{\tau}).
\]
For larger $\tau$ use the bound $\dist_G((a,b),Z)\le 2$. Thus
$m(t)\ge c_s t^{\max\{2,s\}}$. By the convexity bounds of Clarkson
and Hanner \cite{clarksonuc,hanner} and Lemma~\ref{lem:sum},
$\kappa(t)\ge\delta_{(E,G)}(t)\ge c_s t^{\max\{2,s\}}$.

Suppose now that $s>2$ and $\dim X=2$. Two disjoint unit vectors
identify $X$ isometrically with $\ell_s^2$. The middle comparison
in the first line above gives more information in this case.
For $A\ge B\ge0$,
\[
 (A^2+B^2)^{s/2}-A^s-B^s\ge c_s A^{s-2}B^2.
\]
Indeed, the function $((1+t^2)^{s/2}-1-t^s)/t^2$ is positive for
$0<t\le1$ and tends to $s/2$ at zero.
For small $\tau$ each of the two disjoint truncations of $c,d$
retains a norm bounded below. Each must therefore occupy exactly
one of the two coordinates. In each coordinate the larger absolute
value is bounded below by a positive constant depending only on $s$.
The last display and the bound $V^s-\norm c_s^s-\norm d_s^s\le C_s\tau$
show that both discarded entries are $O_s(\sqrt{\tau})$.
The same rescaling as before gives $m(t)\ge c_s t^2$.

For the chord estimate use the Hilbert norm
\[
 L(a,b)=M_s^{-1}(|a|_2^2+|b|_2^2)^{1/2},\qquad
 F/M_s\le L\le G\le M_s L .
\]
These comparisons follow from $\norm a_s\le |a|_2\le M_s\norm a_s$
and the Euclidean isometry of $T$. For $G(x)=G(y)=1$, the
parallelogram identity for $L$ gives
\[
 1-R((x+y)/2)\ge 1-L((x+y)/2)
 \ge L(x-y)^2/8\ge G(x-y)^2/(8M_s^2).
\]
This proves the required lower bounds in dimension two.

For the matching quadratic upper bounds choose disjoint unit vectors
$e_1,e_2$ and vary the lengths of the two disjoint components.
Set $J=I$ for $s<2$ and $J=T$ for $s>2$. For $|h|<1/2$ put
\[
 v_h=J^{-1}\big((1+h)e_1,(1-h)e_2\big),\quad
 A_h=G(v_h),\qquad z_h=v_h/A_h .
\]
The two lengths $G(v_h),F(v_h)$ are, in some order,
$\sqrt{2+2h^2}$ and $((1+h)^s+(1-h)^s)^{1/s}$.
Both are smooth and even in $h$, and $z_0\in Z$. Hence
$1-R(z_h)=O_s(h^2)$. The absolute difference of the two component
norms of $Jz$ is Lipschitz in $z$ and vanishes on $Z$, whereas
its value at $z_h$ is $2|h|/A_h$. Thus $\dist_G(z_h,Z)\ge c_s|h|$.
Also $G(z_h-z_{-h})\ge c_s|h|$ and
$(z_h+z_{-h})/2=(A_0/A_h)z_0$. These tests give both upper bounds
in \eqref{eq:geomorder} when $\beta=2$.

For $s>2$ in dimension at least three choose disjoint unit vectors
$e_1,e_2,e_3$. For $\eps>0$ define
\[
 z_\eps^\pm=D_\eps^{-1}(e_1+e_2\pm\eps e_3,\ e_1-e_2),
 \qquad D_\eps^2=(2+\eps^s)^{2/s}+2^{2/s}.
\]
Both vectors have $G$-norm one. Since
$F(z_\eps^\pm)^2=(2^s+\eps^s)^{2/s}/D_\eps^2$, expansion gives
\[
 1-R(z_\eps^\pm)=\frac{1/4-2^{-s}}{s}\,\eps^s+O_s(\eps^{2s}).
\]
On the support of $e_3$ both components of $Tz_\eps^+$ equal
$\eps e_3/(\sqrt2 D_\eps)$. The two components of $Tz$ for $z\in Z$
are disjoint, so the sum of the $s$-th powers of the two component
errors in $L^s$ is at least $(\eps/(\sqrt2 D_\eps))^s$.
Boundedness of $T$ gives $\dist_G(z_\eps^+,Z)\ge c_s\eps$.
The chord has length $2\eps/D_\eps$, and its midpoint has $R$-norm
$D_0/D_\eps=1-O_s(\eps^s)$. This proves the remaining upper bounds.

Finally \eqref{eq:geomorder} and monotonicity give
$H(t)\asymp_{p,s} t^{\max\{r,\beta\}}$ for small $t$. In fact,
for $\beta\ge r$ the infimum of $\kappa(u)/u^r$ over $t\le u\le2$
is comparable to $t^{\beta-r}$, and for $\beta<r$ it is bounded
above and below by positive constants. Now \eqref{eq:two} proves
\eqref{eq:dimension}.
\end{proof}

\begin{corollary}\label{cor:dualexponent}
Let $1<p<n$, $r=\max\{2,p\}$, $r<s<\infty$ and $s'=s/(s-1)$.
The dual spaces $X=\ell_s^3$ and $X^*=\ell_{s'}^3$ have the same
sharp constant in each row of Table~\ref{tab:six}. Their least
stability exponents for \eqref{eq:main} are $s$ and $r$, respectively.
\end{corollary}
\begin{proof}
Since $1/s'=1-1/s$, both spaces have von Neumann--Jordan constant
$2^{1-2/s}$. The first assertion follows from Theorem~\ref{thm:six}.
As $s'<2\le r<s$, Theorem~\ref{thm:Lr} gives
$\Psi_X(t)\asymp t^s$ and $\Psi_{X^*}(t)\asymp t^r$ near zero.
\end{proof}

When $s>r$, even for $X=\ell_s^2$ the single-norm profile for $G$
has exponent $s$. Indeed the normalized vectors proportional to
$(1,\pm t)$ in one copy of $X$ give a midpoint deficit of order
$t^s$, and the reverse bound follows from Lemma~\ref{lem:sum}.
The pair exponent in \eqref{eq:dimension} is smaller. The location
of the maximizing directions is essential in this comparison.

\begingroup
The power in \eqref{eq:dimension} is the same for the two dual planes
$\ell_s^2$ and $\ell_{s/(s-1)}^2$. The loss in \eqref{bj:loss}
distinguishes them. To see the role of the order of the two vectors,
we first prescribe both longitudinal coefficients. For $a\ne0$ set
\[
 \beta_s(a,b)=\frac{\int |a|^{s-2}ab\,d\mu}{\norm a_s^s},
\]
with the integrand taken to be zero at $a=0$ pointwise. Differentiating
$\norm a_s$ shows that $a\perp_B(b-\beta a)$ if and only if
$\beta=\beta_s(a,b)$.

For $X=L^s(\mu;\R)$ let $\mathcal D^B_{X}(\beta,\gamma)$ be defined
as in \eqref{bj:loss}, with the additional constraint
$v\perp_B(u-\gamma v)$ almost everywhere. Thus by the same
scalar tests as in \eqref{bj:slice},
\begin{equation}\label{bj:two}
 \mathcal D^B_X(\beta,\gamma)=
 \inf_{\substack{(a,b)\ne(0,0)\\ a\perp_B(b-\beta a),\ b\perp_B(a-\gamma b)}}
 \left(1-\frac{Q_X(a,b)}{\NJ(X)}\right)
\end{equation}
whenever the constraint set is nonempty. We will show that every
sufficiently small pair of coefficients is feasible for $s\ne2$.

\begin{theorem}\label{bj:powers}
Suppose $1<s<\infty$, $\dim L^s(\mu;\R)\ge2$ and $s\ne2$. Put
$s'=s/(s-1)$ and $\alpha_s=\max\{2,s'\}$. As $(\beta,\gamma)\to(0,0)$,
\begin{equation}\label{bj:twoexp}
\begin{aligned}
 \mathcal D_X^B(\beta,\gamma)
 &= L_s(\beta,\gamma)+o\big((|\beta|+|\gamma|)^{\alpha_s}\big),\\
 L_s(\beta,\gamma)
 &=\begin{cases}
 \displaystyle\frac{|\beta|^{s'}+|\gamma|^{s'}}s,&1<s<2,\\[6pt]
 \displaystyle\frac{s-2}{4s^2}(\beta+\gamma)^2
 +\frac{s-1}{4(s-2)^2}(\beta-\gamma)^2,&2<s<\infty .
 \end{cases}
\end{aligned}
\end{equation}
In particular, as $\beta\to0$,
\begin{equation}\label{bj:singleexp}
 \mathcal D_X^B(\beta)=
 \begin{cases}
 \displaystyle\frac{|\beta|^{s'}}s+o(|\beta|^{s'}),&1<s<2,\\[5pt]
 \displaystyle\left(\frac{s^2}{s-2}
   +\frac{(s-2)^2}{s-1}\right)^{-1}\beta^2+o(\beta^2),&2<s<\infty .
 \end{cases}
\end{equation}
For $s=2$ the single-constraint loss vanishes for every $\beta$.
\end{theorem}

\begin{proof}
Write $D=1-Q_X(a,b)/\NJ(X)$ for the directional loss in this proof.
When $s\ne2$ a pair with exactly one zero entry has $D=1-1/\NJ(X)>0$.
It therefore suffices to consider two nonzero entries in the limit
$D\to0$. At $D=0$ the equality cases in Theorem~\ref{thm:Lr} imply
$\beta_s(a,b)=\beta_s(b,a)=0$. We will prove that as $D\to0$ both
coefficients tend to zero and $L_s(\beta,\gamma)\le D+o(D)$. We also
construct pairs realizing the reverse bound to leading order.

Suppose $1<s<2$ and put $s'=s/(s-1)$. For the lower bound normalize
$\norm a_s^2+\norm b_s^2=2$ by a common dilation, which preserves
$\beta=\beta_s(a,b)$ and $\gamma=\beta_s(b,a)$. Write
\[
 D=1-\frac{Q_X(a,b)}{\NJ(X)},\qquad
 \omega=|a|^s+|b|^s-(a^2+b^2)^{s/2}.
\]
Since $\NJ(X)=2^{2/s-1}$, Minkowski's integral inequality in
$\ell_{2/s}^2$ applied to $(|a+b|^s,|a-b|^s)$ gives
\[
 2(1-D)^{s/2}
 =\left(\frac{\norm{a+b}_s^2+\norm{a-b}_s^2}{2}\right)^{s/2}
 \le \int(a^2+b^2)^{s/2}\,d\mu
 =\norm a_s^s+\norm b_s^s-\int\omega\,d\mu .
\]
Strict concavity of $t^{s/2}$ gives $\norm a_s^s+\norm b_s^s\le2$,
with equality only for equal norms. Thus as $D\to0$ both norms tend
to one and $\int\omega\,d\mu\le sD+o(D)$.

For $0<D<1$ take $\eps=D^{1/(2s)}$ and set
\[
 A=\{|a|\le\eps|b|\},\qquad B=\{|b|\le\eps|a|\}.
\]
For $|a|\le|b|\ne0$, concavity gives
$\omega\ge |a|^s(1-\tfrac s2|a/b|^{2-s})$.
Thus the global bound is $\omega\ge(1-s/2)\min\{|a|,|b|\}^s$. On
$\eps|b|<|a|\le|b|$ we have $|a|^{s-1}|b|\le\eps^{-1}|a|^s$.
On $|a|>|b|$ use H\"older's inequality to obtain
\[
 \int_{A^c}|a|^{s-1}|b|\,d\mu
 \le C_s(D/\eps+D^{1/s})=o(D^{1/s'}).
\]
Another application of H\"older's inequality gives
\[
 |\beta|\norm a_s^s\le
 \norm b_s\left(\frac{\int_A\omega\,d\mu}
 {1-(s/2)\eps^{2-s}}\right)^{1/s'}+o(D^{1/s'}).
\]
Thus $|\beta|^{s'}\le\int_A\omega\,d\mu+o(D)$, and interchanging
$a,b$ gives $|\gamma|^{s'}\le\int_B\omega\,d\mu+o(D)$.
Since $\omega=0$ on $A\cap B$, we conclude that
\[
 D\ge\frac{|\beta|^{s'}+|\gamma|^{s'}}{s}+o(D).
\]

For the matching upper bound take disjoint unit vectors $e_1,e_2$ and set
\[
 a=e_1+h e_2,\qquad b=k e_1+e_2,\qquad
 h=|H|^{s'-2}H,\qquad k=|K|^{s'-2}K .
\]
Their coefficients are
\[
 (\beta_s(a,b),\beta_s(b,a))
 =\left(\frac{H+k}{1+|H|^{s'}},\frac{K+h}{1+|K|^{s'}}\right).
\]
As $s'>2$, this map of $(H,K)$ is $C^1$ with derivative equal to the
identity at the origin. The inverse function theorem realizes every
sufficiently small $(\beta,\gamma)$ exactly, with
$(H,K)=(\beta,\gamma)+o(|\beta|+|\gamma|)$.
The sum $\norm{a+b}_s^2+\norm{a-b}_s^2$ is smooth near $(h,k)=(0,0)$
and invariant under $(h,k)\mapsto(-h,-k)$. It is therefore
$2^{1+2/s}+O(h^2+k^2)$. Expanding the denominator using
$\norm a_s^2=(1+|h|^s)^{2/s}$ and $\norm b_s^2=(1+|k|^s)^{2/s}$ gives
\[
 D=\frac{|h|^s+|k|^s}{s}+o(|h|^s+|k|^s)
 =\frac{|\beta|^{s'}+|\gamma|^{s'}}{s}
   +o(|\beta|^{s'}+|\gamma|^{s'}).
\]

Now suppose $s>2$. Put $t=s/2$ and take nonzero $a,b\in X$.
Use the probability measure with density
$(a^2+b^2)^t/\int(a^2+b^2)^t$ relative to $\mu$,
and denote expectation by $\mathbb E$. On its support put
\[
 u=\frac{a^2-b^2}{a^2+b^2},\qquad v=\frac{2ab}{a^2+b^2},
 \qquad u^2+v^2=1.
\]
The common zero set is null for this measure. Let $\sigma=1$ for
$v\ge0$ and $\sigma=-1$ otherwise. Write
\[
 m=\mathbb E\sigma,\qquad d=\mathbb E(\sigma u),\qquad
 e=\mathbb E u,\qquad
 P(w)=\frac{(\mathbb E(1+w)^t)^{1/t}
                  +(\mathbb E(1-w)^t)^{1/t}}{2}.
\]
By direct substitution, $Q_X(a,b)=P(v)/P(u)$ and
\[
 \beta=\frac{\mathbb E[v(1+u)^{t-1}]}{\mathbb E(1+u)^t},
 \qquad
 \gamma=\frac{\mathbb E[v(1-u)^{t-1}]}{\mathbb E(1-u)^t}.
\]
For $-1\le z\le1$ set
\[
 \chi(z)=\frac{1+\sqrt{1-z^2}}2,\quad
 \phi(z)=1-\chi(z)^t-(1-\chi(z))^t,\quad
 g(z)=\frac{(1+z)^t+(1-z)^t}{2}-1.
\]
Here $g\ge0$, and $\phi(z)>0$ for $z\ne0$. At zero,
$\phi(z)=tz^2/4+o(z^2)$ and $g(z)=t(t-1)z^2/2+o(z^2)$.
In particular $\phi(z)\asymp z^2$ throughout $[-1,1]$.

Let $D=1-Q_X(a,b)/\NJ(X)$ tend to zero. By convexity $P(u)\ge1$.
With $\widetilde m=\mathbb E[\sigma(\chi(u)^t-(1-\chi(u))^t)]$ we have
\[
 \frac{P(v)}{\NJ(X)}
 =\frac12\sum_{\pm}(1-\mathbb E\phi(u)\pm\widetilde m)^{1/t}
 \le (1-\mathbb E\phi(u))^{1/t},
\]
where $\NJ(X)=2^{1-1/t}$. Consequently $\mathbb E u^2=O(D)$.
Strict concavity gives $\widetilde m\to0$, and the second derivative
of the power $1/t$ is bounded away from zero in absolute value near
one. Thus $\widetilde m^2=O(D)$. Also $\widetilde m=m+O(D)$ since
$1-\chi(z)^t+(1-\chi(z))^t=O(z^2)$.
Writing $A=(t-1)/(2t^2)$, Taylor expansion now gives
\[
 \frac{P(v)}{\NJ(X)}=1-\frac{\mathbb E\phi(u)}t-Am^2+o(D),\qquad
 P(u)=1+\frac{\mathbb E g(u)}t-\frac{t-1}{2}e^2+o(D).
\]
For the second expansion we used
$\mathbb E(1\pm u)^t=1\pm te+O(D)$ and retained the exact sum
of the two first-order increments. Likewise,
$\sqrt{1-z^2}(1\pm z)^{t-1}=1\pm(t-1)z+O(z^2)$ on $[-1,1]$,
by expansion near zero and boundedness elsewhere. Hence
\[
 \beta=m+(t-1)d+O(D),\qquad \gamma=m-(t-1)d+O(D).
\]

Put $H=(\phi+g)/t$ and $B=(2t-1)/4$. We have
\[
 D=Am^2+\mathbb E H(u)-\frac{t-1}{2}e^2+o(D),
 \qquad H(z)=Bz^2+o(z^2).
\]
To allow for values of $u$ far from zero, extend $W(z)=z^2/H(z)$
by $W(0)=1/B$. This is a bounded continuous function on $[-1,1]$.
By Cauchy--Schwarz, for $\alpha^2+\zeta^2=1$,
\[
 (\alpha e+\zeta d)^2
 \le \mathbb E H(u)\,\mathbb E[(\alpha+\zeta\sigma)^2W(u)]
 \le \mathbb E H(u)
 \big(\mathbb E W(u)+\abs{\mathbb E[\sigma W(u)]}\big).
\]
The last factor tends to $1/B$ since $u\to0$ in probability and
$m\to0$. Maximizing over $\alpha,\zeta$ therefore gives
$\mathbb E H(u)\ge B(e^2+d^2)+o(D)$. As $B-(t-1)/2=1/4$, we obtain
\[
 \begin{aligned}
 D&\ge Am^2+Bd^2+\tfrac14 e^2+o(D)\\
  &\ge \frac{s-2}{4s^2}(\beta+\gamma)^2
       +\frac{s-1}{4(s-2)^2}(\beta-\gamma)^2+o(D).
 \end{aligned}
\]
At $D=0$ the same argument gives $u=0$ almost surely and $m=0$,
so both coefficients vanish.

For sharpness take disjoint nonnegative unit vectors $f_+,f_-$ in
$X$. For small real $m,d$ define
\[
 a=\sum_{\sigma=\pm1}
 \left(\frac{1+\sigma m}{2}\right)^{1/s}
 \sqrt{\frac{1+\sigma d}{2}}\,f_\sigma,\qquad
 b=\sum_{\sigma=\pm1}
 \left(\frac{1+\sigma m}{2}\right)^{1/s}
 \sigma\sqrt{\frac{1-\sigma d}{2}}\,f_\sigma .
\]
Then $u=\sigma d$, $v=\sigma\sqrt{1-d^2}$ on the two pieces,
of probabilities $(1+\sigma m)/2$. In particular $e=md$.
Substitution in the expansions above gives
$D=Am^2+Bd^2+o(m^2+d^2)$, with the $o(D)$ term absorbed on the
left. The map $(m,d)\mapsto(\beta,\gamma)$ is smooth near zero
and has derivative
$\left(\begin{smallmatrix}1&t-1\\1&-(t-1)\end{smallmatrix}\right)$
there. The inverse function theorem gives an exact realization of
every sufficiently small prescribed pair, including points on either
coordinate axis. For these tests
\[
 D=\frac{s-2}{4s^2}(\beta+\gamma)^2+
   \frac{s-1}{4(s-2)^2}(\beta-\gamma)^2+o(\beta^2+\gamma^2).
\]

The constructions give $\mathcal D_X^B(\beta,\gamma)\le
L_s(\beta,\gamma)+o((|\beta|+|\gamma|)^{\alpha_s})$.
For the lower bound take pairs in \eqref{bj:two} within
$o((|\beta|+|\gamma|)^{\alpha_s})$ of the infimum. Their losses are
$O((|\beta|+|\gamma|)^{\alpha_s})$, so the lower estimates above give
\eqref{bj:twoexp}.

For a single constraint minimize $L_s(\beta,\gamma)$ over $\gamma$.
If $s<2$ the minimum occurs at $\gamma=0$. For $s>2$ put
$c=(s-2)/(4s^2)$ and $d_0=(s-1)/(4(s-2)^2)$. The minimum occurs at
$\gamma=(d_0-c)\beta/(c+d_0)$ and is $4cd_0\beta^2/(c+d_0)$.
These choices give the upper bounds in \eqref{bj:singleexp}.
For the other direction take near-minimizing pairs with
$D=O(|\beta|^{\alpha_s})$ and use the lower estimate
$D+o(D)\ge L_s(\beta,\beta_s(b,a))\ge\min_\gamma L_s(\beta,\gamma)$.
For $s=2$ one has $Q_X=1$ identically, and $b=\beta a$ is admissible.
\end{proof}

For example, the planes $\ell_{3/2}^2$ and $\ell_3^2$ have the same
sharp coefficient $S_{n,p}2^{1/6}$ in \eqref{eq:main} and the same least
gradient stability exponent $\max\{2,p\}$. Yet
\[
 \mathcal D_{\ell_{3/2}^2}^B(\beta)
  =\tfrac23|\beta|^3+o(|\beta|^3),\qquad
 \mathcal D_{\ell_3^2}^B(\beta)
  =\tfrac{2}{19}\beta^2+o(\beta^2).
\]
For $\ell_3^2$ the quadratic term in \eqref{bj:twoexp} is
$(\beta+\gamma)^2/36+(\beta-\gamma)^2/2$.
Thus opposite longitudinal coefficients give a loss eighteen times
as large to leading order as equal coefficients of the same magnitude.
\par\endgroup

The distinction between the two profiles extends beyond power laws.
For pairs, the loss in the quotient can have long intervals of
constancy even up to a change of scale.

Set $s_0=1$, $s_j=2^{-2^j}$ for $j\ge1$, and put
$f(t)=s_j^r$ for $s_j\le t<s_{j-1}$, with $f(1)=1$.
Theorem~\ref{thm:planes} realizes $f$ for pairs. This rate cannot occur for a single target norm. Indeed, Theorem~\ref{thm:profile}
would imply $f\sim\Phi$ with $\Phi(t)/t^r$
nondecreasing. Write $c f(ct)\le\Phi(t)\le C f(Ct)$. At
$x_j=2s_j/c$ and $y_j=s_{j-1}/(2C)$ this gives
$\Phi(y_j)/\Phi(x_j)\le C/c$ for large $j$, in contradiction to
$(y_j/x_j)^r\to\infty$.

Finally, we apply \eqref{eq:main} to the ground-state energy of a
critical system. Let $1<p<n$ and let $X$ be any nonzero real Banach space.
The formula
$\eta(w)=1-\norm{F(w)}_q/(SM\norm{D_Gw}_p)$ for $w\ne0$ makes
sense even when $Z$ is empty. For $w\in\D^{1,p}(\R^n;E)$ set
\[
 A(w)=\int_{\R^n}(D_Gw)^p\,dx,\qquad
 B(w)=\int_{\R^n}F(w)^q\,dx,\qquad
 \mathcal J(w)=\frac{A(w)}p-\frac{B(w)}q.
\]
Let
$\mathcal N=\{w\ne0:A(w)=B(w)\}$ and $c_X=\inf_{\mathcal N}\mathcal J$.
No smoothness is needed for this radial constraint.

\ifdim\dimexpr\pagegoal-\pagetotal\relax<10\baselineskip\newpage\fi
\begin{theorem}\label{thm:energy}
For any nonzero real Banach space $X$,
\begin{equation}\label{eq:energy}
 c_X=\frac{1}{nS_{n,p}^{\,n}\NJ(X)^{n/2}},\qquad
 \frac{\max_{t>0}\mathcal J(tw)}{c_X}=(1-\eta(w))^{-n}
 \quad(w\ne0).
\end{equation}
The infimum is attained exactly when $Q_X$ attains its supremum.
If $X$ is finite dimensional and its norm is $C^1$ off zero,
$c_X$ is the least energy of a nonzero weak solution of the
Euler--Lagrange system. If $X$ is also strictly convex, the ground
states are precisely the maps in $\mathcal N$ of the form
$aU_{\lambda,b}z$ with $a>0$ and $z\in Z$.
\end{theorem}

\begin{proof}
The unique maximum of $\mathcal J(tw)$ for $t>0$ occurs at
$t=(A(w)/B(w))^{1/(q-p)}$. At this point $tw\in\mathcal N$ and
\[
 \mathcal J(tw)=\frac1n
 \left(\frac{A(w)^{1/p}}{B(w)^{1/q}}\right)^n .
\]
Theorem~\ref{thm:pair} and the attainment statement of
Theorem~\ref{thm:potential} give \eqref{eq:energy} and the first
assertion about minimizers.

In the smooth finite-dimensional case write $J_L=d(L^2/2)$ for
$L=G,F$, with $J_L(0)=0$. The critical system in $\R^n$ is
\begin{equation}\label{eq:system}
 -\sum_{j=1}^n\partial_j\big((D_Gw)^{p-2}J_G(\partial_jw)\big)
    =F(w)^{q-2}J_F(w).
\end{equation}
Both sides take values in the dual space, with zero flux and reaction
at zero arguments. The growth bounds of orders $p-1$ and $q-1$ on the integrand
derivatives imply $\mathcal J\in C^1$. By density the weak equation
is $\mathcal J'(w)=0$. Testing with $w$ places each nonzero solution on
$\mathcal N$. A minimizer exists since $Q_X$ attains its maximum in
finite dimensions. Its Lagrange multiplier vanishes because
$(A-B)'(w)[w]=(p-q)A(w)\ne0$. The equality case of
Theorem~\ref{thm:potential} gives the stated classification.

\end{proof}

For $X=\R$ and $w=(f,0)$, \eqref{eq:system} is the scalar
critical equation. The ratio $c_X/c_{\R}=\NJ(X)^{-n/2}$ thus
equals one precisely for Hilbert spaces. For $w\in\mathcal N$,
\eqref{eq:energy} yields
{
\[
 \frac{\mathcal J(w)-c_X}{c_X}=(1-\eta(w))^{-n}-1\ge n\eta(w).
\]
}
The two sides are comparable for $\eta(w)\le1/2$. Every nonzero
map rescales onto $\mathcal N$ without changing $\eta$ or, when
$Z\ne\varnothing$, $d_Z$. Since $d_Z\le1$, the same powers therefore
hold for the relative energy excess. In particular all the planes
in \eqref{eq:fixedNJ} have the same ground-state energy
$1/(nS^n\Lambda^{n/2})$, although their stability profiles can differ.

\section*{Acknowledgements}
The authors thank the members of the Functional Analysis Research Team
at the School of Mathematics and Statistics, Anqing Normal University,
for their discussions and for helping to correct errors in the manuscript.

\smallskip
\begingroup
\noindent\emph{Author contribution.}
Ranran Wang participated in the research group's first seminar presentation
on Sobolev inequalities. She published two papers in functional analysis
as an undergraduate.
\par\endgroup

\section*{Declarations}
\noindent Competing interests. The authors declare that they have
no competing interests.\par
\noindent Funding. Not applicable.\par
\noindent Data availability. Not applicable.

\medskip
\phantomsection

\end{document}